\PassOptionsToPackage{sort&compress}{natbib}
\documentclass[preprint,12pt]{elsarticle}
\usepackage[T1]{fontenc}
\usepackage{lmodern}
\usepackage{microtype}
\usepackage{amsmath,amssymb,amsthm}
\usepackage{booktabs,array,multirow}
\usepackage{caption}
\newcommand{\tablebody}{%
  \fontsize{8.5}{10.7}\selectfont
  \setlength{\tabcolsep}{0pt}%
  \setlength{\aboverulesep}{1.9pt}%
  \setlength{\belowrulesep}{1.9pt}%
}
\usepackage{placeins}
\usepackage{algorithm}
\usepackage{algpseudocode}
\usepackage{url}
\usepackage[hidelinks]{hyperref}
\theoremstyle{plain}
\newtheorem{theorem}{Theorem}
\newtheorem{lemma}{Lemma}

\theoremstyle{definition}
\newtheorem{definition}{Definition}
\newtheorem{assumption}{Assumption}
\theoremstyle{remark}

\algrenewcommand\algorithmicrequire{\textbf{Input:}}
\algrenewcommand\algorithmicensure{\textbf{Output:}}

\newcommand{\R}{\mathbb{R}}
\newcommand{\E}{\mathbb{E}}

\DeclareMathOperator*{\argmin}{arg\,min}

\begin{document}

\begin{frontmatter}

\title{A per-objective adaptive sampling algorithm
  for~finite-sum multiobjective optimization}
\author{Linxi Yang\corref{cor1}}
\ead{yanglinxi@cqut.edu.cn}
\cortext[cor1]{Corresponding author.}
\address{School of Mathematical Sciences, Chongqing University of Technology,
  Chongqing~400054,~China}
\hypersetup{pdfauthor={Linxi Yang}}

\begin{abstract}
In finite-sum multiobjective optimization, using a common batch size tends to result in redundant sampling for low-variance objectives when component gradient variances differ substantially across objectives.
To address this issue, we propose a per-objective adaptive stochastic multigradient algorithm (PASMG).
We allocate the error tolerance among the objectives in proportion to the standard deviations of their component gradients, formulate a per-objective variance reduction condition, and use it to determine the batch size separately for each objective.
We prove that, in the smooth nonconvex setting, if at least one objective function is bounded below and this condition holds at every iteration, then PASMG with a suitable constant step size achieves an \(O(1/K)\) convergence rate for both the average expected squared norm of the full-gradient direction \(d_k^\star\) and the average mean squared error in the direction, where \(K\) is the number of iterations.
In practice, we use the sample variances and the current search direction to adjust the batch size for each objective.
Compared with the adaptive sampling stochastic multigradient algorithm that uses a common batch size, our algorithm obtains solution sets of comparable quality using fewer samples on average in numerical experiments and achieves better overall predictive performance using fewer sample gradient evaluations in multi-task learning experiments.
\end{abstract}

\begin{keyword}
Finite-sum multiobjective optimization \sep
Stochastic multigradient algorithm \sep
Adaptive sampling \sep
Variance reduction \sep
Convergence rate
\end{keyword}

\end{frontmatter}
\thispagestyle{plain}

\section{Introduction}\label{sec:introduction}

In this paper, we study the finite-sum multiobjective optimization problem of simultaneously minimizing \(m\) objective functions over \(\mathbb{R}^n\)
\begin{equation}
  \min_{x\in\mathbb{R}^n}\ \bigl(f^1(x),\ldots,f^m(x)\bigr),
  \label{prob:finite-sum}
\end{equation}
where \([m]=\{1,\ldots,m\}\) and \([N]=\{1,\ldots,N\}\) denote the index sets for the objectives and components, respectively.
In our theoretical analysis, we assume that each \(f^i\) is the average of \(N\) differentiable component functions~\(f_j^i\),
\[
  f^i(x)=\frac{1}{N}\sum_{j=1}^{N} f_j^i(x),\qquad i\in[m].
\]
At a given iterate, a descent direction for one objective may be an ascent direction for another.
To find a common descent direction, we therefore need to take the gradients of all objectives into account~\cite{liu2024smg}.
The full gradient of each objective is the average of its \(N\) component gradients, and computing all \(m\) full gradients directly requires \(mN\) component gradient evaluations.
When \(N\) is large, we can draw a random batch of components for each objective and estimate the corresponding full gradient by averaging the component gradients in that batch.
In multi-task learning on Office-31~\cite{saenko2010office} and NYUv2~\cite{silberman2012nyu}, for example, the average training loss for each task corresponds to an objective function, and the loss on a single sample corresponds to a component function.
Fan~et~al.~\cite{fan2022maxgnr} observed that the variability of the mini-batch gradient norm differs across tasks on NYUv2.
Motivated by this observation, we consider how many samples are needed at a given iterate to estimate the gradient of each objective to the same accuracy.
When the variances of the component gradients differ substantially across objectives, low-variance objectives may require fewer samples to achieve this accuracy.
In this case, setting a common batch size based on the sampling requirements of high-variance objectives leads to unnecessary component gradient evaluations for low-variance objectives.

The objective functions need not attain their respective minima at the same point.
We therefore use the componentwise partial order on objective vectors to define a Pareto optimal point.

\begin{definition}\label{def:pareto-optimal}
\cite{fliege2000steepest} A point \(x^\star\in\mathbb{R}^n\) is Pareto optimal if there is no \(y\in\mathbb{R}^n\) such that \(f^i(y)\leq f^i(x^\star)\) for all \(i\in[m]\), with at least one strict inequality.
\end{definition}

To state a first-order necessary condition for local Pareto optimality, we introduce Pareto stationarity.

\begin{definition}\label{def:pareto-stationary}
\cite{fliege2000steepest} A point \(x^\star \in \mathbb{R}^n\) is Pareto stationary if there is no direction along which all objective functions have negative directional derivatives at \(x^\star\).
Equivalently,
\[
  \max_{i\in[m]}\,\nabla f^i(x^\star)^{\mathsf T}d \geq 0\qquad\text{for all }d\in\mathbb R^n.
\]
\end{definition}

Every local Pareto optimal point is Pareto stationary, but the converse does not hold in general~\cite{smale1972global,fliege2000steepest}.
When all objective functions are convex, Pareto stationarity is equivalent to weak Pareto optimality~\cite{fliege2009newton}.
At the iterate \(x_k\), if the maximum of the directional derivatives of the objective functions along~\(d\) is negative, then \(d\) is a common descent direction.
To control the length of \(d\), Fliege and Svaiter~\cite{fliege2000steepest} added a quadratic regularization term to this maximum and determined the full-gradient direction \(d_k^\star=d^\star(x_k)\) by solving the following subproblem
\begin{equation}
  d_k^\star=\argmin_{d\in\mathbb{R}^{n}}\;
  \left\{\max_{i\in [m]}\nabla f^{i}(x_k)^{\mathsf T}d
  +\frac{1}{2}\lVert d\rVert^2\right\}.
  \label{eq:full-gradient-direction}
\end{equation}
The multiple gradient descent algorithm (MGDA)~\cite{desideri2012mgda} uses \(d_k^\star\) as its search direction.
If \(d_k^\star\neq 0\), it is a common descent direction.
We have \(\lVert d_k^\star\rVert=0\) if and only if \(x_k\) is Pareto stationary~\cite{fliege2000steepest}.
Fliege and Svaiter~\cite{fliege2000steepest} proved that if all objective functions are continuously differentiable and an Armijo backtracking line search is used to select a step size that satisfies the sufficient decrease condition for all objectives, then every accumulation point of the resulting sequence of iterates is Pareto stationary.

In large-scale multi-task learning, computing \(d_k^\star\) requires a pass through the entire training set.
To reduce the computational cost per iteration, we can use stochastic gradients to construct the update direction.
For example, the stochastic multigradient algorithm (SMG)~\cite{liu2024smg} replaces each full gradient \(\nabla f^i(x_k)\) in~\eqref{eq:full-gradient-direction} with the corresponding mini-batch gradient \(g_k^i\), yielding the search direction
\begin{equation}
  d_k=\argmin_{d\in\mathbb{R}^n}\;
  \left\{\max_{i\in [m]}(g_k^i)^{\mathsf T}d
  +\frac{1}{2}\lVert d\rVert^2\right\}.
  \label{eq:smg-direction}
\end{equation}
The search direction \(d_k\) in~\eqref{eq:smg-direction} may deviate from \(d_k^\star\).
We use \(\mathcal R_K\) to measure Pareto stationarity and \(\mathcal C_K\) to quantify how closely the stochastic search direction approximates \(d_k^\star\).

\begin{definition}\label{def:average-measures}
For any algorithm that uses stochastic gradients to solve~\eqref{prob:finite-sum}, let \(d_k\) be its update direction at \(x_k\).
For any integer \(K\geq 1\), define
\begin{align}
  \mathcal R_K &= \frac{1}{K}\sum_{k=0}^{K-1}
  \mathbb E\!\left[\lVert d_k^\star\rVert^2\right],
  \label{eq:average-squared-norm}\\
  \mathcal C_K &= \frac{1}{K}\sum_{k=0}^{K-1}
  \mathbb E\!\left[\lVert d_k-d_k^\star\rVert^2\right],
  \label{eq:average-direction-mse}
\end{align}
where \(\mathbb E\) denotes expectation over the samples drawn by the algorithm.
\end{definition}
If \(d_k^\star\neq 0\) and the direction error \(\lVert d_k-d_k^\star\rVert\) is sufficiently small, then \(d_k\) remains a common descent direction.
However, unbiased gradient estimators for all objectives do not guarantee that the stochastic update direction is a common descent direction in expectation.
In SMG, for example, \(d_k\) in~\eqref{eq:smg-direction} is generally a nonlinear function of the mini-batch gradients, so its conditional expectation need not equal \(d_k^\star\).
Zhou~et~al.~\cite{zhou2022manipulation} presented a convex biobjective example in which both objective functions have positive directional derivatives along the expected update direction.
Three notable approaches have been proposed to reduce the effect of sampling error on the update direction.
The first uses gradient estimates or combination weights from previous iterations to construct the current search direction~\cite{fernando2023moco,zhou2022manipulation}.
The second uses stochastic iterations to approximately solve the full-gradient subproblem~\eqref{eq:full-gradient-direction}~\cite{chen2023threeway,yang2026mirror,chen2024threeway}.
The third controls the direction error by reducing the variance of the gradient estimator for each objective~\cite{zhao2024assmg,liu2025stimulus}.

We focus primarily on adaptive sampling strategies based on the third approach.
The adaptive sampling stochastic multigradient algorithm (ASSMG) proposed by Zhao~et~al.~\cite{zhao2024assmg} uses the sample variances in the current batch to test the accuracy of the gradient estimate for each objective and adjusts the common batch size for the next iteration accordingly.
However, if any objective fails the test, the batch size must be increased even for objectives that already meet the accuracy requirement.
To reduce the resulting redundant computation, we propose a per-objective adaptive stochastic multigradient algorithm (PASMG).
We allocate the error tolerance among the objectives in proportion to the standard deviations of their component gradients and use this allocation to determine the batch size for each objective separately.

\begin{figure}[!ht]
  \centering
  \makebox[\linewidth][c]{%
  \begin{minipage}{6.15in}
    \centering
    \includegraphics[width=382pt]{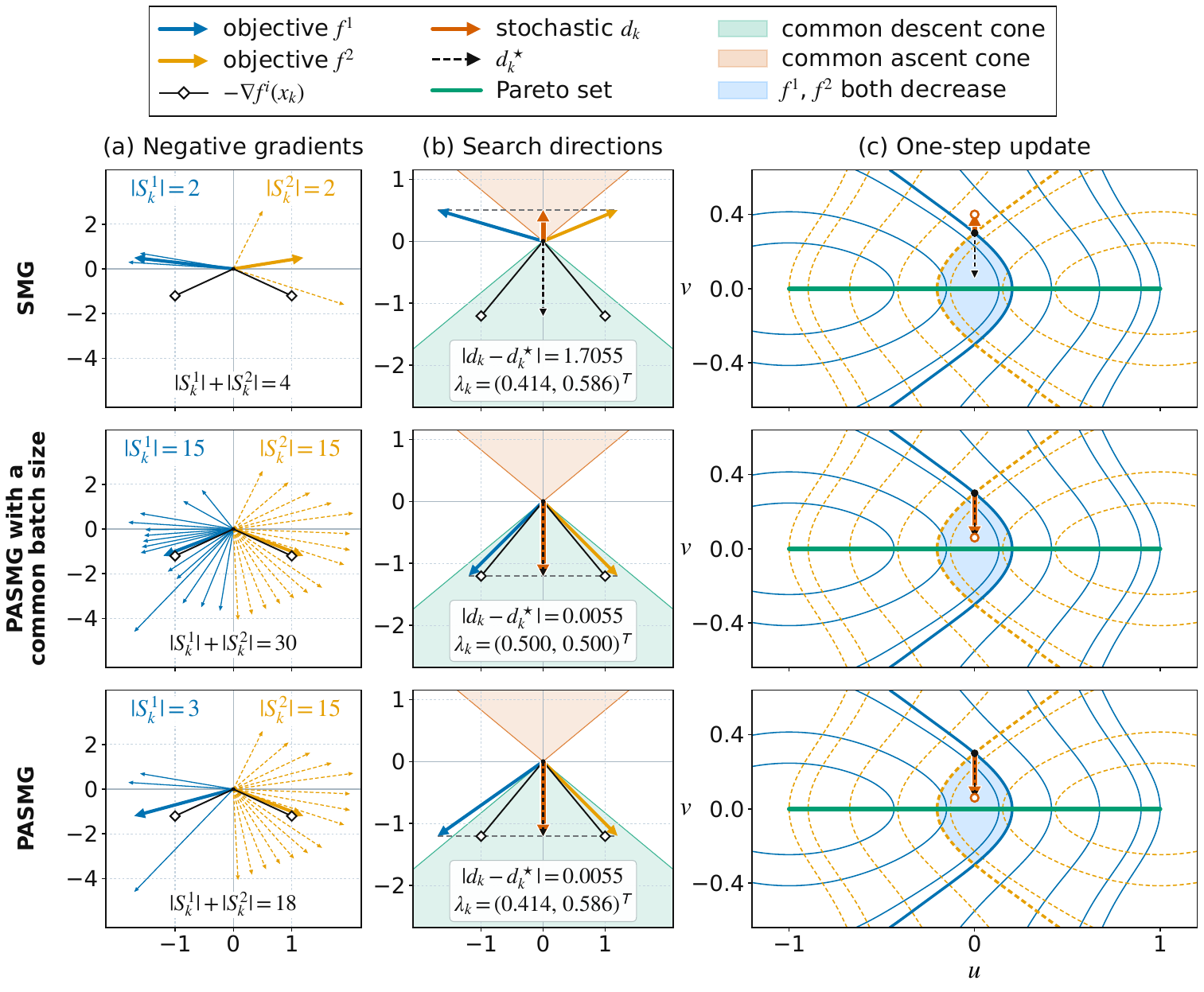}
    \captionsetup{name=Fig.,labelfont=bf,labelsep=period,font=footnotesize,justification=justified,singlelinecheck=false,parskip=2pt,skip=5pt}
    \caption[Comparison of sampling strategies for a nonconvex biobjective example]{%
      Comparison of sampling strategies for the nonconvex biobjective example described in \ref{app:example}.
      Blue and yellow correspond to \(f^1\) and \(f^2\), respectively.
      (a)~For each objective \(i\), thin arrows show the sampled negative component gradients and the thick arrow shows their mean \(-g_k^i\).
      In (a) and (b), open diamonds mark the tips of the vectors \(-\nabla f^i(x_k)\).
      (b)~The arrows indicate the stochastic search direction \(d_k\) (solid orange) and the full-gradient direction \(d_k^\star\) (dashed black).
      The common descent cone is shaded light green and the common ascent cone light orange.
      (c)~The corresponding arrows show the displacements \(\alpha d_k\) and \(\alpha d_k^\star\) from \(x_k\).
      The green line segment represents the Pareto set.
      In the light blue region, both objective values are lower than at \(x_k\).}
    \label{fig:one-step-update}
  \end{minipage}%
  }
\end{figure}

To illustrate the advantage of choosing the batch size separately for each objective, we compare in Fig.~\ref{fig:one-step-update} the results of a single update by SMG, PASMG, and PASMG with a common batch size on the same nonconvex biobjective example.
Details of the example and the parameter settings are given in \ref{app:example}.
The variance of the component gradients for objective~2 is 25 times that for objective~1.
Both versions of PASMG use the same rule to determine the required batch size for each objective before sampling.
The only difference is that the variant with a common batch size uses the larger of the two values for both objectives, whereas PASMG draws the required number of samples for each objective separately.
We compare these two sampling strategies to assess whether choosing batch sizes separately can reduce redundant computation for the low-variance objective while meeting the same accuracy requirements for the gradient estimates.

For the draw shown in Fig.~\ref{fig:one-step-update}, SMG yields a common ascent direction, whereas both versions of PASMG yield a common descent direction.
Notably, the two strategies draw exactly the same 15 samples for objective~2.
For objective~1, the variant with a common batch size also requires 15 samples, whereas our algorithm requires only 3 of those 15.
Despite the different combination weights, the two strategies yield the same search direction and the same next iterate.
For this update, we reduced the number of component gradient evaluations from 30 to 18, a reduction of 40\% relative to using a common batch size.

\looseness=-1
By adjusting the batch size for each objective separately, we can reduce redundant computation for low-variance objectives and control the direction error while retaining the convergence rate of existing methods.
We prove that, in the smooth nonconvex setting, if at least one objective function is bounded below and the per-objective variance reduction condition holds at every iteration, then PASMG with a suitable constant step size achieves an \(O(1/K)\) convergence rate for both \(\mathcal R_K\) and \(\mathcal C_K\).
Convergence analyses of existing algorithms often assume that the norms of the objective gradients~\cite{zhou2022manipulation,xiao2023direction,xu2025psmgd} or the variances of the component gradients~\cite{chen2026improved,huang2026more,byrd2012sample} are uniformly bounded.
Our analysis requires neither bound.
Table~\ref{tab:theoretical-comparison} summarizes the latest theoretical results for PASMG and other multiobjective optimization algorithms.
Under their respective assumptions, MoDo~\cite{chen2023threeway,chen2024threeway} and SDMGrad~\cite{xiao2023direction} achieve an \(O(1/\sqrt K)\) convergence rate for \(\mathcal R_K\), whereas PASMG, ASSMG~\cite{zhao2024assmg}, and STIMULUS~\cite{liu2025stimulus} achieve an \(O(1/K)\) convergence rate, matching that of full-gradient MGDA.
MGDA computes the full gradient of each objective at every iteration, whereas STIMULUS does so only at the beginning of each cycle and updates the gradient estimates recursively in the remaining iterations.
Both PASMG and ASSMG achieve this convergence rate through dynamic sampling.
Compared with the analysis of ASSMG, our analysis does not require the iterates to remain in a compact set and imposes a weaker accuracy requirement on the gradient estimates near Pareto stationary points.
However, since Table~\ref{tab:theoretical-comparison} uses \(N\) as an upper bound on the batch size for each objective, both algorithms have the same sample complexity bound of \(O(mN/\varepsilon)\), which does not reflect the advantage of per-objective sampling.
In Section~\ref{sec:sample-sizes}, we therefore exploit the differences in the variances of the component gradients across objectives to derive a more refined upper bound on the number of samples per iteration.

\begin{table}[p]
  \centering
  \makebox[\linewidth][c]{%
  \begin{minipage}{6.15in}
    \centering
    \begingroup
    \tablebody
    \setlength{\tabcolsep}{1pt}
    \thinmuskip=2mu \medmuskip=2mu \thickmuskip=3mu
    \newcommand{\twolines}[2]{\begin{tabular}{@{}c@{}}#1\\#2\end{tabular}}
    \begin{tabular*}{\linewidth}{@{\extracolsep{\fill}}cccccc@{}}
      \toprule
      Method & Assumptions & Step size & \(\mathcal R_K\) & \(\mathcal C_K\)
        & \twolines{Sample complexity}{\(Q(\varepsilon)\)} \\
      \midrule
      SMG~\cite{chen2026improved} & \twolines{LS(C), LB,}{CU, BV, ES}
        & \(0 < \alpha \le 1/(2L)\) & \(O(\log K/K)\) & \(O(\log K/K)\) & \(O(\varepsilon^{-2} \log^{2}(1/\varepsilon))\) \\
      \cmidrule{1-6}
      CR-MOGM~\cite{zhou2022manipulation} & \twolines{LS, LC, BF,}{CU, BV, BW}
        & \(\alpha_k = \Theta((k+1)^{-1/2})\) & \(O(1/\sqrt{K})\) & \textendash & \(O(\varepsilon^{-2})\) \\
      \cmidrule{1-6}
      \twolines{MoCo}{\cite[Theorem~4]{fernando2023moco}} & \twolines{LS, LC, BF,}{CU, BV}
        & \(\alpha = \Theta(K^{-1/2})\) & \(O(1/\sqrt{K})\) & \(O(1/\sqrt{K})\) & \(O(\varepsilon^{-2})\) \\
      \cmidrule{1-6}
      MoCo+~\cite{fernando2024mocoplus} & \twolines{LS, LC, LB(W),}{CU, BV, MSS}
        & \(\alpha_k = \Theta((k+1)^{-1/3})\) & \(O(K^{-2/3} \log K)\) & \(O(K^{-1/3})\) & \(O(\varepsilon^{-3/2} \log^{3/2}(1/\varepsilon))\) \\
      \cmidrule{1-6}
      MoDo~\cite{chen2023threeway,chen2024threeway} & \twolines{LS(C), LC(C),}{LB(\(W_0\)), CU}
        & \(\alpha = \Theta(K^{-1/2})\) & \(O(1/\sqrt{K})\) & \textendash & \(O(\varepsilon^{-2})\) \\
      \cmidrule{1-6}
      SDMGrad~\cite{xiao2023direction} & \twolines{LS, LC, BG(M),}{LB(W), CU, BV}
        & \(\alpha = \Theta(K^{-1/2})\) & \(O(1/\sqrt{K})\) & \textendash & \(O(\varepsilon^{-2})\) \\
      \cmidrule{1-6}
      PSMGD~\cite{xu2025psmgd} & \twolines{LS, BG, BF,}{CU, BV, BW}
        & \(\alpha_k = \Theta((k+1)^{-1/2})\) & \(O(1/\sqrt{K})\) & \textendash & \(O(\varepsilon^{-2})\) \\
      \cmidrule{1-6}
      MSMD~\cite{yang2026mirror} & \twolines{LS, LB(E), CU,}{BV, BM, BD}
        & \(\alpha = \Theta(K^{-1/2})\) & \(O(1/\sqrt{K})\) & \(O(1/K)\) & \(O(\varepsilon^{-6})\) \\
      \cmidrule{1-6}
      MoRe~\cite{huang2026more} & \twolines{LS(W), LB,}{CU, BV}
        & \(0 < \alpha \le 1/(2L)\) & \(O(\log K/K)\) & \(O(\log K/K)\) & \(O(\varepsilon^{-2} \log^{2}(1/\varepsilon))\) \\
      \cmidrule{1-6}
      STIMULUS~\cite{liu2025stimulus} & \twolines{LS(C),}{LB(1), ES}
        & \(0 < \alpha \le 1/(2L)\) & \(O(1/K)\) & \(O(1/K)\) & \(O(mN + m\sqrt{N}/\varepsilon)\) \\
      \cmidrule{1-6}
      ASSMG~\cite{zhao2024assmg} & \twolines{LS, LB,}{CI, DC, ES}
        & \(0 < \alpha < 2/(C_1 L+C_2)\) & \(O(1/K)\) & \(O(1/K)\) & \(O(mN/\varepsilon)\) \\
      \midrule
      \twolines{PASMG}{(our work)} & \twolines{LS, LB(1),}{(T), ES}
        & \(0 < \alpha \le (1-\theta)/L\) & \(O(1/K)\) & \(O(1/K)\) & \(O(mN/\varepsilon)\) \\
      \bottomrule
    \end{tabular*}\par
    \endgroup
    \captionsetup{singlelinecheck=false}
    \caption[Comparison of the latest theoretical results for multiobjective optimization algorithms]{%
      Comparison of the latest theoretical results for multiobjective optimization algorithms.
      \(\mathcal R_K\) and \(\mathcal C_K\) are defined in~\eqref{eq:average-squared-norm} and~\eqref{eq:average-direction-mse}, respectively.
      \(Q(\varepsilon)\) is the expected number of component gradient evaluations required to achieve \(\mathcal R_K\le\varepsilon\).
      A~dash~(\textendash) indicates that the cited paper does not report the corresponding result.
      LS and LC denote Lipschitz continuity of the gradients and functions, respectively.
      MSS denotes mean-squared smoothness of the component gradients.
      LB requires the objective values to be bounded below, and BF requires them to be bounded above and below along the sequence of iterates. BG, CU, and BV denote bounded gradients, conditional unbiasedness, and bounded variance, respectively.
      Under~BM, the operator norm of the stochastic gradient matrix has a bounded second moment.
      BD denotes a finite Bregman diameter.
      BW requires bounded nonnegative weights that sum to at least~1.
      Under~CI, the iterates lie in a compact set.
      For ASSMG, DC denotes the second-moment and bias conditions on the search direction.
      The two positive constants in the step size bound depend only on the gradient norm bound and the parameters in DC~\mbox{\cite[Theorem~3.1]{zhao2024assmg}}.
      ES requires solving the direction subproblem exactly.
      Section~\ref{sec:method} gives the per-objective variance reduction condition~\eqref{cond:variance}.
      The symbols C, M, 1, and E in parentheses denote component functions, the gradient matrix, at least one objective, and expectation along the sequence of iterates, respectively.
      LS(W) applies to any fixed convex combination.
      LB(W) and LB(\(W_0\)) correspond to the specified and initial weights, respectively.}
    \label{tab:theoretical-comparison}
  \end{minipage}%
  }
\end{table}

The main contributions of this paper are threefold.

(1) By reducing redundant sampling for low-variance objectives, PASMG lowers the cost of computing gradients.
  We use the sample variances in the current batch to test the accuracy of the gradient estimate for each objective and draw additional samples only for objectives that fail the test.

(2)  We formulate the per-objective variance reduction condition~\eqref{cond:variance}.
  Near Pareto stationary points, the sufficient condition~\eqref{cond:assmg} for ASSMG~\cite{zhao2024assmg} gives an upper bound of order \(\lVert d_k^\star\rVert^4\) on the sum of the conditional mean squared errors of the gradient estimates across objectives.
  Condition~\eqref{cond:variance} relaxes this bound to order \(\lVert d_k^\star\rVert^2\).
  We prove that, in the smooth nonconvex setting, if at least one objective function is bounded below and condition~\eqref{cond:variance} holds at every iteration, then PASMG with a suitable constant step size still achieves an \(O(1/K)\) convergence rate for both \(\mathcal R_K\) and \(\mathcal C_K\).
  Moreover, our analysis requires no uniform bound on either the norms of the objective gradients or the variances of the component gradients.

(3)  On the three synthetic biobjective test problems, larger ratios of the component gradient variances correspond to greater relative sample savings for PASMG over ASSMG~\cite{zhao2024assmg}.
  In our numerical experiments, PASMG uses fewer samples on average than ASSMG and obtains solution sets of comparable quality.
  Overall, these solution sets are of higher quality than those obtained by the remaining methods.
  In our multi-task learning experiments, our algorithm achieves the best overall predictive performance.

The rest of the paper is organized as follows.
Section~\ref{sec:related-work} reviews methods for constructing search directions and reducing variance in stochastic multiobjective optimization.
In Section~\ref{sec:method}, we formulate the per-objective variance reduction condition and present PASMG, and in Section~\ref{sec:analysis} we analyze its convergence and study its sample complexity under the theoretical sampling rule.
Section~\ref{sec:implementation} describes how to use sample variances to adjust the batch size for each objective separately.
Section~\ref{sec:experiments} reports the results of our numerical and multi-task learning experiments.
Section~\ref{sec:conclusions} concludes the paper.
\section{Related work}\label{sec:related-work}

\subsection{Stochastic multiobjective optimization}\label{sec:stochastic-moo}

To explain why the SMG search direction can be biased, we begin by recalling how it is constructed.
Mercier~et~al.~\cite{mercier2018stochastic} were the first to extend MGDA to the stochastic setting by replacing each full gradient in~\eqref{eq:full-gradient-direction} with the corresponding stochastic gradient, thereby obtaining the direction subproblem~\eqref{eq:smg-direction}.
Let \(S_k^i\) denote the batch drawn for objective \(i\) at iteration \(k\) and \(\lvert S_k^i\rvert\) its size.
Under sampling with replacement, each sample is counted with its multiplicity.
For the finite-sum problem~\eqref{prob:finite-sum}, the mini-batch gradient of objective \(i\) at \(x_k\) is
\[
  g_k^i = \frac{1}{\lvert S_k^i\rvert}
  \sum_{j\in S_k^i}\nabla f_j^i(x_k),\qquad i\in[m].
\]
SMG combines these gradients using weights from the standard probability simplex
\[
  \Delta_m=\left\{\lambda\in\mathbb{R}^m\,\middle|\,
  \lambda_i\geq 0\quad(\forall i\in[m]),\quad
  \sum_{i\in[m]}\lambda_i=1\right\}.
\]
Following Liu and Vicente~\cite{liu2024smg}, we obtain a vector of combination weights \(\lambda_k\) and the corresponding stochastic update direction \(d_k\) from the equivalent minimum-norm formulation of~\eqref{eq:smg-direction}.
\[
  \begin{aligned}
    \lambda_k
    &\in \argmin_{\lambda\in\Delta_m}
    \frac{1}{2}\left\lVert\sum_{i\in[m]}\lambda_i g_k^i\right\rVert^2,\\[2pt]
    d_k
    &=-\sum_{i\in[m]}\lambda_{k,i}\,g_k^i.
  \end{aligned}
\]
Thus, the combination weights \(\lambda_k\) depend on the same mini-batch gradients used to construct \(d_k\).
This dependence can bias \(d_k\) even when the gradient estimator for each objective is unbiased~\cite{liu2024smg,zhou2022manipulation}.

Mercier~et~al.~\cite{mercier2018stochastic} did not account for this bias in their convergence analysis and therefore relied on relatively strong assumptions.
By gradually increasing the batch size to control this bias, Liu and Vicente~\cite{liu2024smg} established convergence rates for both convex and strongly convex problems.
Their analysis requires the optimal weights in the minimum-norm subproblem to be globally Lipschitz continuous with respect to the objective gradients.
Zhou~et~al.~\cite{zhou2022manipulation} subsequently showed that this assumption fails in general.
Although the optimal weights need not be unique, they determine a unique search direction.
Chen~et~al.~\cite{chen2024threeway} instead used the H\"older continuity of the search direction mapping on bounded sets to establish the convergence of SMG in the smooth nonconvex setting.
With a batch size that grows linearly with \(k\) and a step size of \(\Theta(1/\sqrt K)\), they obtained \(\mathcal R_K=O((\log K/K)^{1/4})\).
Chen~\cite{chen2026improved} further observed that \(\mathcal R_K\) in~\eqref{eq:average-squared-norm} depends on \(d_k^\star\) only through its norm, which is Lipschitz continuous with respect to the objective gradients.
With the same batch size schedule and a suitable constant step size, Chen improved this bound to \(O(\log K/K)\) without assuming bounded gradients.
Both rates are obtained with linearly increasing batch sizes, so computing a single search direction requires many samples in later iterations.
We group existing methods into three broad categories according to how they control the direction error at low sampling cost.

Methods in the first category use information from previous iterations to construct the search direction.
In CR-MOGM, Zhou~et~al.~\cite{zhou2022manipulation} combined the current stochastic gradients using an exponential moving average of the combination weights.
In the smooth nonconvex setting, the estimate in~\mbox{\cite[Theorem~3]{zhou2022manipulation}} yields \(\mathcal R_K=O(K^{-1/2})\) provided that the objective values are bounded along the sequence of iterates.
This estimate does not, however, guarantee that \(\mathcal C_K\to 0\).
In MoCo, Fernando~et~al.~\cite{fernando2023moco} instead maintained a moving average of the stochastic gradients for each objective and used these averages to update the combination weights and the search direction.
With a fixed batch size, they proved that \(\mathcal R_K=O(K^{-1/10})\) and \(\mathcal C_K=O(K^{-1/5})\).
Under additional assumptions, including boundedness of the objective values along the sequence of iterates, they obtained the sharper bound \(\mathcal R_K=\nobreak O(K^{-1/2})\) with a different choice of parameters.
As the iterates change, however, past gradient estimates may deviate further from the current full gradients.
To address this issue, Fernando~et~al.~\cite{fernando2024mocoplus} proposed MoCo+, an extension of MoCo that corrects past gradient estimates using gradient differences computed at two consecutive iterates with the same batch of samples.
Under assumptions that include mean-squared smoothness of the component gradients, MoCo+ can achieve \(\mathcal R_K=O(K^{-2/3}\log K)\) and \(\mathcal C_K=\nobreak O(K^{-1/3})\).

Methods in the second category use stochastic iterations to approximately solve the full-gradient subproblem~\eqref{eq:full-gradient-direction}.
When we express~\eqref{eq:full-gradient-direction} as a minimum-norm problem in the combination weights and expand the squared norm, we see that the weight update requires pairwise inner products of the full gradients.
Estimating both gradients from the same batch of samples generally yields a biased estimate of their inner product.
In MoDo, Chen~et~al.~\cite{chen2023threeway,chen2024threeway} therefore used two independent draws to obtain unbiased estimates of these inner products and updated the weights with one projected stochastic gradient step per iteration.
The convergence analysis of MoDo does not require the assumption in~\mbox{\cite[Theorem~4]{fernando2023moco}} that the objective values are bounded along the sequence of iterates.
Chen~et~al.~\cite{chen2024threeway} likewise obtained \(\mathcal R_K=\nobreak O(1/\sqrt K)\) when the step sizes for the iterate and weight updates were both \(\Theta(1/\sqrt K)\).
For this choice of step sizes, however, the result does not guarantee that \(\mathcal C_K\) also converges to zero.
SDMGrad, proposed by Xiao~et~al.~\cite{xiao2023direction}, also uses double sampling and allows multiple weight updates at the same iterate to solve the direction subproblem more accurately.
SDMGrad requires two independent draws for each inner update and an additional draw to construct the search direction once the weights have been computed.
Inspired by SDMGrad, Yang~et~al.~\cite{yang2026mirror} reformulated~\eqref{eq:full-gradient-direction} as a saddle-point problem in the direction and the weights and proposed MSMD.
MSMD uses stochastic mirror descent to update the direction and the weights simultaneously, requiring only one draw per inner iteration.
With an outer step size of \(1/\sqrt K\) and \(K^2\) inner iterations per outer iteration, MSMD achieves \(\mathcal R_K=\nobreak O(1/\sqrt K)\) and \(\mathcal C_K=\nobreak O(1/K)\).

The first two approaches construct the search direction using past information and stochastic iterations, respectively.
Methods in the third category retain the direction subproblem~\eqref{eq:smg-direction} used in SMG and apply variance reduction techniques from stochastic optimization to directly improve the accuracy of the gradient estimate for each objective.
In the next subsection, we discuss these methods in detail.

\subsection{Variance reduction algorithms for stochastic multiobjective optimization}\label{sec:variance-reduction}

We first examine how errors in the gradient estimates affect the directional derivatives of the objective functions along~\(d_k\).
The optimality conditions for subproblem~\eqref{eq:smg-direction} yield \((g_k^i)^{\mathsf T}d_k\leq-\lVert d_k\rVert^2\) for all \(i\in[m]\).
Thus, the directional derivative of \(f^i\) at \(x_k\) along \(d_k\) satisfies
\begin{equation}
  \nabla f^i(x_k)^{\mathsf T}d_k
  \leq -\lVert d_k\rVert^2
  +\bigl(\nabla f^i(x_k)-g_k^i\bigr)^{\mathsf T}d_k,\qquad i\in[m].
  \label{eq:directional-derivative-bound}
\end{equation}
Applying the Cauchy--Schwarz inequality to the inner product in~\eqref{eq:directional-derivative-bound} and taking the maximum over \(i\in[m]\), we obtain
\[
  \max_{i\in[m]}\nabla f^i(x_k)^{\mathsf T}d_k
  \leq -\lVert d_k\rVert
  \left(\lVert d_k\rVert-
  \max_{i\in[m]}\lVert g_k^i-\nabla f^i(x_k)\rVert\right).
\]
If the error in each gradient estimate has norm less than \(\lVert d_k\rVert\), the right-hand side is negative, so \(d_k\) is a common descent direction for problem~\eqref{prob:finite-sum}.

Verifying this condition directly requires the full gradient of each objective, so we consider how to control the errors in the mean-square sense.
Let \(\mathcal F_k\) be the \(\sigma\)-algebra generated by the initial point and all sampling outcomes prior to the first draw at iteration \(k\), and write \(\E_k[\cdot]=\E[\cdot\mid\mathcal F_k]\).
If \(\E_k[g_k^i]=\nabla f^i(x_k)\), then the conditional mean squared error of \(g_k^i\) equals its conditional variance.
Previous studies have used two strategies, recursive estimation~\cite{liu2025stimulus} and adaptive sampling~\cite{zhao2024assmg}, to reduce the mean squared errors of the gradient estimates.

In single-objective finite-sum optimization, Fang~et~al.~\cite{fang2018spider} proposed SPIDER, a method for recursive gradient estimation.
To estimate the change in the full gradient, SPIDER computes the difference between the mini-batch gradients at two consecutive iterates using the same batch of samples.
It then uses this difference to update the previous gradient estimate.
If all component gradients are Lipschitz continuous, the conditional variance of this gradient difference can be bounded in terms of the squared distance between the two iterates.
Thus, when the two iterates are sufficiently close, the change in the full gradient can be estimated accurately from relatively few samples.
Building on this idea, Liu~et~al.~\cite{liu2025stimulus} proposed STIMULUS, which updates the gradient estimate for each objective recursively.
To limit the accumulation of estimation errors, STIMULUS recomputes the full gradients at the beginning of each cycle.
Let \(q\) denote the cycle length and \(\mathcal B_k\) the batch used for the recursive update at iteration \(k\).
For each objective \(i\in[m]\), the gradient estimate is
\[
  v_k^i=
  \begin{cases}
    \nabla f^i(x_k), & k\equiv 0\pmod q,\\[5pt]
    \displaystyle v_{k-1}^i+
    \frac{1}{\lvert\mathcal B_k\rvert}\sum_{j\in\mathcal B_k}
    \bigl(\nabla f_j^i(x_k)-\nabla f_j^i(x_{k-1})\bigr),
    & k\not\equiv 0\pmod q.
  \end{cases}
\]
STIMULUS replaces \(g_k^i\) with \(v_k^i\) in subproblem~\eqref{eq:smg-direction}.
The resulting search direction is the negative of the minimum-norm convex combination of the gradient estimates.
In the smooth nonconvex setting, if at least one objective function is bounded below, choosing \(q=\lvert\mathcal B_k\rvert=\lceil\sqrt N\rceil\) and a suitable constant step size yields \(\mathcal R_K=O(1/K)\) for STIMULUS, matching the convergence rate of full-gradient MGDA~\cite{liu2025stimulus}.
However, when \(N\) is large, the sampling cost remains high even if STIMULUS computes the full gradient of each objective only once every \(q\) iterations.

Another way to reduce the sampling cost is to adapt the batch size to the accuracy of the gradient estimate.
In single-objective optimization, Byrd~et~al.~\cite{byrd2012sample} linked the choice of batch size to a descent condition for the search direction.
Specifically, consider the finite-sum problem with objective~function
\[
  f(x)=\frac{1}{N}\sum_{j=1}^{N}f_j(x).
\]
For a batch \(S_k\) drawn at iteration \(k\), the mini-batch gradient is
\[
  g_k=\frac{1}{\lvert S_k\rvert}\sum_{j\in S_k}\nabla f_j(x_k).
\]
For any \(\theta\in(0,1)\), if \(g_k\neq 0\) and
\[
  \lVert g_k-\nabla f(x_k)\rVert\leq\theta\lVert g_k\rVert,
\]
then~\eqref{eq:directional-derivative-bound} yields
\[
  \nabla f(x_k)^{\mathsf T}(-g_k)
  \leq -(1-\theta)\lVert g_k\rVert^2<0,
\]
so \(-g_k\) is a descent direction for \(f\) at \(x_k\).
However, verifying this relative error condition directly requires computing the full gradient \(\nabla f(x_k)\).
Byrd~et~al.~\cite{byrd2012sample} therefore used the sample variance of the component gradients in the current batch to estimate the mean squared error of \(g_k\).
Under uniform sampling without replacement, the finite population correction can be neglected when \(\lvert S_k\rvert\ll N\).
This yields the following empirical test
\[
  \frac{1}{\lvert S_k\rvert}\operatorname{Var}_{j\in S_k}\!\bigl(\nabla f_j(x_k)\bigr)
  \leq \theta^2\lVert g_k\rVert^2,
\]
where
\[
  \operatorname{Var}_{j\in S_k}\!\bigl(\nabla f_j(x_k)\bigr)
  =\frac{1}{\lvert S_k\rvert-1}\sum_{j\in S_k}\lVert\nabla f_j(x_k)-g_k\rVert^2,
  \qquad \lvert S_k\rvert\geq 2.
\]
If the test fails, additional samples are drawn at the current iterate and the mini-batch gradient is recomputed.

In the multiobjective case, all objectives share the same search direction~\(d_k\).
As~\eqref{eq:directional-derivative-bound} shows, however, whether \(d_k\) is a descent direction for \(f^i\) also depends on the accuracy of the gradient estimate~\(g_k^i\).
Zhao~et~al.~\cite{zhao2024assmg} proposed ASSMG, which incorporates the adaptive sampling strategy of Byrd~et~al.~\cite{byrd2012sample} into SMG.
At iteration \(k\), ASSMG uses the same batch of samples for all objectives, with \(S_k^i=S_k\) for every \(i\in[m]\).
It determines the common batch size for the next iteration based on the accuracy of the gradient estimate for each objective.
Zhao~et~al.~\cite{zhao2024assmg} required the gradient estimates to satisfy
\begin{equation}
  \E_k\!\left[\lVert g_k^i-\nabla f^i(x_k)\rVert^2\right]
  \leq \theta^2\min\!\left\{\lVert d_k^\star\rVert^2,\lVert d_k^\star\rVert^4\right\},
  \qquad i\in[m],\quad \theta>0.
  \label{cond:assmg}
\end{equation}
Suppose that the objective gradients are uniformly bounded on an open set containing the iterates and that the optimal combination weights are Lipschitz continuous with respect to these gradients.
Under these assumptions, Zhao~et~al.~\cite{zhao2024assmg} proved that~\eqref{cond:assmg} suffices to bound both the conditional second moment of the stochastic search direction and the norm of its bias by constant multiples of \(\lVert d_k^\star\rVert^2\).
However, \eqref{cond:assmg} is difficult to verify directly because both sides involve full gradients.

In practice, ASSMG first computes the mini-batch gradient of each objective using the current batch~\(S_k\).
It then solves subproblem~\eqref{eq:smg-direction} and updates the iterate along the resulting direction~\(d_k\).
Drawing on the variance test of Byrd~et~al.~\cite{byrd2012sample}, Zhao~et~al.~\cite{zhao2024assmg} estimate the conditional mean squared error on the left-hand side of~\eqref{cond:assmg} for each objective by dividing the sample variance of its component gradients by \(\lvert S_k\rvert\).
On the right-hand side, they approximate \(\lVert d_k^\star\rVert\) by \(\lVert d_k\rVert\).
For $ \lvert S_k\rvert\geq 2 $, this yields the following empirical test for each objective
\begin{equation}
  \frac{\displaystyle\sum_{j\in S_k}
  \bigl\lVert\nabla f_j^i(x_k)-g_k^i\bigr\rVert^2}
  {(\lvert S_k\rvert-1)\lvert S_k\rvert}
  \leq \theta^2\min\!\left\{\lVert d_k\rVert^2,\lVert d_k\rVert^4\right\},
  \qquad i\in[m].
  \label{test:assmg}
\end{equation}
If all objectives pass the test in~\eqref{test:assmg}, ASSMG leaves the batch size unchanged, so that \(\lvert S_{k+1}\rvert=\lvert S_k\rvert\).
Otherwise, if \(d_k\neq 0\), it sets \(\lvert S_{k+1}\rvert=\lceil\rho\lvert S_k\rvert\rceil\), where \(\rho\) is the maximum over \(i\in[m]\) of the ratio of the left-hand side of~\eqref{test:assmg} to its right-hand side~\cite{zhao2024assmg}.
The right-hand side of~\eqref{test:assmg} is the same for all objectives, whereas the left-hand side for objective \(i\) is proportional to the sample variance of its component gradients.
Thus, although ASSMG tests the accuracy of each gradient estimate separately, the objective with the largest sample variance determines the increase in the common batch size.
When the variances of the component gradients differ substantially across objectives, this increase also applies to objectives that need only a few samples to attain the required accuracy, resulting in oversampling.
\section{The per-objective adaptive stochastic multigradient~algorithm}\label{sec:method}

To reduce redundant sampling for low-variance objectives, we consider how to select the batch size for each objective separately.
For a prescribed level of accuracy in the gradient estimates, objectives with higher variance in their component gradients typically require more samples.
Before selecting the batch sizes, we must therefore determine the accuracy required of each gradient estimate to ensure that all objective function values decrease simultaneously in expectation.
To derive this accuracy requirement, let \(\Delta_k^i=g_k^i-\nabla f^i(x_k)\) denote the error in the gradient estimate for objective \(i\) at \(x_k\).
Taking conditional expectations in~\eqref{eq:directional-derivative-bound} and applying the Cauchy--Schwarz inequality to the inner product, we obtain
\begin{equation}
  \E_k\!\left[\nabla f^i(x_k)^{\mathsf T}d_k\right]
  \leq -\E_k\lVert d_k\rVert^2
  +\sqrt{\E_k\lVert\Delta_k^i\rVert^2}\,\sqrt{\E_k\lVert d_k\rVert^2},
  \qquad i\in[m].
  \label{eq:conditional-directional-derivative-bound}
\end{equation}
It follows that the directional derivative of \(f^i\) along \(d_k\) has negative conditional expectation whenever \(\E_k\lVert\Delta_k^i\rVert^2<\E_k\lVert d_k\rVert^2\).
All gradient estimates meet this accuracy requirement simultaneously if the sum of their conditional mean squared errors is less than \(\E_k\lVert d_k\rVert^2\).
Given \(\theta\in(0,1)\), we require the error term on the right-hand side of~\eqref{eq:conditional-directional-derivative-bound} to be at most \(\theta\E_k\lVert d_k\rVert^2\) for each objective.
For this purpose, it suffices to impose
\begin{equation}
  \sum_{i\in[m]}\E_k\lVert\Delta_k^i\rVert^2
  \leq \theta^2\,\E_k\lVert d_k\rVert^2.
  \label{eq:sum-conditional-mse}
\end{equation}
Since all terms on the left-hand side of~\eqref{eq:sum-conditional-mse} are nonnegative, we have \(\E_k\lVert\Delta_k^i\rVert^2\leq\theta^2\E_k\lVert d_k\rVert^2\) for every \(i\in[m]\).
Substituting this bound into~\eqref{eq:conditional-directional-derivative-bound} yields \(\E_k[\nabla f^i(x_k)^{\mathsf T}d_k]\leq-(1-\theta)\E_k\lVert d_k\rVert^2\).
Thus, if \(\E_k\lVert d_k\rVert^2>0\), the directional derivative of each objective function along \(d_k\) has negative conditional expectation.

Condition~\eqref{eq:sum-conditional-mse} bounds only the sum of the conditional mean squared errors.
To select the batch size for each objective separately, we must allocate this error tolerance among the objectives.
If we divide the tolerance equally, high-variance objectives typically require more samples to attain the same accuracy.
To reduce the sampling cost, we allow larger errors for high-variance objectives by allocating the tolerance in proportion to the standard deviations of the component gradients.
To make this allocation precise, assume that \(N\geq 2\).
For each \(i\in[m]\), we define the variance of the component gradients of \(f^i\) at \(x_k\) by
\begin{equation}
  \begin{aligned}
    \sigma_i^2(x_k)
    &=\operatorname{Var}_{j\in[N]}\!\bigl(\nabla f_j^i(x_k)\bigr)\\
    &=\frac{1}{N-1}\sum_{j=1}^{N}
    \bigl\lVert\nabla f_j^i(x_k)-\nabla f^i(x_k)\bigr\rVert^2,
  \end{aligned}
  \label{eq:component-gradient-variance}
\end{equation}
where \(\sigma_i(x_k)\) denotes the corresponding standard deviation.\ %
If \(\sum_{\ell\in[m]}\!\sigma_\ell(x_k)\!>\!\nobreak 0\), we thus require the mini-batch gradients ultimately used at iteration \(k\) to satisfy the following per-objective variance reduction condition
\begin{equation*}
  \E_k\lVert\Delta_k^i\rVert^2
  \leq \frac{\sigma_i(x_k)}{\displaystyle\sum_{\ell\in[m]}\sigma_\ell(x_k)}
  \,\theta^2\,\E_k\lVert d_k\rVert^2,
  \qquad i\in[m].
  \tag{T}\label{cond:variance}
\end{equation*}
Since the ratios in~\eqref{cond:variance} sum to one, we obtain~\eqref{eq:sum-conditional-mse} by summing both sides over \(i\in[m]\).
If \(\sigma_i(x_k)=0\) for all \(i\in[m]\), it follows from~\eqref{eq:component-gradient-variance} that the mini-batch gradient of each objective equals its full gradient for any choice of samples.
In this case, \eqref{eq:sum-conditional-mse} still holds, and~\eqref{cond:variance} is satisfied by convention.

For the finite-sum problem~\eqref{prob:finite-sum}, computing the full gradient of each objective eliminates all errors in the gradient estimates, so~\eqref{cond:variance} can always be satisfied.
When \(N\) is large, however, we seek to satisfy~\eqref{cond:variance} using mini-batch gradients whenever possible.
As the iterates approach a Pareto stationary point, the accuracy requirements for the gradient estimates become more stringent, and the required batch sizes may increase accordingly.
For example, when \(\lVert d_k^\star\rVert<1\), condition~\eqref{cond:assmg} for ASSMG bounds the sum of the conditional mean squared errors across objectives by \(m\theta^2\lVert d_k^\star\rVert^4\).
In contrast, Lemma~\ref{lem:direction-moment-bounds} in Section~\ref{sec:convergence} shows that under~\eqref{cond:variance}, the upper bound \(\theta^2\E_k\lVert d_k\rVert^2\) in~\eqref{eq:sum-conditional-mse} is of the same order as \(\lVert d_k^\star\rVert^2\).
Thus, near Pareto stationary points, condition~\eqref{cond:variance} relaxes the bound on this sum.

Based on these observations, we propose the per-objective adaptive stochastic multigradient algorithm (PASMG).
At iteration \(k\), we use condition~\eqref{cond:variance} to determine the batch size for each objective separately.
Let \(S_k^i\) denote the batch ultimately used for objective \(i\) and \(g_k^i\) the corresponding mini-batch gradient.
Using these gradients, we solve subproblem~\eqref{eq:smg-direction} in its equivalent minimum-norm form to obtain a vector of optimal combination weights \(\lambda_k\in\Delta_m\).
The resulting search direction is
\[
  d_k=-\sum_{i\in[m]}\lambda_{k,i}\,g_k^i,
\]
and we use a constant step size \(\alpha>0\) to update the iterate according to
\begin{equation}
  x_{k+1}=x_k+\alpha d_k.
  \label{eq:pasmg-update}
\end{equation}
Algorithm~\ref{alg:pasmg} summarizes the procedure.

\begin{algorithm}[H]
  \captionsetup{font=footnotesize,labelfont=bf,labelsep=quad,singlelinecheck=false}
  \caption{Per-objective adaptive stochastic multigradient algorithm~(PASMG)}
  \label{alg:pasmg}
  \small
  \algrenewcommand\algorithmicrequire{\textbf{Input}}
  \algrenewcommand\algorithmicensure{\textbf{Output}}
  \begin{algorithmic}
    \Require \(\theta\in(0,1),\quad \alpha>0,\quad K\geq 1.\)
    \item[\textbf{Initialization}] Choose \(x_0\in\R^n\).
    \For{\(k=0,\ldots,K-1\)}
      \begin{enumerate}
        \setlength{\itemsep}{0.35em}
        \item Choose \(S_k^i\) for each \(i\in[m]\) so that the resulting mini-batch gradients satisfy condition~\eqref{cond:variance}.
        \item Compute \(\displaystyle g_k^i=\frac{1}{\lvert S_k^i\rvert}
          \sum_{j\in S_k^i}\nabla f_j^i(x_k),\quad i\in[m].\)
        \item Find \(\displaystyle \lambda_k\in\argmin_{\lambda\in\Delta_m}
          \frac{1}{2}\left\lVert\sum_{i\in[m]}\lambda_i g_k^i\right\rVert^2\)
          and set \(\displaystyle d_k=-\sum_{i\in[m]}\lambda_{k,i}\,g_k^i.\)
        \item Set \(x_{k+1}=x_k+\alpha d_k\).
      \end{enumerate}
    \EndFor
    \Ensure \(x_K\).
  \end{algorithmic}
\end{algorithm}

In Algorithm~\ref{alg:pasmg}, we require the mini-batch gradients ultimately used at each iteration to satisfy condition~\eqref{cond:variance} but do not yet specify how to choose the batch size for each objective.
In Section~\ref{sec:convergence}, we first analyze the convergence of Algorithm~\ref{alg:pasmg}.
In Section~\ref{sec:sample-sizes}, we then present separate theoretical rules for selecting batch sizes to satisfy condition~\eqref{cond:variance} under independent uniform sampling with replacement and uniform sampling without replacement.
Using these rules, we derive an upper bound on the total number of samples required per iteration to estimate all objective gradients.
Both rules depend on the full-gradient direction and the variance of the component gradients for each objective.
In Section~\ref{sec:implementation}, we therefore use sample variances to develop a per-objective rule for increasing batch sizes.
\section{Analysis of convergence and sample complexity}\label{sec:analysis}

\begingroup
\emergencystretch=1em
In this section, we analyze the convergence of Algorithm~\ref{alg:pasmg} under \mbox{condition}~\eqref{cond:variance} and derive an upper bound on the total number of samples per~iteration.
We begin with the following two assumptions on the objective~functions.\par

\begin{assumption}[Smoothness]\label{ass:smoothness}
All objective gradients are Lipschitz continuous with a common constant \(L>0\), i.e.,
\begin{equation}
  \lVert\nabla f^i(x)-\nabla f^i(y)\rVert\leq L\lVert x-y\rVert,
  \qquad \forall i\in[m],\quad \forall x,y\in\mathbb R^n.
  \label{eq:objective-smoothness}
\end{equation}
\end{assumption}

\begin{assumption}[Lower boundedness]\label{ass:lower-boundedness}
For at least one \(i\in[m]\), \(f^i\) is \mbox{bounded below} on \(\mathbb R^n\), i.e.,
\begin{equation}
  \inf_{x\in\mathbb R^n} f^i(x)>-\infty.
  \label{eq:objective-lower-bound}
\end{equation}
\end{assumption}
\endgroup

Assumption~\ref{ass:smoothness} is a standard smoothness condition in the convergence analysis of first-order methods.
In the nonconvex setting, Fernando et~al.~\cite{fernando2023moco} also assumed Lipschitz continuity of the objective functions themselves in their analysis of MoCo, whereas Chen et~al.~\cite{chen2023threeway,chen2024threeway} imposed this condition on both the component functions and their gradients in their analysis of MoDo.
Since a differentiable Lipschitz continuous function has a bounded gradient, these assumptions yield uniform bounds on the objective gradients and the component gradients, respectively.
Our convergence analysis, however, requires neither bound.
In analyzing the convergence rate of ASSMG, Zhao et~al.~\cite{zhao2024assmg} assumed that all objective functions are bounded below and that the iterates remain in a compact set.
We require only that at least one objective function be bounded below and impose no boundedness assumption on the iterates.
We next apply the optimality conditions for the direction subproblem and \mbox{condition}~\eqref{cond:variance} directly to analyze how errors in the gradient estimates affect the search direction.

\subsection{Convergence analysis}\label{sec:convergence}

In this subsection, we establish the convergence rates of \(\mathcal R_K\) and \(\mathcal C_K\) for Algorithm~\ref{alg:pasmg}.
The algorithm updates \(x_k\) along the stochastic search direction \(d_k\), whereas \(\mathcal R_K\) in~\eqref{eq:average-squared-norm} is defined in terms of the squared norm of the full-gradient direction \(d_k^\star\).
We therefore begin by comparing the solutions of subproblems~\eqref{eq:full-gradient-direction} and~\eqref{eq:smg-direction} to examine how errors in the per-objective gradient estimates affect the difference between \(\lVert d_k\rVert\) and \(\lVert d_k^\star\rVert\).

\begin{lemma}\label{lem:direction-norm-difference}
Given an iterate \(x_k\), choose any nonempty batch \(S_k^i\) for each objective \(i\in[m]\).
Let \(g_k^i\) denote the corresponding mini-batch gradient and \(\Delta_k^i=g_k^i-\nabla f^i(x_k)\) the error in the gradient estimate.
Let \(d_k^\star\) and \(d_k\) be the solutions of subproblems~\eqref{eq:full-gradient-direction} and~\eqref{eq:smg-direction}, respectively.
Then \((g_k^i)^{\mathsf T}d_k\leq-\lVert d_k\rVert^2\) for all \(i\in[m]\).
Moreover,
\begin{equation}
  \bigl\lvert\,\lVert d_k\rVert-\lVert d_k^\star\rVert\,\bigr\rvert
  \leq \max_{i\in[m]}\lVert\Delta_k^i\rVert
  \leq \left(\sum_{i\in[m]}\lVert\Delta_k^i\rVert^2\right)^{1/2}.
  \label{eq:direction-norm-difference}
\end{equation}
\end{lemma}

\begin{proof}
The minimum-norm form of subproblem~\eqref{eq:smg-direction} shows that \(-d_k\) is the projection of the origin onto \(\operatorname{conv}\{g_k^1,\ldots,g_k^m\}\).
The optimality condition for this projection gives
\[
  \langle -d_k,g_k^i+d_k\rangle\geq 0,\qquad i\in[m],
\]
or, equivalently,
\[
  (g_k^i)^{\mathsf T}d_k\leq-\lVert d_k\rVert^2,\qquad i\in[m].
\]

To prove~\eqref{eq:direction-norm-difference}, we use the minimum-norm formulation of~\eqref{eq:smg-direction} to write
\begin{equation}
  \lVert d_k\rVert=\min_{\lambda\in\Delta_m}
  \left\lVert\sum_{i\in[m]}\lambda_i g_k^i\right\rVert,
  \label{eq:stochastic-direction-min-norm}
\end{equation}
and the analogous formulation of~\eqref{eq:full-gradient-direction} gives
\begin{equation}
  \lVert d_k^\star\rVert=\min_{\lambda\in\Delta_m}
  \left\lVert\sum_{i\in[m]}\lambda_i\nabla f^i(x_k)\right\rVert.
  \label{eq:full-direction-min-norm}
\end{equation}
If \(\lambda_k^\star\) is a vector of optimal combination weights for~\eqref{eq:full-direction-min-norm}, then the full-gradient direction is
\begin{equation}
  d_k^\star=-\sum_{i\in[m]}\lambda_{k,i}^\star\nabla f^i(x_k).
  \label{eq:full-direction-weights}
\end{equation}
\setlength{\jot}{5pt}
Using the optimal weights \(\lambda_k\) from~\eqref{eq:stochastic-direction-min-norm} to bound \(\lVert d_k^\star\rVert\), we obtain
\begin{equation}
  \begin{aligned}
    \lVert d_k^\star\rVert
    &\leq \Bigl\lVert\sum\nolimits_{i\in[m]}\lambda_{k,i}\nabla f^i(x_k)\Bigr\rVert\\
    &=\Bigl\lVert\sum\nolimits_{i\in[m]}\lambda_{k,i}(g_k^i-\Delta_k^i)\Bigr\rVert\\
    &=\Bigl\lVert-d_k-\sum\nolimits_{i\in[m]}\lambda_{k,i}\Delta_k^i\Bigr\rVert\\
    &\leq \lVert d_k\rVert+\sum\nolimits_{i\in[m]}\lambda_{k,i}\lVert\Delta_k^i\rVert\\
    &\leq \lVert d_k\rVert+\max_{i\in[m]}\lVert\Delta_k^i\rVert,
  \end{aligned}
  \label{eq:full-direction-norm-upper}
\end{equation}
where the first inequality holds because \(\lambda_k\) is feasible for~\eqref{eq:full-direction-min-norm}, and the second follows from the triangle inequality.
For the last inequality, note that the weights \(\lambda_{k,i}\) are nonnegative and sum to one, so the weighted average of the error norms cannot exceed their maximum.

For the reverse bound, we take \(\lambda=\lambda_k^\star\) in~\eqref{eq:stochastic-direction-min-norm} and apply the same argument using~\eqref{eq:full-direction-weights} to obtain
\begin{equation}
  \begin{aligned}
    \lVert d_k\rVert
    &\leq \Bigl\lVert\sum\nolimits_{i\in[m]}\lambda_{k,i}^\star g_k^i\Bigr\rVert\\
    &=\Bigl\lVert\sum\nolimits_{i\in[m]}\lambda_{k,i}^\star
       \bigl(\nabla f^i(x_k)+\Delta_k^i\bigr)\Bigr\rVert\\
    &=\Bigl\lVert-d_k^\star+\sum\nolimits_{i\in[m]}\lambda_{k,i}^\star\Delta_k^i\Bigr\rVert\\
    &\leq \lVert d_k^\star\rVert+\sum\nolimits_{i\in[m]}\lambda_{k,i}^\star\lVert\Delta_k^i\rVert\\
    &\leq \lVert d_k^\star\rVert+\max_{i\in[m]}\lVert\Delta_k^i\rVert,
  \end{aligned}
  \label{eq:stochastic-direction-norm-upper}
\end{equation}
where the first equality follows from the definition of \(\Delta_k^i\) and the second from~\eqref{eq:full-direction-weights}.
Combining~\eqref{eq:full-direction-norm-upper} and~\eqref{eq:stochastic-direction-norm-upper}, we obtain
\begin{align*}
  \bigl\lvert\,\lVert d_k\rVert-\lVert d_k^\star\rVert\,\bigr\rvert
  &\leq \max_{i\in[m]}\lVert\Delta_k^i\rVert\\
  &=\left(\max_{i\in[m]}\lVert\Delta_k^i\rVert^2\right)^{1/2}\\
  &\leq \left(\sum_{i\in[m]}\lVert\Delta_k^i\rVert^2\right)^{1/2}.\qedhere
\end{align*}
\end{proof}

To estimate the expected one-step decrease in each objective function, we need to examine the error term \(-\langle\Delta_k^i,d_k\rangle\) on the right-hand side of~\eqref{eq:directional-derivative-bound}.
In the next lemma, we first use condition~\eqref{cond:variance} to bound the conditional expectation of this term from above.
We then combine~\eqref{cond:variance} with Lemma~\ref{lem:direction-norm-difference} to show that the conditional second moment of the stochastic search direction, \(\E_k\lVert d_k\rVert^2\), is of the same order as \(\lVert d_k^\star\rVert^2\).

\begin{lemma}\label{lem:direction-moment-bounds}
Let \(\theta\in(0,1)\).
If the mini-batch gradients ultimately used at iteration \(k\) of Algorithm~\ref{alg:pasmg} satisfy condition~\eqref{cond:variance}, then
\begin{equation}
  -\E_k\!\left[\langle\Delta_k^i,d_k\rangle\right]
  \leq \theta\,\E_k\lVert d_k\rVert^2,\qquad i\in[m].
  \label{eq:conditional-error-term-bound}
\end{equation}
Moreover, we have the two-sided bound
\begin{equation}
  (1-\theta)^2\,\E_k\lVert d_k\rVert^2
  \leq \lVert d_k^\star\rVert^2
  \leq (1+\theta)^2\,\E_k\lVert d_k\rVert^2.
  \label{eq:direction-moment-bounds}
\end{equation}
\end{lemma}

\begin{proof}
\setlength{\jot}{5pt}
For any \(i\in[m]\), we have
\[
  \begin{aligned}
    -\E_k\!\left[\langle\Delta_k^i,d_k\rangle\right]
    &\leq \E_k\!\left[\lVert\Delta_k^i\rVert\,\lVert d_k\rVert\right]\\
    &\leq \left(\E_k\lVert\Delta_k^i\rVert^2\right)^{1/2}
           \left(\E_k\lVert d_k\rVert^2\right)^{1/2}\\
    &\leq \theta\,\E_k\lVert d_k\rVert^2,
  \end{aligned}
\]
where the first inequality follows from the Cauchy--Schwarz inequality and the second from its conditional version.
For the last inequality, note that~\eqref{cond:variance} implies~\eqref{eq:sum-conditional-mse}.
Since all terms on the left-hand side of~\eqref{eq:sum-conditional-mse} are nonnegative, we have \(\E_k\lVert\Delta_k^i\rVert^2\leq\theta^2\E_k\lVert d_k\rVert^2\).
This proves~\eqref{eq:conditional-error-term-bound}.

To prove~\eqref{eq:direction-moment-bounds}, we first note that the conditional \(L^2\) norm of \(\lVert d_k\rVert-\lVert d_k^\star\rVert\) satisfies
\begin{equation}
  \begin{aligned}
    \left(\E_k\!\left[\bigl(\lVert d_k\rVert-\lVert d_k^\star\rVert\bigr)^2\right]\right)^{1/2}
    &\leq \left(\sum_{i\in[m]}\E_k\lVert\Delta_k^i\rVert^2\right)^{1/2}\\
    &\leq \theta\left(\E_k\lVert d_k\rVert^2\right)^{1/2},
  \end{aligned}
  \label{eq:conditional-norm-difference-bound}
\end{equation}
where the first inequality follows from~\eqref{eq:direction-norm-difference} and the second from~\eqref{eq:sum-conditional-mse}.
Since the full-gradient direction \(d_k^\star\) is determined by \(x_k\), its norm is \(\mathcal F_k\)-measurable.
Applying the reverse triangle inequality for the conditional \(L^2\) norm and then using~\eqref{eq:conditional-norm-difference-bound}, we obtain
\[
  \begin{aligned}
    \left|\left(\E_k\lVert d_k\rVert^2\right)^{1/2}-\lVert d_k^\star\rVert\right|
    &\leq \left(\E_k\!\left[\bigl(\lVert d_k\rVert-\lVert d_k^\star\rVert\bigr)^2\right]\right)^{1/2}\\
    &\leq \theta\left(\E_k\lVert d_k\rVert^2\right)^{1/2},
  \end{aligned}
\]
which we rearrange to obtain
\[
  (1-\theta)\left(\E_k\lVert d_k\rVert^2\right)^{1/2}
  \leq \lVert d_k^\star\rVert
  \leq (1+\theta)\left(\E_k\lVert d_k\rVert^2\right)^{1/2}.
\]
Since \(0<\theta<1\), all three quantities are nonnegative, so squaring them gives~\eqref{eq:direction-moment-bounds}.
\end{proof}

Combining Assumption~\ref{ass:smoothness} with Lemma~\ref{lem:direction-moment-bounds}, we next estimate the expected one-step decrease in each objective function when a constant step size is used.

\begin{lemma}\label{lem:expected-one-step-decrease}
Suppose that Assumption~\ref{ass:smoothness} holds and let \(\theta\in(0,1)\).
If the mini-batch gradients ultimately used at each iteration of Algorithm~\ref{alg:pasmg} satisfy condition~\eqref{cond:variance} and the constant step size \(\alpha\) lies in \(\left(0,\frac{1-\theta}{L}\right]\), then for all \(k\in\{0,\ldots,K-1\}\) and \(i\in[m]\), we have
\begin{equation}
  \E_k\!\left[f^i(x_{k+1})\right]
  \leq f^i(x_k)-\frac{\alpha(1-\theta)}{2}\,\E_k\lVert d_k\rVert^2,
  \label{eq:one-step-decrease-stochastic}
\end{equation}
which, together with~\eqref{eq:direction-moment-bounds}, yields
\begin{equation}
  \E_k\!\left[f^i(x_{k+1})\right]
  \leq f^i(x_k)-\frac{\alpha(1-\theta)}{2(1+\theta)^2}\,\lVert d_k^\star\rVert^2.
  \label{eq:one-step-decrease-full}
\end{equation}
\end{lemma}

\begin{proof}
\emergencystretch=1em
\postdisplaypenalty=10000
Fix \(k\in\{0,\ldots,K-1\}\) and \(i\in[m]\).
Assumption~\ref{ass:smoothness} and the \mbox{update}~\eqref{eq:pasmg-update}~give
\[
  \begin{aligned}
    f^i(x_{k+1})
    &\leq f^i(x_k)+\alpha\langle\nabla f^i(x_k),d_k\rangle
      +\frac{L\alpha^2}{2}\lVert d_k\rVert^2\\
    &\leq f^i(x_k)-\alpha\lVert d_k\rVert^2-\alpha\langle\Delta_k^i,d_k\rangle
      +\frac{L\alpha^2}{2}\lVert d_k\rVert^2,
  \end{aligned}
\]
where the second inequality follows from~\eqref{eq:directional-derivative-bound} and the definition of \(\Delta_k^i\).
\mbox{Applying~\(\E_k\)} to both sides and then using~\eqref{eq:conditional-error-term-bound}, we obtain
\[
  \begin{aligned}
    \E_k\!\left[f^i(x_{k+1})\right]
    &\leq f^i(x_k)-\alpha\left(1-\frac{L\alpha}{2}\right)\E_k\lVert d_k\rVert^2\\
    &\quad-\alpha\,\E_k\!\left[\langle\Delta_k^i,d_k\rangle\right]\\
    &\leq f^i(x_k)-\alpha\left(1-\theta-\frac{L\alpha}{2}\right)\E_k\lVert d_k\rVert^2.
  \end{aligned}
\]
The step size condition \(0<\alpha\leq(1-\theta)/L\) implies
\[
  \alpha\left(1-\theta-\frac{L\alpha}{2}\right)
  \geq \frac{\alpha(1-\theta)}{2},
\]
which proves~\eqref{eq:one-step-decrease-stochastic}.
The second inequality in~\eqref{eq:direction-moment-bounds} gives
\[
  \E_k\lVert d_k\rVert^2\geq \frac{\lVert d_k^\star\rVert^2}{(1+\theta)^2},
\]
which yields~\eqref{eq:one-step-decrease-full} upon substitution into~\eqref{eq:one-step-decrease-stochastic}.
\end{proof}

We now use Lemma~\ref{lem:expected-one-step-decrease} to derive the convergence rates of \(\mathcal R_K\) and \(\mathcal C_K\) for Algorithm~\ref{alg:pasmg}.
To this end, let
\[
  f_{\inf}^i=\inf_{x\in\mathbb R^n}f^i(x),\qquad i\in[m].
\]
By Assumption~\ref{ass:lower-boundedness}, \eqref{eq:objective-lower-bound} holds for at least one \(i\in[m]\).
Since~\eqref{eq:one-step-decrease-stochastic} holds for every objective function, we may choose \(i\) to minimize \(f^i(x_0)-f_{\inf}^i\) over the indices for which \(f^i\) is bounded below.
We therefore define
\begin{equation}
  D_0=\min_{\substack{i\in[m]\\ f_{\inf}^i>-\infty}}
  \bigl(f^i(x_0)-f_{\inf}^i\bigr).
  \label{eq:initial-gap}
\end{equation}

\begin{theorem}\label{thm:convergence-rates}
Suppose that Assumptions~\ref{ass:smoothness} and~\ref{ass:lower-boundedness} hold.
Let \(x_0\in\mathbb R^n\) be the initial point and fix \(\theta\in(0,1)\).
If the mini-batch gradients ultimately used at each iteration of Algorithm~\ref{alg:pasmg} satisfy condition~\eqref{cond:variance} and the constant step size \(\alpha\) lies in \(\left(0,\frac{1-\theta}{L}\right]\), then, for any integer \(K\geq 1\), the quantities defined in~\eqref{eq:average-squared-norm} and~\eqref{eq:average-direction-mse} satisfy the following bounds
\begin{equation}
  \mathcal R_K
  =\frac{1}{K}\sum_{k=0}^{K-1}\E\lVert d_k^\star\rVert^2
  \leq \frac{2(1+\theta)^2D_0}{\alpha(1-\theta)K},
  \label{eq:average-squared-norm-bound}
\end{equation}
and
\begin{equation}
  \mathcal C_K
  =\frac{1}{K}\sum_{k=0}^{K-1}\E\lVert d_k-d_k^\star\rVert^2
  \leq \frac{2\theta(2+\theta)D_0}{\alpha(1-\theta)K}.
  \label{eq:average-direction-mse-bound}
\end{equation}
\end{theorem}

\begin{proof}
\emergencystretch=1em
By Assumption~\ref{ass:lower-boundedness} and~\eqref{eq:initial-gap}, we can choose \(i_0\in[m]\) such that
\[
  f^{i_0}(x_0)-f_{\inf}^{i_0}=D_0.
\]
We set \(i=i_0\) in~\eqref{eq:one-step-decrease-stochastic}, take total expectations, and rearrange to obtain
\[
  \frac{\alpha(1-\theta)}{2}\,\E\lVert d_k\rVert^2
  \leq \E[f^{i_0}(x_k)]-\E[f^{i_0}(x_{k+1})].
\]
Summing over \(k=0,\ldots,K-1\) and simplifying, we obtain
\begin{equation}
  \begin{aligned}
    \frac{1}{K}\sum_{k=0}^{K-1}\E\lVert d_k\rVert^2
    &\leq \frac{2}{\alpha(1-\theta)K}
           \sum_{k=0}^{K-1}\bigl(\E[f^{i_0}(x_k)]-\E[f^{i_0}(x_{k+1})]\bigr)\\
    &=\frac{2\bigl(f^{i_0}(x_0)-\E[f^{i_0}(x_K)]\bigr)}
            {\alpha(1-\theta)K}\\
    &\leq \frac{2D_0}{\alpha(1-\theta)K}.
  \end{aligned}
  \label{eq:average-stochastic-direction-bound}
\end{equation}
We take total expectations in the second inequality of~\eqref{eq:direction-moment-bounds} and average over the first \(K\) iterations.
Combining the result with~\eqref{eq:average-stochastic-direction-bound} gives
\[
  \mathcal R_K
  \leq\frac{(1+\theta)^2}{K}\sum_{k=0}^{K-1}\E\lVert d_k\rVert^2
  \leq\frac{2(1+\theta)^2D_0}{\alpha(1-\theta)K},
\]
which proves~\eqref{eq:average-squared-norm-bound}.

We next bound the direction error in~\eqref{eq:average-direction-mse}.
By Lemma~\ref{lem:direction-norm-difference}, \((g_k^i)^{\mathsf T}d_k\leq-\lVert d_k\rVert^2\) for all \(i\in[m]\).
Summing these inequalities with the optimal weights \(\lambda_k^\star\) from~\eqref{eq:full-direction-min-norm} gives
\[
  \left\langle d_k,\sum_{i\in[m]}\lambda_{k,i}^\star g_k^i\right\rangle
  \leq -\lVert d_k\rVert^2,
\]
which, in view of~\eqref{eq:full-direction-weights} and the definition of \(\Delta_k^i\), is equivalent to
\[
  \lVert d_k\rVert^2-\langle d_k,d_k^\star\rangle
  \leq -\left\langle d_k,\sum_{i\in[m]}\lambda_{k,i}^\star\Delta_k^i\right\rangle.
\]
Similarly, the optimality conditions for~\eqref{eq:full-gradient-direction} give \(\nabla f^i(x_k)^{\mathsf T}d_k^\star\leq-\lVert d_k^\star\rVert^2\) for all \(i\in[m]\).
Summing these inequalities with the optimal weights \(\lambda_k\) from~\eqref{eq:stochastic-direction-min-norm}~gives
\[
  \left\langle d_k^\star,\sum_{i\in[m]}\lambda_{k,i}\nabla f^i(x_k)\right\rangle
  \leq -\lVert d_k^\star\rVert^2.
\]
Substituting \(\nabla f^i(x_k)=g_k^i-\Delta_k^i\) and using the definition of \(d_k\), we obtain
\[
  \lVert d_k^\star\rVert^2-\langle d_k,d_k^\star\rangle
  \leq \left\langle d_k^\star,\sum_{i\in[m]}\lambda_{k,i}\Delta_k^i\right\rangle.
\]
Let \(M_k=\max_{i\in[m]}\lVert\Delta_k^i\rVert\).
Adding the two resulting inequalities gives
\[
  \begin{aligned}
    \lVert d_k-d_k^\star\rVert^2
    &\leq -\left\langle d_k,\sum_{i\in[m]}\lambda_{k,i}^\star\Delta_k^i\right\rangle
          +\left\langle d_k^\star,\sum_{i\in[m]}\lambda_{k,i}\Delta_k^i\right\rangle\\
    &\leq \lVert d_k\rVert\left\lVert\sum_{i\in[m]}\lambda_{k,i}^\star\Delta_k^i\right\rVert
          +\lVert d_k^\star\rVert\left\lVert\sum_{i\in[m]}\lambda_{k,i}\Delta_k^i\right\rVert\\
    &\leq \bigl(\lVert d_k\rVert+\lVert d_k^\star\rVert\bigr)M_k,
  \end{aligned}
\]
where the second inequality follows from the Cauchy--Schwarz inequality.
The last inequality holds because \(\lambda_k,\lambda_k^\star\in\Delta_m\), so each weighted sum has norm at most \(M_k\).

We next bound the conditional second moment of \(M_k\). By definition,
\[
  \E_k M_k^2
  =\E_k\!\left[\max_{i\in[m]}\lVert\Delta_k^i\rVert^2\right]
  \leq\sum_{i\in[m]}\E_k\lVert\Delta_k^i\rVert^2
  \leq\theta^2\E_k\lVert d_k\rVert^2,
\]
where the last inequality follows from~\eqref{eq:sum-conditional-mse}.
Taking conditional expectations in the bound on \(\lVert d_k-d_k^\star\rVert^2\), we obtain
\[
  \begin{aligned}
    \E_k\lVert d_k-d_k^\star\rVert^2
    &\leq \E_k[\lVert d_k\rVert M_k]+\lVert d_k^\star\rVert\,\E_k M_k\\
    &\leq \left[\bigl(\E_k\lVert d_k\rVert^2\bigr)^{1/2}+\lVert d_k^\star\rVert\right]
           \bigl(\E_k M_k^2\bigr)^{1/2}\\
    &\leq \theta(2+\theta)\,\E_k\lVert d_k\rVert^2,
  \end{aligned}
\]
where the second inequality follows from the conditional Cauchy--Schwarz inequality.
For the last inequality, we use the upper bound on \(\lVert d_k^\star\rVert^2\) in~\eqref{eq:direction-moment-bounds} and the preceding bound on \(\E_k M_k^2\).
Finally, taking total expectations, averaging over the first \(K\) iterations, and using~\eqref{eq:average-stochastic-direction-bound}, we obtain
\[
  \mathcal C_K
  \leq \frac{\theta(2+\theta)}{K}
        \sum_{k=0}^{K-1}\E\lVert d_k\rVert^2
  \leq \frac{2\theta(2+\theta)D_0}{\alpha(1-\theta)K},
\]
which proves~\eqref{eq:average-direction-mse-bound}.
\end{proof}

Theorem~\ref{thm:convergence-rates} shows that, under condition~\eqref{cond:variance}, PASMG with a suitable constant step size achieves an \(O(1/K)\) convergence rate for both \(\mathcal R_K\) and \(\mathcal C_K\).
To prove~\eqref{eq:average-direction-mse-bound}, we form weighted sums of the optimality inequalities, using \(\lambda_k^\star\) for the mini-batch subproblem and \(\lambda_k\) for the full-gradient subproblem.
We can thus bound \(\lVert d_k-d_k^\star\rVert^2\) directly without assuming that the optimal combination weights are Lipschitz continuous with respect to the objective gradients.

For any \(\varepsilon>0\), \eqref{eq:average-squared-norm-bound} implies that \(\mathcal R_K\leq\varepsilon\) whenever
\[
  K\geq\frac{2(1+\theta)^2D_0}{\alpha(1-\theta)\varepsilon},
\]
so \(O(1/\varepsilon)\) outer iterations of PASMG suffice to achieve this accuracy.
If we draw an index \(r\) uniformly from \(\{0,\ldots,K-1\}\), independently of the sampling in Algorithm~\ref{alg:pasmg}, then the law of total expectation and~\eqref{eq:average-squared-norm} yield
\[
  \E\lVert d_r^\star\rVert^2
  =\frac{1}{K}\sum_{k=0}^{K-1}\E\lVert d_k^\star\rVert^2
  =\mathcal R_K
  \leq\varepsilon,
\]
which gives the desired accuracy for the randomly selected iterate \(x_r\).
For the last iterate \(x_K\) returned by Algorithm~\ref{alg:pasmg}, this guarantee does not follow from~\eqref{eq:average-squared-norm-bound} alone.

\subsection{Analysis of per-objective sample sizes}\label{sec:sample-sizes}

In this subsection, we examine how the total number of samples per iteration changes when we select the batch size separately for each objective and allocate the error tolerance in proportion to the standard deviations.
Under uniform sampling without replacement, we obtain the sample complexity bound of \(O(mN/\varepsilon)\) in Table~\ref{tab:theoretical-comparison} by combining Theorem~\ref{thm:convergence-rates} with the upper bound \(N\) on the batch size for each objective.
This estimate, however, does not account for differences in the required batch sizes across objectives.
We first give a rule for selecting the batch size for each objective so that condition~\eqref{cond:variance} holds.
We then compare the numbers of component gradient evaluations required under per-objective sampling and sampling with a common batch size.
We also compare the lower bounds on the total batch size obtained by allocating the error tolerance in proportion to the standard deviations and by dividing it equally among the objectives.

By analogy with the single-objective analysis of Byrd~et~al.~\cite{byrd2012sample}, we first express the conditional mean squared error of the mini-batch gradient as a function of the batch size.
Suppose that the batch size for each objective is determined before sampling begins at iteration \(k\).
Then \(g_k^i\) is a conditionally unbiased estimator of \(\nabla f^i(x_k)\) under both independent uniform sampling with replacement and uniform sampling without replacement.
For any \(i\in[m]\), \eqref{eq:component-gradient-variance} and the formula for the variance of the sample mean give
\begin{equation}
  \E_k\lVert\Delta_k^i\rVert^2
  =\begin{cases}
     \dfrac{N-1}{N\,\lvert S_k^i\rvert}\,\sigma_i^2(x_k),
       & \text{with replacement},\\[12pt]
     \dfrac{N-\lvert S_k^i\rvert}{N\,\lvert S_k^i\rvert}\,\sigma_i^2(x_k),
       & \text{without replacement}.
   \end{cases}
  \label{eq:batch-conditional-mse}
\end{equation}
Given an upper bound on the conditional mean squared error of each gradient estimate, we can therefore use~\eqref{eq:batch-conditional-mse} to determine the required batch size for each objective.
However, the term \(\E_k\lVert d_k\rVert^2\) on the right-hand side of~\eqref{cond:variance} depends on the batch sizes themselves, making it difficult to determine them directly from~\eqref{cond:variance} before sampling.
As in condition~\eqref{cond:assmg} proposed by Zhao~et~al.~\cite{zhao2024assmg}, we consider using the norm of the full-gradient direction to control the errors in the gradient estimates.
To this end, we use~\eqref{eq:direction-norm-difference} in Lemma~\ref{lem:direction-norm-difference} to derive a sufficient condition for~\eqref{cond:variance}.

\begin{lemma}\label{lem:sufficient-variance-condition}
Let \(\theta\in(0,1)\) and suppose that \(\sum_{\ell\in[m]}\sigma_\ell(x_k)>0\).
Define
\[
  w_i=\frac{\sigma_i(x_k)}{\displaystyle\sum_{\ell\in[m]}\sigma_\ell(x_k)},
  \qquad i\in[m].
\]
If the errors in the per-objective gradient estimates at iteration \(k\) satisfy
\begin{equation}
  \E_k\lVert\Delta_k^i\rVert^2
  \leq w_i\,\frac{\theta^2}{(1+\theta)^2}\,\lVert d_k^\star\rVert^2,
  \qquad i\in[m],
  \label{eq:sufficient-variance-condition}
\end{equation}
then condition~\eqref{cond:variance} holds.
\end{lemma}

\begin{proof}
\setlength{\jot}{5pt}
Since \(\lVert d_k^\star\rVert\) is \(\mathcal F_k\)-measurable, we have
\[
  \begin{aligned}
    \lVert d_k^\star\rVert
    &=\bigl(\E_k\lVert d_k^\star\rVert^2\bigr)^{1/2}\\
    &\leq \bigl(\E_k\lVert d_k\rVert^2\bigr)^{1/2}
      +\left(\E_k\!\left[\bigl(\lVert d_k^\star\rVert-\lVert d_k\rVert\bigr)^2\right]\right)^{1/2}\\
    &\leq \bigl(\E_k\lVert d_k\rVert^2\bigr)^{1/2}
      +\left(\sum_{i\in[m]}\E_k\lVert\Delta_k^i\rVert^2\right)^{1/2}\\
    &\leq \bigl(\E_k\lVert d_k\rVert^2\bigr)^{1/2}
      +\frac{\theta}{1+\theta}\lVert d_k^\star\rVert,
  \end{aligned}
\]
where the first inequality follows from the triangle inequality and the second from~\eqref{eq:direction-norm-difference}.
For the last inequality, we sum both sides of~\eqref{eq:sufficient-variance-condition} over \(i\in[m]\) and use \(\sum_{i\in[m]}w_i=1\).
Rearranging terms and then squaring both sides, we~obtain
\[
  \frac{\lVert d_k^\star\rVert^2}{(1+\theta)^2}
  \leq \E_k\lVert d_k\rVert^2,
\]
which yields condition~\eqref{cond:variance} upon substitution into~\eqref{eq:sufficient-variance-condition}.
\end{proof}

All terms on the right-hand side of~\eqref{eq:sufficient-variance-condition} depend only on the current iterate \(x_k\) and the parameter \(\theta\).
Thus, when \(d_k^\star\neq 0\), we can combine this bound with~\eqref{eq:batch-conditional-mse} to determine the batch size for each objective before sampling.
To simplify the notation, let
\begin{equation}
  a_i(x_k)=\frac{(1+\theta)^2}{\theta^2}\,
  \sigma_i(x_k)\sum_{\ell\in[m]}\sigma_\ell(x_k),
  \qquad i\in[m].
  \label{eq:batch-size-coefficient}
\end{equation}
When \(\sigma_i(x_k)>0\), we substitute~\eqref{eq:batch-conditional-mse} into~\eqref{eq:sufficient-variance-condition} and round up the resulting lower bound on \(\lvert S_k^i\rvert\) for each sampling scheme.
When \(\sigma_i(x_k)=0\), \eqref{eq:component-gradient-variance} implies that all component gradients of objective \(i\) equal its full gradient, so a single sample suffices.
Using~\eqref{eq:batch-size-coefficient}, we therefore set the batch size for each \(i\in[m]\) as follows.
\begin{equation}
  \lvert S_k^i\rvert
  =\begin{cases}
    \displaystyle
    \max\!\left\{1,\left\lceil
      \frac{(N-1)a_i(x_k)}{N\lVert d_k^\star\rVert^2}
    \right\rceil\right\},
      & \text{with replacement},\\[12pt]
    \displaystyle
    \max\!\left\{1,\left\lceil
      \frac{N\,a_i(x_k)}{a_i(x_k)+N\lVert d_k^\star\rVert^2}
    \right\rceil\right\},
      & \text{without replacement}.
  \end{cases}
  \label{eq:batch-size-rule}
\end{equation}
Under uniform sampling without replacement, \eqref{eq:batch-size-rule} gives \(\lvert S_k^i\rvert\leq N\), and the gradient estimate equals the full gradient when \(\lvert S_k^i\rvert=N\).
Under independent uniform sampling with replacement, we use the batch size specified by~\eqref{eq:batch-size-rule} even when \(\lvert S_k^i\rvert\geq N\), counting each sample with its multiplicity.
We now use Lemma~\ref{lem:sufficient-variance-condition} to show that the gradient estimates obtained with the batch sizes in~\eqref{eq:batch-size-rule} satisfy condition~\eqref{cond:variance}.
We also derive an upper bound on the total number of samples per iteration.

\begin{theorem}\label{thm:per-iteration-sample-bound}
Let \(\theta\in(0,1)\) and suppose that \(d_k^\star\neq 0\).
If the batch size for each objective is determined according to~\eqref{eq:batch-size-rule} before sampling begins at iteration \(k\), then the resulting gradient estimates satisfy condition~\eqref{cond:variance} under both independent uniform sampling with replacement and uniform sampling without replacement.
In either case, we have
\begin{equation}
  \sum_{i\in[m]}\lvert S_k^i\rvert
  \leq m+
  \frac{(1+\theta)^2}{\theta^2\lVert d_k^\star\rVert^2}
  \left(\sum_{i\in[m]}\sigma_i(x_k)\right)^2.
  \label{eq:per-iteration-sample-bound}
\end{equation}
\end{theorem}

\begin{proof}
If \(\sigma_i^2(x_k)=0\) for all \(i\in[m]\), then by~\eqref{eq:batch-size-rule} a single sample suffices for each objective, and the errors \(\Delta_k^i\) are all zero.
In this case, condition~\eqref{cond:variance} is satisfied by convention, and both sides of~\eqref{eq:per-iteration-sample-bound} equal \(m\).
For the remainder of the proof, assume that \(\sum_{\ell\in[m]}\sigma_\ell(x_k)>0\).
Write \(\sigma_i=\sigma_i(x_k)\) and \(a_i=a_i(x_k)\), and let \(w_i\) be as in Lemma~\ref{lem:sufficient-variance-condition}.

First consider an objective \(i\) with \(\sigma_i>0\).
Under independent uniform sampling with replacement, \eqref{eq:batch-conditional-mse} and~\eqref{eq:batch-size-rule} give
\[
  \E_k\lVert\Delta_k^i\rVert^2
  =\frac{(N-1)\sigma_i^2}{N\lvert S_k^i\rvert}
  \leq\frac{\sigma_i^2}{a_i}\,\lVert d_k^\star\rVert^2,
\]
and under uniform sampling without replacement, the same two equations give
\[
  \E_k\lVert\Delta_k^i\rVert^2
  =\left(\frac{1}{\lvert S_k^i\rvert}-\frac{1}{N}\right)\sigma_i^2
  \leq\frac{\sigma_i^2}{a_i}\,\lVert d_k^\star\rVert^2.
\]
In both cases, \eqref{eq:batch-size-coefficient} and the definition of \(w_i\) give \(\sigma_i^2/a_i=w_i\theta^2/(1+\theta)^2\), so~\eqref{eq:sufficient-variance-condition} holds.
If \(\sigma_i=0\), then \(\Delta_k^i=0\) and~\eqref{eq:sufficient-variance-condition} still holds.
Condition~\eqref{cond:variance} now follows from Lemma~\ref{lem:sufficient-variance-condition}.

To bound the total number of samples at iteration \(k\), we note that under either sampling scheme, \eqref{eq:batch-size-rule} gives
\[
  \lvert S_k^i\rvert
  \leq \max\!\left\{1,\left\lceil
  \frac{a_i}{\lVert d_k^\star\rVert^2}
  \right\rceil\right\}
  \leq 1+\frac{a_i}{\lVert d_k^\star\rVert^2},
  \qquad i\in[m].
\]
Summing both sides over \(i\in[m]\) and using~\eqref{eq:batch-size-coefficient}, we obtain
\[
  \begin{aligned}
    \sum_{i\in[m]}\lvert S_k^i\rvert
    &\leq m+\frac{1}{\lVert d_k^\star\rVert^2}\sum_{i\in[m]}a_i\\
    &=m+\frac{(1+\theta)^2}{\theta^2\lVert d_k^\star\rVert^2}
    \left(\sum_{i\in[m]}\sigma_i\right)^2,
  \end{aligned}
\]
which proves~\eqref{eq:per-iteration-sample-bound}.
\end{proof}

We now compare the numbers of samples needed to meet the accuracy requirement in~\eqref{eq:sufficient-variance-condition} with per-objective batch sizes and with a common batch size.
Suppose that \(d_k^\star\neq 0\) and \(\sum_{\ell\in[m]}\sigma_\ell(x_k)>0\).
For a given sampling scheme, \eqref{eq:batch-conditional-mse} and~\eqref{eq:batch-size-rule} show that \(\lvert S_k^i\rvert\) is the smallest positive integer batch size satisfying~\eqref{eq:sufficient-variance-condition} for objective~\(i\).
If all objectives use a common batch size, its minimum value is \(\max_{\ell\in[m]}\lvert S_k^\ell\rvert\).
Thus, relative to using this minimum common batch size, per-objective sampling reduces the number of component gradient evaluations by
\[
  m\max_{\ell\in[m]}\lvert S_k^\ell\rvert
  -\sum_{i\in[m]}\lvert S_k^i\rvert
  =\sum_{i\in[m]}\left(\max_{\ell\in[m]}\lvert S_k^\ell\rvert
  -\lvert S_k^i\rvert\right).
\]
The right-hand side is strictly positive whenever the required batch sizes are not all equal.
By~\eqref{eq:batch-size-coefficient} and~\eqref{eq:batch-size-rule}, any objective with the smallest standard deviation of its component gradients also requires the smallest batch size.
Hence, the savings in component gradient evaluations are greatest for such an objective.

We next use independent uniform sampling with replacement to illustrate how the allocation of the error tolerance affects the number of samples required.
As before, suppose that \(d_k^\star\neq 0\). Assume further that \(\sigma_i(x_k)>0\) for all \(i\in[m]\), and let \(\tau_k=\theta^2\lVert d_k^\star\rVert^2/(1+\theta)^2\) denote the sum of the error tolerances in~\eqref{eq:sufficient-variance-condition} over all objectives.
The error tolerance for objective \(i\) is \(\tau_k/m\) under equal allocation and \(w_i\tau_k\) under allocation in proportion to the standard deviations.
By~\eqref{eq:batch-conditional-mse}, the respective lower bounds on the batch size for objective \(i\) before rounding up are
\[
  \frac{(N-1)m\sigma_i^2(x_k)}{N\tau_k}
  \quad\text{and}\quad
  \frac{(N-1)\sigma_i(x_k)}{N\tau_k}
  \sum_{\ell\in[m]}\sigma_\ell(x_k).
\]
Summing each bound over \(i\in[m]\) and subtracting the second sum from the first, we obtain
\[
  \begin{aligned}
    &\frac{N-1}{N\tau_k}
    \left[
      m\sum_{i\in[m]}\sigma_i^2(x_k)
      -\left(\sum_{i\in[m]}\sigma_i(x_k)\right)^2
    \right]\\
    &\qquad=\frac{N-1}{N\tau_k}
    \sum_{1\leq i<\ell\leq m}
    \bigl(\sigma_i(x_k)-\sigma_\ell(x_k)\bigr)^2
    \geq 0,
  \end{aligned}
\]
with equality if and only if the standard deviations of the component gradients are equal across all objectives.
Thus, if these standard deviations are not all equal, proportional allocation yields a strictly smaller lower bound on the total batch size than equal allocation.
For fixed \(N\) and \(\tau_k\), the difference between the two bounds is proportional to the sum of squared pairwise differences between the standard deviations.
This comparison applies only to the lower bounds before rounding up.

In summary, when \(d_k^\star\neq 0\), choosing the batch size for each objective according to~\eqref{eq:batch-size-rule} ensures that the gradient estimates satisfy condition~\eqref{cond:variance}.
The upper bound in~\eqref{eq:per-iteration-sample-bound} on the total number of samples per iteration has two terms.
The first is the number of objectives \(m\), and the second is proportional to \(\bigl(\sum_{i\in[m]}\sigma_i(x_k)\bigr)^2\) and inversely proportional to \(\lVert d_k^\star\rVert^2\).
At a given iterate with \(\sum_{i\in[m]}\sigma_i(x_k)>0\), decreasing \(\theta\) requires more accurate gradient estimates and increases this bound.
If the batch sizes required to satisfy~\eqref{eq:sufficient-variance-condition} are not all equal, per-objective sampling reduces the redundant computation that a common batch size entails for low-variance objectives.
Under independent uniform sampling with replacement, suppose that the standard deviations of the component gradients are all positive and not all equal.
For the same total error tolerance, the lower bound on the total batch size before rounding up is then strictly smaller under proportional allocation than under equal allocation.
However, \eqref{eq:per-iteration-sample-bound} does not account for the cost of determining the batch sizes.
To avoid computing the full-gradient direction and the component gradient standard deviations directly, we develop an empirical test for~\eqref{cond:variance} in the next section using the sample variances and the current search direction.

\section{Implementation of PASMG}\label{sec:implementation}

Applying the sampling rule~\eqref{eq:batch-size-rule} in Section~\ref{sec:analysis} requires \(\lVert d_k^\star\rVert\) and the standard deviations \(\sigma_i(x_k)\), \(i\in[m]\).
Computing these quantities typically involves evaluating all component gradients for each objective, making the rule difficult to apply when \(N\) is large.
Following Byrd~et~al.~\cite{byrd2012sample} and Zhao~et~al.~\cite{zhao2024assmg}, we construct an empirical test for condition~\eqref{cond:variance} using the sample variances and the search direction computed from the current batches.
The test identifies which objectives require larger batches and how many additional samples to draw for each.

In Section~\ref{sec:sample-sizes}, we determined the batch size for each objective before sampling using~\eqref{eq:sufficient-variance-condition}, a sufficient condition for~\eqref{cond:variance}.
Here we first draw a batch for each objective and use the sample gradients to estimate both sides of~\eqref{cond:variance} directly.
At iteration \(k\), let \(S_k^i\) denote the current batch for objective \(i\in[m]\) and \(g_k^i\) the corresponding mini-batch gradient.
\begingroup
\postdisplaypenalty=10000
To estimate the mean squared error on the left-hand side of~\eqref{cond:variance}, we draw at least two samples for each objective and compute the sample variance of the component gradients
\begin{equation}
  \widehat{\sigma}_{k,i}^{\,2}
  =\frac{1}{\lvert S_k^i\rvert-1}\sum_{j\in S_k^i}
  \bigl\lVert\nabla f_j^i(x_k)-g_k^i\bigr\rVert^2,
  \label{eq:sample-variance}
\end{equation}
where, under sampling with replacement, each sample is counted with its multiplicity in the sum. \endgroup
Suppose that the batch size for each objective is determined before sampling begins at iteration \(k\).
Then~\eqref{eq:component-gradient-variance} and~\eqref{eq:sample-variance} give
\[
  \E_k\!\left[\widehat{\sigma}_{k,i}^{\,2}\right]
  =\begin{cases}
    \dfrac{N-1}{N}\,\sigma_i^2(x_k), & \text{with replacement},\\[7pt]
    \sigma_i^2(x_k), & \text{without replacement}.
  \end{cases}
\]
Combining this identity with~\eqref{eq:batch-conditional-mse} shows that, under independent uniform sampling with replacement, \(\widehat{\sigma}_{k,i}^{\,2}/\lvert S_k^i\rvert\) is a conditionally unbiased estimator of \(\E_k\lVert\Delta_k^i\rVert^2\).
Under uniform sampling without replacement, we must also multiply this ratio by the finite population correction \(1-\lvert S_k^i\rvert/N\).

We solve subproblem~\eqref{eq:smg-direction} using the current mini-batch gradients to obtain the search direction \(d_k\).
On the right-hand side of~\eqref{cond:variance}, we approximate \(\E_k\lVert d_k\rVert^2\) by \(\lVert d_k\rVert^2\) and allocate the error tolerance among the objectives in proportion to their sample standard deviations.
First consider the case in which \(\sum_{\ell\in[m]}\widehat{\sigma}_{k,\ell}>0\).
Under independent uniform sampling with replacement, the preceding estimates of the mean squared errors yield the following empirical test for each objective
\begin{equation}
  \frac{\widehat{\sigma}_{k,i}^{\,2}}{\lvert S_k^i\rvert}
  \leq \frac{\widehat{\sigma}_{k,i}}
  {\displaystyle\sum_{\ell\in[m]}\widehat{\sigma}_{k,\ell}}
  \,\theta^2\lVert d_k\rVert^2,\qquad i\in[m].
  \label{test:pasmg-with-replacement}
\end{equation}
Under uniform sampling without replacement, the corresponding test is
\begin{equation}
  \frac{N-\lvert S_k^i\rvert}{N\,\lvert S_k^i\rvert}\,\widehat{\sigma}_{k,i}^{\,2}
  \leq \frac{\widehat{\sigma}_{k,i}}
  {\displaystyle\sum_{\ell\in[m]}\widehat{\sigma}_{k,\ell}}
  \,\theta^2\lVert d_k\rVert^2,\qquad i\in[m].
  \label{test:pasmg-without-replacement}
\end{equation}
If all objectives pass the test, summing both sides of~\eqref{test:pasmg-with-replacement} or~\eqref{test:pasmg-without-replacement} over \(i\in[m]\) shows that the sum of the estimated mean squared errors is at most \(\theta^2\lVert d_k\rVert^2\).
This gives the empirical counterpart of~\eqref{eq:sum-conditional-mse} for the current batches.

If \(d_k\neq 0\) and objective \(i\) fails the test, then \(\widehat{\sigma}_{k,i}>0\).
To estimate how many additional samples are needed for objective \(i\), we temporarily fix the sample standard deviations of all objectives and the current search direction \(d_k\).
Let \(b_i\) be the smallest integer batch size for which objective \(i\) would pass the test.
Under independent uniform sampling with replacement, \eqref{test:pasmg-with-replacement} gives
\begin{equation}
  b_i=\left\lceil
    \frac{\widehat{\sigma}_{k,i}}{\theta^2\lVert d_k\rVert^2}
    \sum_{\ell\in[m]}\widehat{\sigma}_{k,\ell}
  \right\rceil.
  \label{eq:required-batch-with-replacement}
\end{equation}
Under uniform sampling without replacement, \eqref{test:pasmg-without-replacement} gives
\begin{equation}
  b_i=\left\lceil
    \left(
      \frac{1}{N}+
      \frac{\theta^2\lVert d_k\rVert^2}
      {\widehat{\sigma}_{k,i}\displaystyle\sum_{\ell\in[m]}\widehat{\sigma}_{k,\ell}}
    \right)^{-1}
  \right\rceil.
  \label{eq:required-batch-without-replacement}
\end{equation}

Suppose that \(d_k\neq 0\) and objective \(i\) fails the test.
Then~\eqref{test:pasmg-with-replacement}--\eqref{eq:required-batch-without-replacement} give \(b_i>\lvert S_k^i\rvert\).
To limit the sampling cost per iteration, we impose a maximum batch size \(B_i\) for objective \(i\).
We therefore draw \(\min\{b_i,B_i\}-\lvert S_k^i\rvert\) additional samples for this objective.
As in Lau~et~al.~\cite{lau2026adadagrad}, once the batch size reaches \(B_i\), we stop sampling for this objective at the current iteration even if it still fails the test.
Under independent uniform sampling with replacement, the batch size may exceed \(N\).
If \(N\) is small and the required batch size for objective \(i\) is at least \(N\), we may also compute its full gradient directly.
Under uniform sampling without replacement, \eqref{eq:required-batch-without-replacement} gives \(b_i\leq N\).
We then choose \(B_i\leq N\), draw additional samples uniformly from those not yet selected, and evaluate the component gradients only for the new samples.
In particular, if \(B_i=N\), then \(g_k^i=\nabla f^i(x_k)\) when \(\lvert S_k^i\rvert=N\).

Zhao~et~al.~\cite{zhao2024assmg} use the current test results to set a common batch size for the next iteration.
In PASMG, we adjust the batch sizes separately at the current iterate.
At iteration \(k\), we increase the batch sizes for the objectives in
\[
  \mathcal I_k=\bigl\{i\in[m]\mid \lvert S_k^i\rvert<B_i,\;
  \text{objective }i\text{ fails the corresponding test}\bigr\},
\]
where we use~\eqref{test:pasmg-with-replacement} and~\eqref{test:pasmg-without-replacement} for sampling with and without replacement, respectively.
If all sample variances are zero, all objectives pass the test by convention, and we set \(\mathcal I_k=\varnothing\).
If \(d_k=0\) and at least one sample variance is positive, we increase the batch size for each \(i\in\mathcal I_k\) directly to \(B_i\).
If \(\mathcal I_k\neq\varnothing\), we draw additional samples only for objectives in \(\mathcal I_k\) and reuse the component gradients already computed.
Because each error tolerance depends on the current search direction and the sample standard deviations of all objectives, increasing even one batch size may cause an objective that previously passed the test to fail.
After each increase, we therefore solve~\eqref{eq:smg-direction} again with the updated mini-batch gradients, repeat the test for every objective, and update \(\mathcal I_k\).
This process terminates in finitely many steps because each step strictly increases at least one batch size and all batch sizes are bounded above.
Once \(\mathcal I_k\) is empty, we update the iterate according to~\eqref{eq:pasmg-update}.

As the required batch sizes may decrease from one iterate to the next, carrying over the final batch sizes may lead to oversampling.
We therefore introduce a scaling factor \(\beta\in[0,1]\) and set the initial batch size for objective \(i\) at the next iteration to
\[
  n_i=\max\{2,\lceil\beta\lvert S_k^i\rvert\rceil\},
\]
where \(\lvert S_k^i\rvert\) is the final batch size for objective \(i\) at iteration \(k\).
Algorithm~\ref{alg:pasmg-implementation} summarizes the procedure.

\begin{algorithm}[htbp]
  \captionsetup{font=footnotesize,labelfont=bf,labelsep=quad,format=hang,justification=raggedright,singlelinecheck=false}
  \caption{Per-objective adaptive stochastic multigradient algorithm~(PASMG) based~on~sample~variances}
  \label{alg:pasmg-implementation}
  \small
  \algrenewcommand\algorithmicrequire{\textbf{Input}}
  \algrenewcommand\algorithmicensure{\textbf{Output}}
  \begin{algorithmic}
    \Require \begin{tabular}[t]{@{}l@{}}
      \(\theta\in(0,1)\), \(\alpha>0\), \(\beta\in[0,1]\), \(K\geq 1\), the sampling scheme,\\
      and the maximum batch sizes \(B_i\), \(i\in[m]\).
    \end{tabular}
    \item[\textbf{Initialization}] \begin{tabular}[t]{@{}l@{}}
      Choose \(x_0\in\R^n\) and initial batch sizes \(n_i\)\\
      satisfying \(2\leq n_i\leq B_i\), \(i\in[m]\).
    \end{tabular}
    \For{\(k=0,\ldots,K-1\)}
      \For{\(i=1,\ldots,m\)}
        \State Choose a batch \(S_k^i\) of size \(n_i\).
        \State Compute \(g_k^i\) and use~\eqref{eq:sample-variance} to obtain \(\widehat{\sigma}_{k,i}^{\,2}\).
      \EndFor
      \State Solve subproblem~\eqref{eq:smg-direction} to obtain \(d_k\).
      \State Determine \(\mathcal I_k\) using~\eqref{test:pasmg-with-replacement} or~\eqref{test:pasmg-without-replacement}.
      \While{\(\mathcal I_k\neq\varnothing\)}
        \For{\(i\in\mathcal I_k\)}
          \State If \(d_k\neq 0\), compute \(b_i\) using~\eqref{eq:required-batch-with-replacement} or~\eqref{eq:required-batch-without-replacement}. Otherwise, set \(b_i=B_i\).
          \State Augment \(S_k^i\) to size \(\min\{b_i,B_i\}\).
        \EndFor
        \State Update \(g_k^i\) and \(\widehat{\sigma}_{k,i}^{\,2}\) for each \(i\in\mathcal I_k\).
        \State Solve subproblem~\eqref{eq:smg-direction} again to update \(d_k\).
        \State Repeat the test in~\eqref{test:pasmg-with-replacement} or~\eqref{test:pasmg-without-replacement} for every objective and update \(\mathcal I_k\).
      \EndWhile
      \State Set \(x_{k+1}=x_k+\alpha d_k\).
      \State \(n_i\leftarrow\max\{2,\lceil\beta\,\lvert S_k^i\rvert\rceil\},\quad i\in[m].\)
    \EndFor
    \Ensure \(x_K\).
  \end{algorithmic}
\end{algorithm}

In Algorithm~\ref{alg:pasmg-implementation}, we use the sample variances and the search direction from the current batches to adjust the batch size for each objective separately, without first computing the full gradients.
As in single-objective adaptive sampling algorithms~\cite{byrd2012sample,bollapragada2018adaptive}, the sample variance in a small batch may underestimate the population variance of the component gradients, causing an objective to pass the empirical test prematurely.
Moreover, since the final batch size depends on the samples drawn at the current iteration, the mean squared error estimator based on the final batch need not remain conditionally unbiased.
Even if all objectives pass the empirical test, this alone does not imply that condition~\eqref{cond:variance} holds.
Thus, the convergence result in Theorem~\ref{thm:convergence-rates} does not extend directly to Algorithm~\ref{alg:pasmg-implementation}.
Beiser~et~al.~\cite{beiser2023adaptive} and Lau~et~al.~\cite{lau2026adadagrad} also discuss the distinction between theoretical conditions and empirical tests in single-objective adaptive sampling.
In the next section, we first assess numerically whether Algorithm~\ref{alg:pasmg-implementation} reduces the sampling cost while maintaining solution quality.
For multi-task learning, we then construct an empirical test for the error in the combined gradient using the combination weights of the task gradients.
We use this test to adjust the batch size for each task separately.

\section{Experimental results and analysis}\label{sec:experiments}

In experiments, we investigate whether PASMG can maintain solution quality with fewer samples.
We first compare how well the algorithms approximate the Pareto front on eight test problems in finite-sum multiobjective optimization.
We also examine how differences in the variances of the component gradients across objectives affect the number of samples drawn.
We then compare the predictive performance of the algorithms and the number of sample gradient evaluations in multi-task learning experiments on NYUv2~\cite{silberman2012nyu} and Office-31~\cite{saenko2010office}.

We compare PASMG with SMG~\cite{liu2024smg}, PCGrad~\cite{yu2020pcgrad}, CAGrad~\cite{liu2021cagrad}, MoCo~\cite{fernando2023moco}, MoDo~\cite{chen2023threeway,chen2024threeway}, CR-MOGM~\cite{zhou2022manipulation}, ASSMG~\cite{zhao2024assmg}, MoCo+~\cite{fernando2024mocoplus}, PSMGD~\cite{xu2025psmgd}, and FAMO~\cite{liu2023famo}.
We consider SMG with a fixed batch size (SMG-B) and with a linearly increasing batch size (SMG-L).
Section~\ref{sec:numerical} describes how each algorithm selects its batch sizes in the numerical experiments.
Section~\ref{sec:mtl} and Appendix~\ref{app:mtl} give the corresponding settings for the multi-task learning experiments.
We focus on comparing PASMG with ASSMG, the method proposed by Zhao~et~al.~\cite{zhao2024assmg}.
Both algorithms use sample variances to assess the accuracy of the gradient estimates.
ASSMG uses a common batch size for all objectives, whereas PASMG determines the batch size for each objective separately based on the test results.

\subsection{Numerical experiments}\label{sec:numerical}

On five synthetic test problems, we compare how many samples PASMG and ASSMG draw for each objective.
The three nonconvex biobjective problems R36, R432, and R5184 have the same objective functions and Pareto front.
To examine how the variance ratio affects the number of samples drawn, we keep the sum of the two component gradient variances fixed across the three problems.
We set the variance for objective~1 to 36, 432, and 5,184 times that for objective~2, respectively.
In all three problems, the objective gradients are Lipschitz continuous on every bounded set but not globally, allowing us to assess the numerical performance of the algorithms when Assumption~\ref{ass:smoothness} fails.
In the three-objective problem HET-3 and the four-objective problem HET-4, the variance of the component gradients for objective~1 is identically zero.
These two problems allow us to examine whether PASMG can avoid drawing additional samples for objective~1 when the other objectives require larger batches.
Appendix~\ref{app:problems} describes the construction of the five test problems.

We also evaluate PASMG on three biobjective classification problems.
Following the classification model of Liu and Vicente~\cite{liu2024smg}, we select feature~2 in HEART, feature~1 in AUS, and feature~10 in SVM3, using the original feature indices in LIBSVM~\cite{chang2011libsvm}.
We split each dataset into two groups according to whether the selected feature equals~1.
We scale the nonconstant features to \([-1,1]\) and set the constant features to zero.
For each group, the objective function is the average logistic loss plus the regularization term \(10^{-3}\lVert w\rVert^2/2\), where \(w\) is the vector of feature weights.
The intercept is not regularized.
Table~\ref{tab:test-problems} summarizes the main characteristics of the eight test problems.
In each of the three classification problems, the two objectives have similar component gradient variances at the origin.

\begin{table}[!htbp]
  \centering
  \makebox[\linewidth][c]{%
  \begin{minipage}{6.15in}
    \centering
    \begingroup
    \tablebody
    \setbox\strutbox=\hbox{\rule[-4.6pt]{0pt}{13.5pt}}
    \begin{tabular}{>{\hspace{3.5pt}}wl{.153\linewidth}wc{.052\linewidth}wc{.050\linewidth}wc{.122\linewidth}wc{.086\linewidth}wc{.287\linewidth}wc{.250\linewidth}}
      \toprule
      Problem & \(m\) & \(n\) & \(N_i\) & Cov & \(\sigma_i^2(0)\) & Sampling region for \(x_0\) \\
      \midrule
      R36 & 2 & 20 & 2,000 each & non-C
        & \((315.4618,\,8.7628)\) & \([-3,3]^{20}\) \\
      R432 & 2 & 20 & 2,000 each & non-C
        & \((323.4758,\,0.7488)\) & \([-3,3]^{20}\) \\
      R5184 & 2 & 20 & 2,000 each & non-C
        & \((324.1621,\,0.0625)\) & \([-3,3]^{20}\) \\
      \midrule
      HET-3 & 3 & 3 & 1,024 each & C
        & \((0,\,0.2502,\,16.0156)\) & Equilateral triangle \(\times I\) \\
      HET-4 & 4 & 4 & 1,024 each & C
        & \((0,\,0.0039,\,0.2502,\,16.0156)\) & Regular tetrahedron \(\times I\) \\
      \midrule
      HEART~\cite{liu2024smg,chang2011libsvm} & 2 & 14 & \((183,\,87)\) & C
        & \((2.1380,\,1.6210)\) & \([-1,1]^{14}\) \\
      AUS~\cite{liu2024smg,chang2011libsvm} & 2 & 15 & \((468,\,222)\) & C
        & \((2.2976,\,2.3149)\) & \([-1,1]^{15}\) \\
      SVM3~\cite{liu2024smg,chang2011libsvm} & 2 & 23 & \((1\,182,\,61)\) & C
        & \((2.6169,\,2.3518)\) & \([-1,1]^{23}\) \\
      \bottomrule
    \end{tabular}\par
    \endgroup
    \caption[Characteristics of the eight test problems and sampling regions for the initial points]{%
      Characteristics of the eight test problems and sampling regions for the initial points.
      Each problem has \(m\) objectives and \(n\) decision variables, with \(N_i\) component functions for objective~\(i\).
      We compute the component gradient variance \(\sigma_i^2(0)\) at the origin by replacing \(N\) with \(N_i\) in~\eqref{eq:component-gradient-variance}.
      The variances are listed in the order \(i=1,\ldots,m\).
      \(I=[-1.4,-0.6]\cup[0.6,1.4]\).}
    \label{tab:test-problems}
  \end{minipage}%
  }
\end{table}

For each test problem, all algorithms use the same 100 initial points and perform 100 iterations from each point.
For the six biobjective problems, we draw the initial points uniformly from the corresponding regions in Table~\ref{tab:test-problems}.
For HET-3 and HET-4, we draw the barycentric coordinates from a Dirichlet distribution with all parameters equal to 0.6 and independently draw the last coordinate uniformly from \(I\).
To simplify implementation, we use uniform sampling with replacement for all algorithms and set the random seed for sampling to 1,000.
In each of the three R-series problems, the two objectives share a sequence of sample indices.
For the remaining problems, we sample independently for each objective.
For a given problem, the index sequences at each iteration are the same across all initial points and algorithms.
Each algorithm draws samples in order until it reaches the required batch size.

At \(k=0\), all algorithms use the same 10 samples for each objective and compute the search direction by solving subproblem~\eqref{eq:smg-direction}.
For \(k=1,\ldots,99\), SMG-B, PCGrad, CAGrad, MoCo, CR-MOGM, PSMGD, and FAMO use a fixed batch size of 10 for each objective, whereas SMG-L uses a batch size of \(k+1\).
For each objective, MoCo+ draws a batch of 10 samples and evaluates the corresponding component gradients at both the current and the previous iterates.
MoDo draws two independent batches of size 10 for each objective and evaluates the component gradients for both batches at the current iterate.
For ASSMG and PASMG, we set the maximum batch size for each objective to 1,024.
ASSMG determines the common batch size for the next iteration using~\eqref{test:assmg}, whereas our algorithm adjusts the batch size for each objective separately at the current iterate using~\eqref{test:pasmg-with-replacement} and~\eqref{eq:required-batch-with-replacement}.
When augmenting a batch, we retain the mean of the sample gradients and the sum of squared deviations from the mean.
We update both quantities using only the additional samples and thus need not store the indices of previously drawn samples.
Since we sample with replacement, we continue drawing samples even when the batch size for objective~\(i\) reaches \(N_i\).
Counting each sample with its multiplicity, we may thus draw more than \(N_i\) samples for objective~\(i\) in a single iteration.
Under uniform sampling without replacement, this number would be at most \(N_i\).
For each test problem, we select the step size parameter \(\alpha\) from
\[
  \{10^{-5},10^{-4},10^{-3},10^{-2},0.1,0.5,1,1.5,2,2.5,3\}.
\]
CR-MOGM uses \(\alpha_k=\alpha/\sqrt{k+1}\) for \(k=0,\ldots,99\), whereas all other algorithms use a constant step size \(\alpha\).
We select the accuracy parameter \(\theta\) for ASSMG and PASMG and the scaling factor \(\beta\) for PASMG from \(\{0.1,0.2,\ldots,0.9\}\).

To assess how well the solution sets obtained by the algorithms approximate and cover the Pareto front, we use generational distance (GD), inverted generational distance (IGD), modified inverted generational distance (\(\mathrm{IGD}^{+}\)), and hypervolume (HV)~\cite{li2019quality,ishibuchi2015modified}.
For each of the five synthetic test problems, we discretize the analytically known Pareto set and use the corresponding objective vectors as the reference set.
Appendix~\ref{app:problems} describes the construction of the reference sets.
For each algorithm, we use all samples to compute the objective vectors at the 100 final iterates.
We remove duplicate and dominated points from the resulting set and the reference set separately.
We then normalize each objective in both sets by subtracting its minimum over the reference set and dividing the result by its range over that set.

Let \(A\) denote the normalized set of objective vectors obtained by the algorithm and \(R\) the normalized reference set.
The three distance indicators~are
\[
  \begin{aligned}
    \mathrm{GD}(A,R)
      &=\frac{1}{|A|}\sum_{a\in A}\min_{r\in R}\lVert a-r\rVert_2,\\[4pt]
    \mathrm{IGD}(A,R)
      &=\frac{1}{|R|}\sum_{r\in R}\min_{a\in A}\lVert a-r\rVert_2,\\[4pt]
    \mathrm{IGD}^{+}(A,R)
      &=\frac{1}{|R|}\sum_{r\in R}\min_{a\in A}\lVert[a-r]_+\rVert_2,
  \end{aligned}
\]
where \([a-r]_+\) is obtained by setting the negative components of \(a-r\) to zero.
GD measures the average distance from the points in \(A\) to the reference front.
IGD measures the average distance from the points in \(R\) to \(A\) and thus also reflects how well \(A\) covers the reference front.
For minimization problems, only the components for which \(a_i>r_i\) contribute to the distance in \(\mathrm{IGD}^{+}\)~\cite{ishibuchi2015modified}.
With \(z=(1.1,\ldots,1.1)\) as the reference point, HV is the volume of the union of the hyperrectangles with opposite vertices \(a\) and \(z\), where \(a\) ranges over the points in \(A\) that dominate \(z\).
For each test problem and algorithm, we select the step size parameter \(\alpha\) by grid search.
Specifically, we normalize GD, IGD, \(\mathrm{IGD}^{+}\), and \(-\mathrm{HV}\) separately to \([0,1]\) across all valid parameter combinations.
We then select the value of \(\alpha\) corresponding to the combination with the smallest mean of the four normalized indicators.

To compare the overall quality of the solution sets, we follow Yang~et~al.~\cite{yang2026mirror} in adjusting the signs of the relative changes in the individual indicators.
Using SMG-B as the baseline for each test problem, we define
\begin{equation}
  \Delta m\,(\%)=\frac{100}{|J|}\sum_{j\in J}a_j
    \frac{M_j-M_j^0}{M_j^0},
  \qquad J=\{j:M_j^0\ne 0\},
  \label{eq:delta-m}
\end{equation}
where \(M_j\) and \(M_j^0\) denote the values of the \(j\)th indicator for the algorithm under consideration and SMG-B, respectively.
Since lower values are preferable for GD, IGD, and \(\mathrm{IGD}^{+}\) and higher values for HV, we set \(a_j=1\) for the first three indicators and \(a_j=-1\) for HV.
All four indicator values for SMG-B are nonzero on each of the eight test problems.
Thus, \eqref{eq:delta-m} gives the arithmetic mean of the four sign-adjusted percentage changes.
A smaller \(\Delta m\) indicates a solution set of higher overall quality.
Table~\ref{tab:delta-m} reports \(\Delta m\) for the 12 algorithms on the eight test problems, along with separate averages for the five synthetic test problems and the three classification problems.

\begin{table}[!htbp]
  \centering
  \makebox[\linewidth][c]{%
  \begin{minipage}{6.15in}
    \centering
    \begingroup
    \tablebody
    \renewcommand{\arraystretch}{1.2}
    \newcommand{\dmintegerwidth}{17pt}
    \def\dmplace#1#2.#3\relax{%
      \makebox[\dmintegerwidth][r]{\ifx-#1\textminus\else#1\fi#2}%
      \makebox[13pt][l]{.#3}}
    \newcommand{\dmvalue}[1]{\dmplace#1\relax}
    \newcommand{\dmbest}[1]{{\bfseries\dmvalue{#1}}}
    \begin{tabular}{>{\hspace{3.5pt}}wl{.125\linewidth}*{5}{wc{.081\linewidth}}wc{.102\linewidth}wc{.094\linewidth}wc{.077\linewidth}>{\def\dmintegerwidth{22pt}}wc{.095\linewidth}wc{.102\linewidth}}
      \toprule
      \multirow{2}{*}[-1.9pt]{Algorithm}
        & \multicolumn{6}{c}{Synthetic test problems}
        & \multicolumn{4}{c}{Classification problems} \\
      \cmidrule(l{4pt}r{4pt}){2-7}\cmidrule(l{4pt}r{4pt}){8-11}
        & R36 & R432 & R5184 & HET-3 & HET-4 & Mean (5)
        & HEART & AUS & SVM3 & Mean (3) \\
      \midrule
      SMG-B & \dmvalue{0.00} & \dmvalue{0.00} & \dmvalue{0.00} & \dmvalue{0.00} & \dmvalue{0.00} & \dmvalue{0.00}
        & \dmvalue{0.00} & \dmvalue{0.00} & \dmvalue{0.00} & \dmvalue{0.00} \\
      \midrule
      SMG-L & \dmvalue{-23.08} & \dmvalue{-23.09} & \dmvalue{-26.68} & \dmvalue{-9.41} & \dmvalue{-20.40} & \dmvalue{-20.53}
        & \dmvalue{-10.93} & \dmvalue{-15.71} & \dmvalue{-75.52} & \dmvalue{-34.05} \\
      FAMO & \dmvalue{1.53} & \dmvalue{1.64} & \dmvalue{2.53} & \dmvalue{-38.74} & \dmvalue{-20.43} & \dmvalue{-10.69}
        & \dmvalue{-23.22} & \dmvalue{32.67} & \dmvalue{7.71} & \dmvalue{5.72} \\
      CAGrad & \dmvalue{-5.08} & \dmvalue{-3.22} & \dmvalue{4.84} & \dmvalue{-13.51} & \dmvalue{-19.11} & \dmvalue{-7.22}
        & \dmvalue{0.35} & \dmvalue{25.93} & \dmvalue{867.75} & \dmvalue{298.01} \\
      PCGrad & \dmvalue{74.28} & \dmvalue{71.53} & \dmvalue{64.43} & \dmvalue{33.43} & \dmvalue{50.84} & \dmvalue{58.90}
        & \dmvalue{-7.74} & \dmvalue{46.79} & \dmvalue{-70.20} & \dmvalue{-10.38} \\
      MoCo & \dmvalue{-27.50} & \dmvalue{-28.05} & \dmvalue{-23.68} & \dmvalue{-57.80} & \dmvalue{-51.57} & \dmvalue{-37.72}
        & \dmvalue{-40.85} & \dmvalue{-25.91} & \dmvalue{-96.58} & \dmvalue{-54.45} \\
      MoCo+ & \dmvalue{-24.78} & \dmvalue{-26.13} & \dmvalue{-28.58} & \dmvalue{-50.19} & \dmvalue{-49.08} & \dmvalue{-35.75}
        & \dmvalue{-44.98} & \dmvalue{-12.14} & \dmvalue{-107.94} & \dmvalue{-55.02} \\
      MoDo & \dmvalue{-25.28} & \dmvalue{-26.60} & \dmvalue{-54.36} & \dmvalue{-59.31} & \dmvalue{-49.38} & \dmvalue{-42.99}
        & \dmvalue{-39.85} & \dmvalue{-1.61} & \dmvalue{-108.83} & \dmvalue{-50.09} \\
      PSMGD & \dmvalue{-3.72} & \dmvalue{-2.80} & \dmvalue{-2.24} & \dmvalue{-12.33} & \dmvalue{-15.01} & \dmvalue{-7.22}
        & \dmvalue{8.36} & \dmvalue{80.38} & \dmvalue{-81.89} & \dmvalue{2.28} \\
      CR-MOGM & \dmvalue{-55.46} & \dmvalue{-54.34} & \dmvalue{-64.54} & \dmvalue{-53.57} & \dmvalue{-47.60} & \dmvalue{-55.10}
        & \dmvalue{-21.11} & \dmvalue{-18.42} & \dmvalue{-105.59} & \dmvalue{-48.37} \\
      ASSMG & \dmbest{-68.97} & \dmvalue{-67.65} & \dmvalue{-64.28} & \dmbest{-61.10} & \dmbest{-54.12} & \dmvalue{-63.22}
        & \dmbest{-59.63} & \dmvalue{-58.78} & \dmvalue{-110.42} & \dmvalue{-76.28} \\
      \midrule
      PASMG & \dmvalue{-68.66} & \dmbest{-68.03} & \dmbest{-66.37} & \dmvalue{-60.28} & \dmvalue{-53.94} & \dmbest{-63.46}
        & \dmvalue{-59.62} & \dmbest{-59.21} & \dmbest{-110.97} & \dmbest{-76.60} \\
      \bottomrule
    \end{tabular}\par
    \endgroup
    \caption{\(\Delta m\) (\%) for the 12 algorithms on the eight test problems.}
    \label{tab:delta-m}
  \end{minipage}%
  }
\end{table}
\FloatBarrier

Table~\ref{tab:delta-m} shows that PASMG and ASSMG each attain the smallest \(\Delta m\) on four of the eight test problems.
On the seven problems other than R5184, their \(\Delta m\) values differ by less than one percentage point.
On SVM3, both algorithms achieve substantially higher HV values than SMG-B, resulting in \(\Delta m\) values below \(-100\%\) for both algorithms.
Given the comparable quality of the two solution sets, we next compare the numbers of samples used by PASMG and ASSMG, as reported in Table~\ref{tab:samples-per-iteration}.

\begin{table}[!htbp]
  \centering
  \makebox[\linewidth][c]{%
  \begin{minipage}{6.15in}
    \centering
    \begingroup
    \tablebody
    \renewcommand{\arraystretch}{1.2}
    \newcommand{\samplecount}[1]{\makebox[34pt][r]{#1}}
    \newcommand{\samplemin}[1]{\samplecount{\textbf{#1}}}
    \begin{tabular}{>{\hspace{3.5pt}}wl{.118\linewidth}wc{.114\linewidth}*{8}{wc{.096\linewidth}}}
      \toprule
      \multirow{2}{*}[-1.9pt]{Algorithm} & \multirow{2}{*}[-1.9pt]{Objective}
        & \multicolumn{5}{c}{Synthetic test problems}
        & \multicolumn{3}{c}{Classification problems} \\
      \cmidrule(l{4pt}r{4pt}){3-7}\cmidrule(l{4pt}r{4pt}){8-10}
        & & R36 & R432 & R5184 & HET-3 & HET-4 & HEART & AUS & SVM3 \\
      \midrule
      \multirow{2}{*}[-2pt]{ASSMG} & Each
        & \samplecount{965.31} & \samplecount{921.25} & \samplecount{925.54} & \samplecount{966.36} & \samplecount{952.42}
        & \samplecount{1006.19} & \samplecount{1008.60} & \samplecount{1013.59} \\
      \cmidrule(l{3pt}r{3pt}){2-10}
       & Total
        & \samplecount{1930.62} & \samplecount{1842.51} & \samplecount{1851.09} & \samplecount{2899.08} & \samplecount{3809.70}
        & \samplecount{2012.39} & \samplemin{2017.19} & \samplecount{2027.18} \\
      \midrule
      \multirow{5}{*}[-2pt]{PASMG} & 1
        & \samplecount{937.13} & \samplecount{935.28} & \samplecount{929.28} & \samplecount{2.12} & \samplecount{2.08}
        & \samplecount{1005.67} & \samplecount{1011.07} & \samplecount{1004.72} \\
       & 2
        & \samplecount{860.82} & \samplecount{618.88} & \samplecount{545.56} & \samplecount{857.89} & \samplecount{689.12}
        & \samplecount{1002.75} & \samplecount{1010.88} & \samplecount{1002.84} \\
       & 3
        & \textemdash & \textemdash & \textemdash & \samplecount{939.74} & \samplecount{847.03}
        & \textemdash & \textemdash & \textemdash \\
       & 4
        & \textemdash & \textemdash & \textemdash & \textemdash & \samplecount{932.28}
        & \textemdash & \textemdash & \textemdash \\
      \cmidrule(l{3pt}r{3pt}){2-10}
       & Total
        & \samplemin{1797.95} & \samplemin{1554.16} & \samplemin{1474.85} & \samplemin{1799.75} & \samplemin{2470.51}
        & \samplemin{2008.43} & \samplecount{2021.96} & \samplemin{2007.56} \\
      \bottomrule
    \end{tabular}\par
    \endgroup
    \caption{Average number of samples per iteration for ASSMG and PASMG, by objective and in total.}
    \label{tab:samples-per-iteration}
  \end{minipage}%
  }
\end{table}
\FloatBarrier

Across the five synthetic test problems in Table~\ref{tab:samples-per-iteration}, our algorithm draws an average of 1,819.44 samples per iteration, 26.24\% fewer than ASSMG.
Table~\ref{tab:test-problems} shows that as we move from R36 to R432 and then to R5184, the component gradient variance changes little for objective~1 but decreases steadily for objective~2.
Correspondingly, the average number of samples we draw per iteration remains close to 930 for objective~1 but decreases from 860.82 to 618.88 and then to 545.56 for objective~2.
Compared with ASSMG, we reduce the total number of samples by 6.87\%, 15.65\%, and 20.33\% on these three problems, respectively.
This result is consistent with the analysis of redundant sampling for low-variance objectives in Section~\ref{sec:sample-sizes}.

The advantage of per-objective sampling is more pronounced on \mbox{HET-3} and \mbox{HET-4}.
Since the component gradient variance for objective~1 is identically zero, we need not draw additional samples for this objective.
We draw an average of only 2.12 samples per iteration for this objective on HET-3 and 2.08 on HET-4, whereas ASSMG draws more than 950 on both problems.
Although \(\Delta m\) is slightly higher for our algorithm than for ASSMG on these two problems, our algorithm uses 37.92\% and 35.15\% fewer samples in total, respectively.

On the three classification problems, by contrast, both algorithms draw an average of more than 1,000 samples per iteration for each objective, close to the maximum batch size of 1,024.
In particular, for all 100 initial points, both algorithms use the maximum batch size for both objectives throughout the last 50 iterations and thus draw exactly the same number of samples during this period.
Our algorithm draws slightly fewer samples than ASSMG on HEART and SVM3 but slightly more on AUS.
Across the three problems, the average number of samples per iteration is only 0.31\% lower for our algorithm than for ASSMG.
Tables~\ref{tab:test-problems} and~\ref{tab:samples-per-iteration} show that on all three classification problems, the average total number of samples drawn per iteration with replacement by each algorithm exceeds the number of component gradient evaluations needed to compute both full gradients.
For problems with relatively few samples in total, one can use the sampling scheme without replacement described in Section~\ref{sec:implementation}.

\begin{figure}[!ht]
  \centering
  \makebox[\linewidth][c]{%
  \begin{minipage}{420pt}
    \centering
    \includegraphics[trim=5.5bp 5.5bp 5.5bp 5.5bp,clip,width=\linewidth]{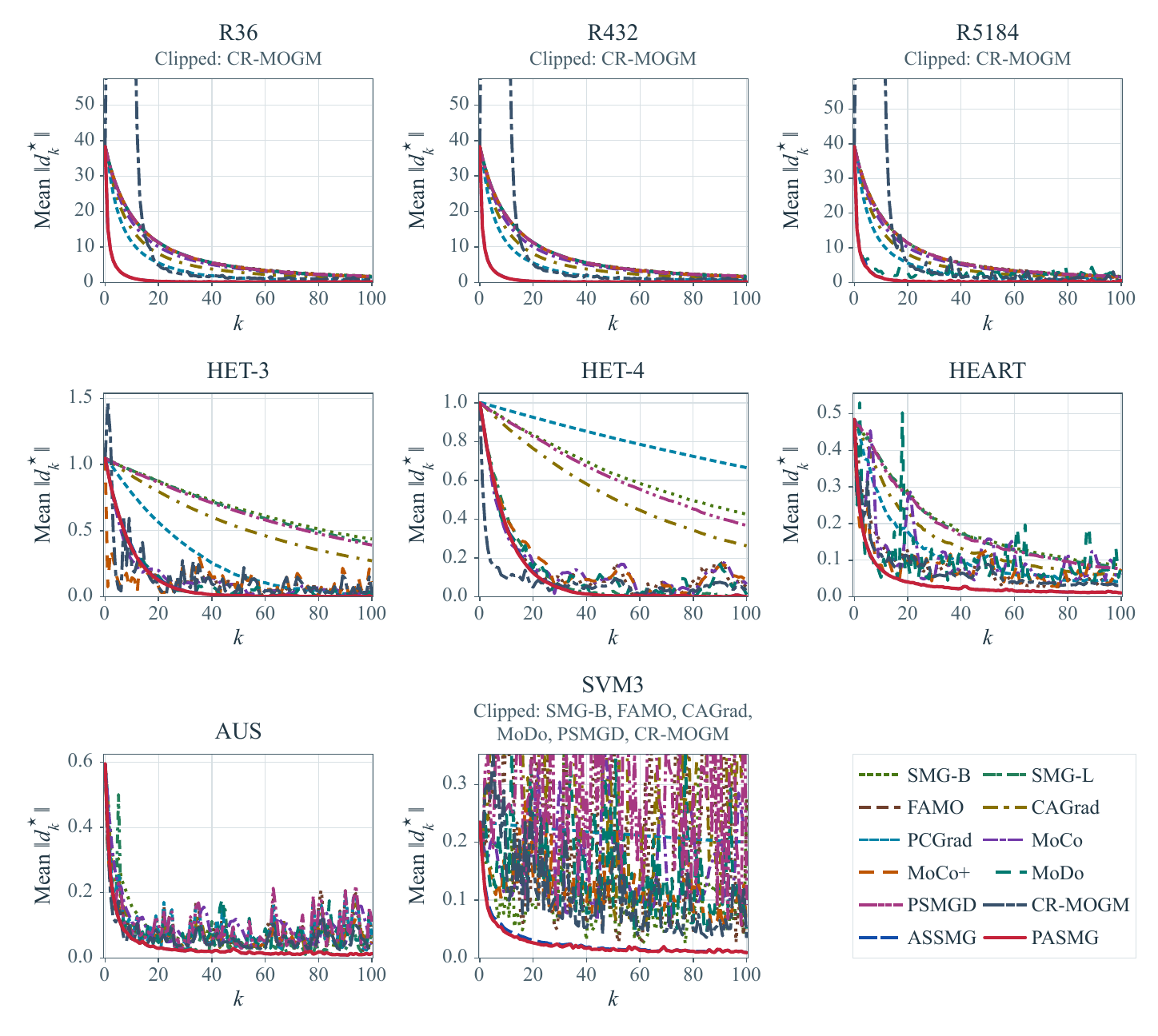}
    \captionsetup{name=Fig.,labelfont=bf,labelsep=period,font=footnotesize,
      justification=justified,singlelinecheck=false,parskip=2pt}
    \caption{Average of \(\lVert d_k^\star\rVert\) versus iteration number for each algorithm on the eight test problems.
      The horizontal axis shows the index \(k\) of the iterate \(x_k\), \(k=0,\ldots,100\).
      The vertical axis is linear.
      ``Clipped'' indicates that some values for the listed algorithms lie outside the plotted range.}
    \label{fig:mean-direction-norm}
  \end{minipage}%
  }
\end{figure}

\begin{figure}[!ht]
  \centering
  \makebox[\linewidth][c]{%
  \begin{minipage}{420pt}
    \centering
    \includegraphics[trim=5.5bp 5.5bp 5.5bp 5.5bp,clip,width=\linewidth]{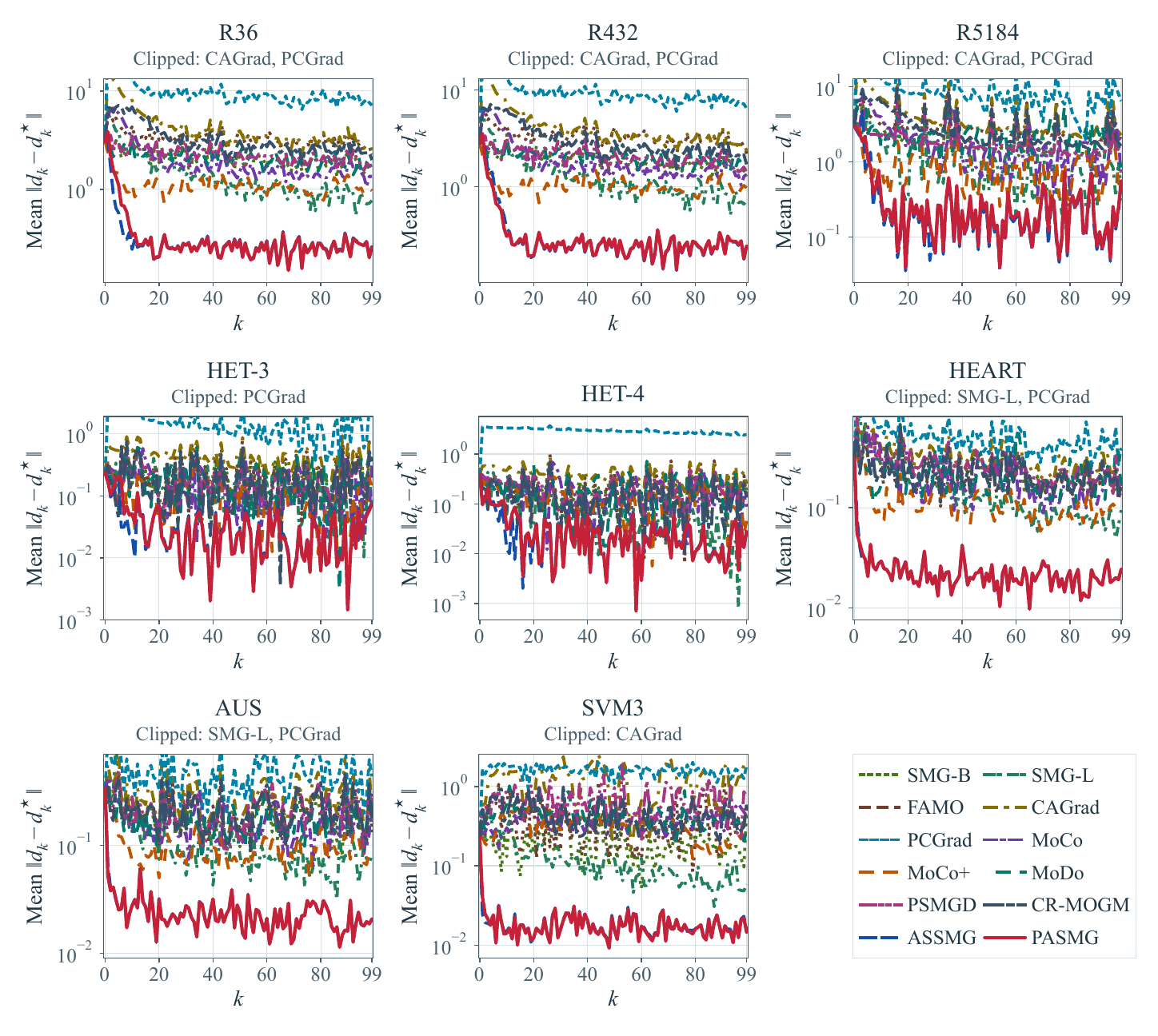}
    \captionsetup{name=Fig.,labelfont=bf,labelsep=period,font=footnotesize,
      justification=justified,singlelinecheck=false,parskip=2pt}
    \caption{Average direction error \(\lVert d_k-d_k^\star\rVert\) versus iteration number for each algorithm on the eight test problems.
      The horizontal axis shows the index \(k\) of the update direction \(d_k\) computed at \(x_k\), \(k=0,\ldots,99\).
      The vertical axis is logarithmic.
      ``Clipped'' has the same meaning as in Fig.~\ref{fig:mean-direction-norm}.}
    \label{fig:mean-direction-error}
  \end{minipage}%
  }
\end{figure}

Tables~\ref{tab:delta-m} and~\ref{tab:samples-per-iteration} show that, on the five synthetic test problems, our algorithm uses fewer samples than ASSMG to obtain solution sets of comparable quality.
We next examine whether using fewer samples slows the decrease in \(\lVert d_k^\star\rVert\) or increases the direction error.
For all algorithms on the eight test problems, Figs.~\ref{fig:mean-direction-norm} and~\ref{fig:mean-direction-error} plot the averages of these two quantities against the iteration number, respectively.
Starting from each initial point, we perform 100 iterations and obtain 101 iterates \(x_0,\ldots,x_{100}\) and 100 update directions \(d_0,\ldots,d_{99}\).
For each fixed \(k\), we average \(\lVert d_k^\star\rVert\) and \(\lVert d_k-d_k^\star\rVert\) separately over the 100 initial points.

Figure~\ref{fig:mean-direction-norm} shows that for both PASMG and ASSMG, the average of \(\lVert d_k^\star\rVert\) decreases rapidly in the early iterations on all eight test problems.
After 100 iterations, our algorithm yields a smaller average than either SMG-B or SMG-L on every~problem.

As shown in Fig.~\ref{fig:mean-direction-error}, the direction error curves of the two adaptive sampling algorithms nearly coincide in the later iterations on R36, R432, HEART, and AUS.
On \mbox{HET-3} and \mbox{HET-4}, the two algorithms have similar average direction errors even though we draw substantially fewer samples for objective~1.
On both problems, the direction error continues to fluctuate even when \(\lVert d_k^\star\rVert\) is close to zero.

\begin{figure}[!ht]
  \centering
  \makebox[\linewidth][c]{%
  \begin{minipage}{410pt}
    \centering
    \includegraphics[width=\linewidth]{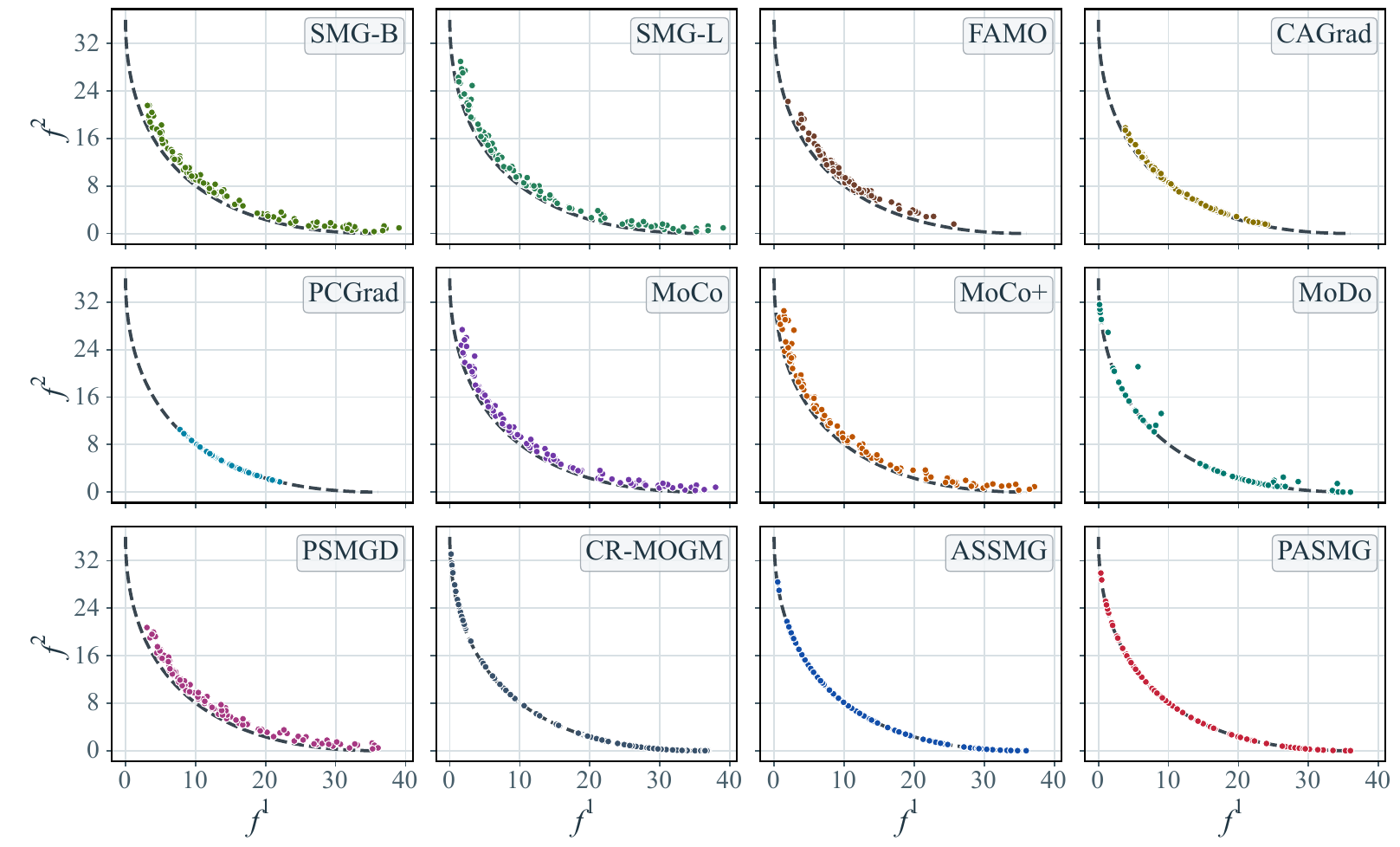}
    \captionsetup{name=Fig.,labelfont=bf,labelsep=period,font=footnotesize,
      justification=justified,singlelinecheck=false,parskip=2pt}
    \caption{Objective vectors at the final iterates of each algorithm (colored points) and the reference front (gray~dashed~line) on~R5184.}
    \label{fig:front-r5184}
  \end{minipage}%
  }
\end{figure}

On R5184, the direction errors of both algorithms fluctuate considerably.
This may be due to the concentration of large perturbations to objective~1 in 5\% of the samples, whose proportion varies from batch to batch.
Notably, PASMG has a higher average direction error than ASSMG throughout the last 50 iterations, yet its \(\Delta m\) in Table~\ref{tab:delta-m} is smaller.
The direction error measures how far the update direction deviates from the full-gradient direction at a given iteration, whereas \(\Delta m\) reflects the quality of the final solution set.
To examine whether this difference in \(\Delta m\) is related to how well the two solution sets cover the reference front, we use Fig.~\ref{fig:front-r5184} to compare the Pareto front approximations obtained from the 100 final iterates of each algorithm.

As shown in Fig.~\ref{fig:front-r5184}, the objective vectors obtained by PASMG and ASSMG lie close to the reference front, but our algorithm provides better coverage at the end of the front where the first objective takes smaller values.
This difference is also reflected in the two distance indicators.
Compared with ASSMG, PASMG has a slightly higher GD (0.00083 versus 0.00074) but a lower IGD (0.01518 versus 0.01966).
Using~\eqref{eq:delta-m}, we find that \(\Delta m\) is 2.09 percentage points lower for PASMG than for ASSMG, with the improvement in IGD accounting for approximately 1.71 percentage points.

\begin{figure}[!ht]
  \centering
  \makebox[\linewidth][c]{%
  \begin{minipage}{410pt}
    \centering
    \includegraphics[width=\linewidth]{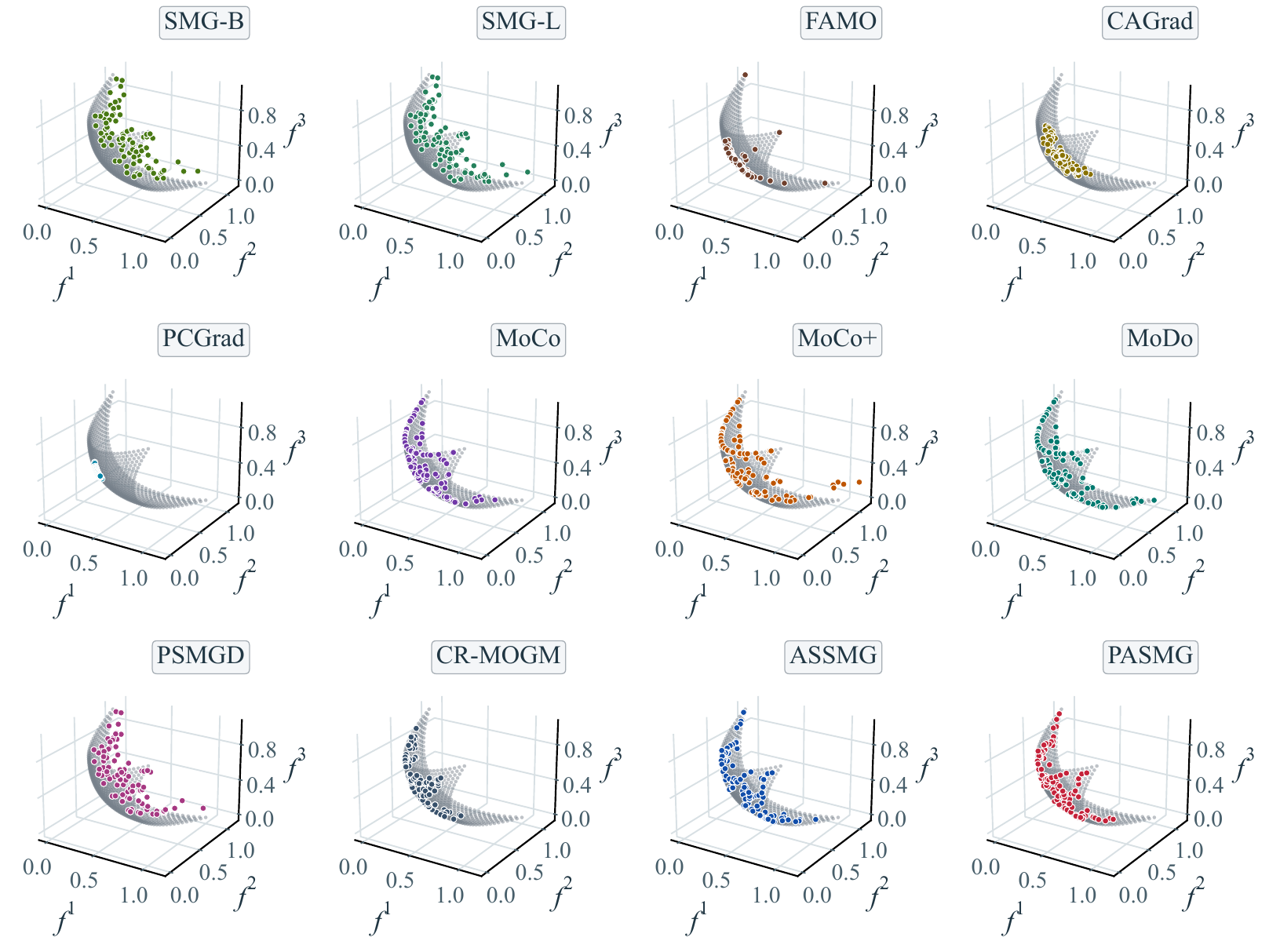}
    \captionsetup{name=Fig.,labelfont=bf,labelsep=period,font=footnotesize,
      justification=justified,singlelinecheck=false,parskip=2pt}
    \caption{Objective vectors at the final iterates of each algorithm (colored points) and the discretized reference front (gray~points) on~\mbox{HET-3}.}
    \label{fig:front-het3}
  \end{minipage}%
  }
\end{figure}

Table~\ref{tab:samples-per-iteration} shows that the numbers of samples drawn by PASMG vary considerably across objectives on \mbox{HET-3} but are nearly the same on AUS.
To compare how well the algorithms approximate the Pareto front in these two cases, we present the results for \mbox{HET-3} and AUS in Figs.~\ref{fig:front-het3} and~\ref{fig:front-aus}, respectively.
The results for the remaining four biobjective test problems are given in Appendix~\ref{app:problems}.

Figure~\ref{fig:front-het3} shows that on \mbox{HET-3}, the objective vectors for PCGrad cluster in a small region of the reference front, whereas those for PASMG and ASSMG cover a larger region.
ASSMG provides better coverage at the end of the front where the third objective takes smaller values.
Its IGD is slightly lower than that of PASMG (0.05655 versus 0.06169).
As Table~\ref{tab:samples-per-iteration} shows, our algorithm uses 37.92\% fewer samples in total than ASSMG on this problem.

\begin{figure}[!ht]
  \centering
  \makebox[\linewidth][c]{%
  \begin{minipage}{410pt}
    \centering
    \includegraphics[width=\linewidth]{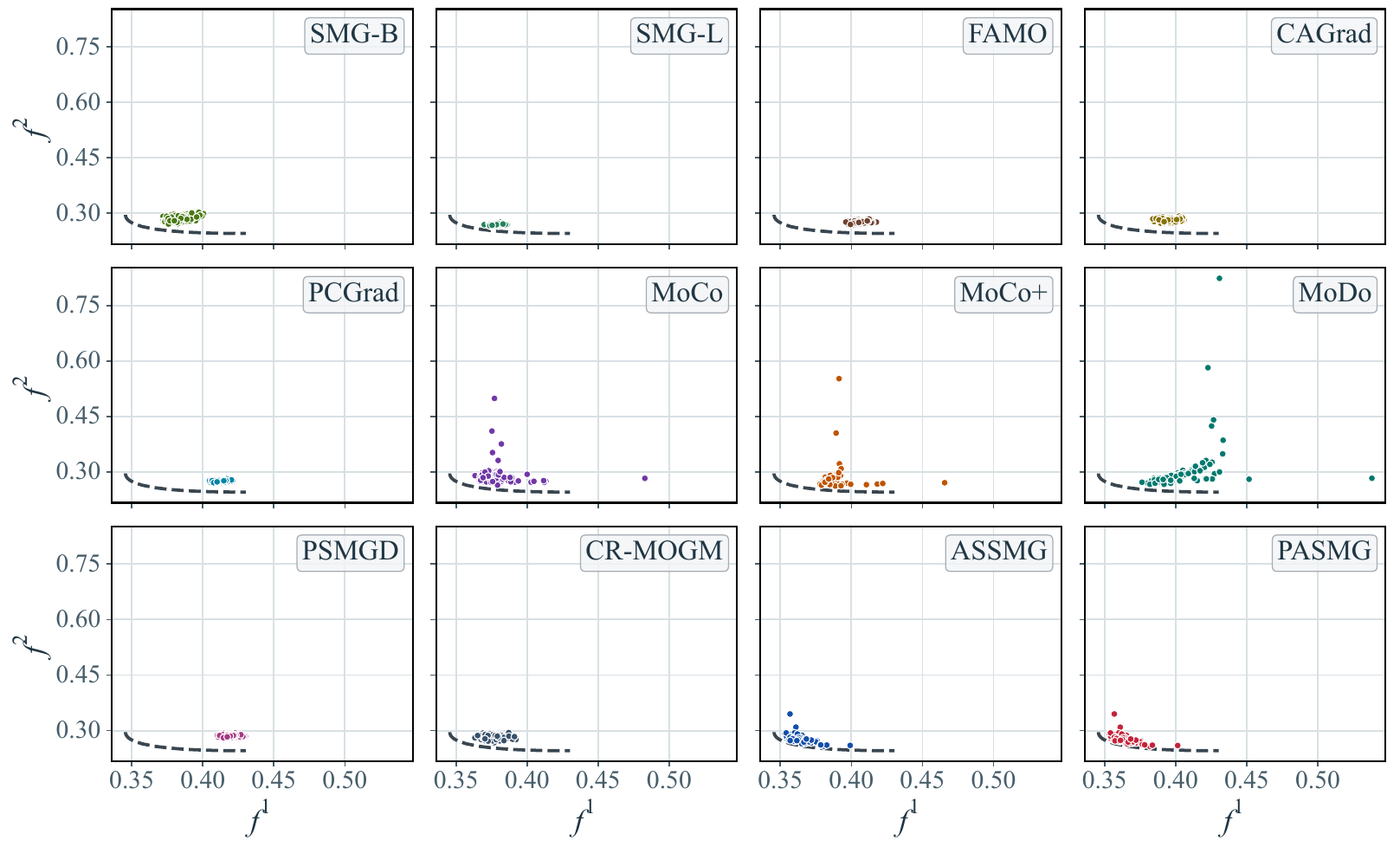}
    \captionsetup{name=Fig.,labelfont=bf,labelsep=period,font=footnotesize,
      justification=justified,singlelinecheck=false,parskip=2pt}
    \caption{Objective vectors at the final iterates of each algorithm (colored points) and the numerical reference front (gray~dashed~line) on~AUS.}
    \label{fig:front-aus}
  \end{minipage}%
  }
\end{figure}

The results for AUS in Fig.~\ref{fig:front-aus} show that the objective vectors obtained by PASMG and ASSMG lie close to the reference front and cluster mainly in the same region.
The two algorithms also have very similar \(\Delta m\) values and use nearly the same number of samples.

Overall, PASMG and ASSMG yield comparable Pareto front approximations.
When the required batch sizes differ substantially across objectives, our algorithm can reduce redundant sampling for low-variance objectives, thereby lowering the total number of samples.
However, when the batch sizes for all objectives are close to the prescribed maximum, per-objective sampling saves relatively few samples.
We next examine how PASMG performs in multi-task learning.

\subsection{Multi-task learning experiments}\label{sec:mtl}

\begingroup
\emergencystretch=1.5em
We evaluate PASMG on high-dimensional multiobjective optimization problems through multi-task learning experiments on NYUv2~\cite{silberman2012nyu} and \mbox{Office-31}~\cite{saenko2010office}.
The eight test problems in Section~\ref{sec:numerical} have at most 23 decision variables each, whereas the networks used for NYUv2 and \mbox{Office-31} have approximately 33.31~million and 11.49~million trainable parameters, respectively.
We compare PASMG with ASSMG, which uses a common batch size, to determine whether our algorithm can maintain predictive performance on each task with fewer samples in total.
We also examine how many samples are drawn for each task at different stages of training.
\par\endgroup

In multi-task learning, we update the shared network parameters using a convex combination of the task gradients.
The contribution of each task to the error in the combined gradient depends on both the error in its gradient estimate and the corresponding combination weight~\cite{fan2022maxgnr}.
We therefore replace the per-objective test in Algorithm~\ref{alg:pasmg-implementation} with an empirical test for the error in the combined gradient.
Specifically, we sample independently across tasks, drawing a batch uniformly without replacement for each task \(i\in[m]\).
Let \(g_k^i\) denote the corresponding mini-batch gradient with respect to the shared parameters.
To prevent any task from receiving too little weight, we add the constraints \(\lambda_i\geq 0.05\), \(i\in[m]\), to the minimum-norm problem in Section~\ref{sec:stochastic-moo}.
Solving this problem using the mini-batch gradients yields a vector \(\lambda_k\) of optimal combination weights.

We divide the images sampled for task \(i\) into groups and use the mean gradient in each group to estimate the component gradient variance.
To estimate the mean squared error of \(g_k^i\), we substitute this variance estimate into the left-hand side of~\eqref{test:pasmg-without-replacement} and replace \(N\) by \(N_i\), the number of training samples for task \(i\).
Denoting the resulting estimate by \(\widehat v_{k,i}\), we test whether
\begin{equation}
  \sum_{i\in[m]}\lambda_{k,i}^{2}\,\widehat v_{k,i}
  \leq \theta^2\left\|\sum_{i\in[m]}\lambda_{k,i}g_k^i\right\|^2,
  \label{test:combined-gradient}
\end{equation}
where the \(i\)th term on the left-hand side estimates the contribution of task \(i\) to the mean squared error of the combined gradient.
Since the combination weights also depend on the samples in the current batches, we use~\eqref{test:combined-gradient} only as an empirical test to adjust the batch size for each task.
After each round of additional sampling, we recompute the combination weights and repeat the test in~\eqref{test:combined-gradient}, allowing at most three such rounds per iteration.
If the test still fails after the third round, we update the shared parameters using the last computed combined gradient.
We update the task-specific parameters using the corresponding mini-batch gradients.
Appendix~\ref{app:mtl} describes the variance estimation procedure and the choice of the threshold for increasing the batch sizes.

We implement both experiments using LibMTL~\cite{lin2023libmtl}.
Since each image in NYUv2 is annotated for semantic segmentation, depth estimation, and surface normal prediction, all three tasks share the same training set.
Of the 795 images in the original training set, we randomly select 80 for validation and use the remaining 715 for training.
An additional 654 images are used for testing.
We use \mbox{ResNet-18}~\cite{he2016resnet} as the backbone of the Multi-Task Attention Network (MTAN)~\cite{liu2019mtan}.
The semantic segmentation task involves 13 classes.

On \mbox{Office-31}, we treat image classification in each of the three domains (Amazon, DSLR, and Webcam) as a separate task with 31 classes.
For each task, we draw images from the corresponding domain.
The three training sets contain 1,680, 287, and 466 images, respectively.
We use a shared \mbox{ResNet-18} encoder and three separate classification heads.

On each dataset, all 12 algorithms start from the same initial network parameters.
We train each model for 200 iterations using Adam~\cite{kingma2015adam} with an initial learning rate of \(10^{-4}\) and a random seed of 100.
For PASMG, we set the initial batch size for each task to 8 on NYUv2 and 16 on \mbox{Office-31}.
With \(\beta=0.5\), we set the initial batch size for task \(i\) at iteration \(k+1\) to the larger of \(\lceil\beta\lvert S_k^i\rvert\rceil\) and the minimum batch size for that task.
On NYUv2, we select \(\theta\) and the minimum batch size from \(\{0.3,0.5\}\) and \(\{2,8\}\), respectively.
On \mbox{Office-31}, the corresponding candidate sets are \(\{0.5,0.7\}\) and \(\{2,16\}\).
For each dataset, we select the parameter pair that minimizes \(\Delta m\) on the validation set after 200 iterations.

For ASSMG, we choose \(\theta\) in advance from the corresponding candidate set and fix the learning rate at \(10^{-4}\).
To reduce training time, we allow ASSMG and PASMG at most 100,000 sample gradient evaluations each over 200 iterations.
Since ASSMG uses a common batch size for all three tasks, we set its maximum batch size to 166, corresponding to at most 99,600 sample gradient evaluations.
Appendix~\ref{app:mtl} gives the batch size selection rules for the other algorithms and the remaining training settings.

As in Liu~et~al.~\cite{liu2021cagrad,liu2023famo}, we use the corresponding single-task model (STL) as the baseline.
We compute \(\Delta m\) using~\eqref{eq:delta-m}, where \(M_j^0\) denotes the value of the \(j\)th metric for STL.
We set \(a_j=1\) if lower values are preferable and \(a_j=-1\) otherwise.
On NYUv2, we select a single-task model for each task based on validation performance, as described in Appendix~\ref{app:mtl}.
We evaluate semantic segmentation using mean intersection over union (mIoU) and pixel accuracy (PixAcc), and depth estimation using mean absolute error (Abs) and mean relative error (Rel).
For surface normal prediction, we report the mean and median angular errors and, for each of three specified thresholds, the percentage of pixels with angular errors below that threshold.
We take the arithmetic mean of the sign-adjusted percentage changes in these nine metrics.
On \mbox{Office-31}, we use the single-task model trained for 200 iterations on each domain as the baseline and compute the average relative drop in classification accuracy across the three domains.
Tables~\ref{tab:nyuv2} and~\ref{tab:office31} report the test results for each algorithm on NYUv2 and \mbox{Office-31}, respectively.

\begingroup
\setlength{\intextsep}{8pt plus 1pt minus 1pt}
\begin{table}[!ht]
  \centering
  \makebox[\linewidth][c]{%
  \begin{minipage}{6.15in}
    \centering
    \begingroup
    \tablebody
    \newcommand{\nyuval}[2][20pt]{\makebox[#1][r]{#2}}
    \newcommand{\nyubest}[2][20pt]{\nyuval[#1]{\textbf{#2}}}
    \begin{tabular}{>{\hspace{3.5pt}}wl{.121\linewidth}wc{.082\linewidth}wc{.090\linewidth}wc{.078\linewidth}wc{.093\linewidth}*{2}{wc{.095\linewidth}}*{3}{wc{.078\linewidth}}wc{.112\linewidth}}
      \toprule
      \multirow{3}{*}[-4pt]{Algorithm}
        & \multicolumn{2}{c}{Segmentation (\%)}
        & \multicolumn{2}{c}{Depth}
        & \multicolumn{5}{c}{Surface normal prediction}
        & \multirow{3}{*}[-4pt]{\(\Delta m\) (\%)\,\(\downarrow\)} \\
      \cmidrule(l{2pt}r{2pt}){2-3}\cmidrule(l{2pt}r{2pt}){4-5}\cmidrule(l{2pt}r{2pt}){6-10}
        & \multirow{2}{*}[-2pt]{mIoU\,\(\uparrow\)}
        & \multirow{2}{*}[-2pt]{PixAcc\,\(\uparrow\)}
        & \multirow{2}{*}[-2pt]{Abs\,\(\downarrow\)}
        & \multirow{2}{*}[-2pt]{Rel (\%)\,\(\downarrow\)}
        & \multicolumn{2}{c}{Angular error (\(^\circ\))\,\(\downarrow\)}
        & \multicolumn{3}{c}{Pixels (\%)\,\(\uparrow\)} & \\
      \cmidrule(l{2pt}r{2pt}){6-7}\cmidrule(l{2pt}r{2pt}){8-10}
        & & & & & Mean & Median & \(<\)11.25\(^\circ\) & \(<\)22.5\(^\circ\) & \(<\)30\(^\circ\) & \\
      \midrule
      STL & \nyuval{9.43} & \nyuval{40.85} & \nyuval[23pt]{0.74} & \nyuval[28pt]{28.36}
        & \nyuval{40.67} & \nyuval{37.75} & \nyuval{5.57} & \nyuval{23.79} & \nyuval{37.57}
        & \nyuval[29pt]{0.00} \\
      \midrule
      SMG-B & \nyuval{12.35} & \nyuval{44.41} & \nyuval[23pt]{1.08} & \nyuval[28pt]{36.96}
        & \nyuval{33.29} & \nyuval{29.86} & \nyuval{15.68} & \nyuval{37.50} & \nyuval{50.22}
        & \nyuval[29pt]{\textminus 30.65} \\
      SMG-L & \nyuval{23.50} & \nyuval{53.02} & \nyuval[23pt]{0.59} & \nyuval[28pt]{24.40}
        & \nyuval{28.75} & \nyuval{23.86} & \nyuval{23.53} & \nyuval{47.55} & \nyuval{60.03}
        & \nyuval[29pt]{\textminus 84.65} \\
      FAMO & \nyuval{18.01} & \nyuval{53.41} & \nyuval[23pt]{0.68} & \nyuval[28pt]{24.91}
        & \nyuval{33.61} & \nyuval{30.58} & \nyuval{16.48} & \nyuval{36.73} & \nyuval{49.10}
        & \nyuval[29pt]{\textminus 51.08} \\
      CAGrad & \nyuval{15.81} & \nyuval{51.28} & \nyuval[23pt]{0.64} & \nyuval[28pt]{23.85}
        & \nyuval{32.22} & \nyuval{28.48} & \nyuval{18.66} & \nyuval{40.00} & \nyuval{52.37}
        & \nyuval[29pt]{\textminus 56.74} \\
      PCGrad & \nyuval{18.53} & \nyuval{53.43} & \nyuval[23pt]{0.64} & \nyuval[28pt]{23.88}
        & \nyuval{34.92} & \nyuval{32.47} & \nyuval{14.44} & \nyuval{33.89} & \nyuval{46.14}
        & \nyuval[29pt]{\textminus 45.59} \\
      MoCo & \nyuval{8.34} & \nyuval{37.78} & \nyuval[23pt]{0.90} & \nyuval[28pt]{41.78}
        & \nyuval{41.12} & \nyuval{39.77} & \nyuval{5.27} & \nyuval{20.10} & \nyuval{32.99}
        & \nyuval[29pt]{14.15} \\
      MoCo+ & \nyuval{0.97} & \nyuval{12.57} & \nyuval[23pt]{108.25} & \nyuval[28pt]{5607.73}
        & \nyuval{41.45} & \nyuval{39.06} & \nyuval{5.01} & \nyuval{20.42} & \nyuval{34.18}
        & \nyuval[29pt]{3812.81} \\
      MoDo & \nyuval{11.52} & \nyuval{46.19} & \nyuval[23pt]{0.86} & \nyuval[28pt]{42.37}
        & \nyuval{36.79} & \nyuval{34.40} & \nyuval{11.28} & \nyuval{30.61} & \nyuval{43.05}
        & \nyuval[29pt]{\textminus 14.88} \\
      PSMGD & \nyuval{18.87} & \nyuval{54.87} & \nyuval[23pt]{0.62} & \nyuval[28pt]{23.49}
        & \nyuval{32.20} & \nyuval{28.55} & \nyuval{18.66} & \nyuval{39.89} & \nyuval{52.30}
        & \nyuval[29pt]{\textminus 61.65} \\
      CR-MOGM & \nyuval{12.66} & \nyuval{47.61} & \nyuval[23pt]{0.73} & \nyuval[28pt]{31.42}
        & \nyuval{38.56} & \nyuval{36.18} & \nyuval{8.88} & \nyuval{27.30} & \nyuval{40.05}
        & \nyuval[29pt]{\textminus 14.67} \\
      ASSMG & \nyuval{21.60} & \nyuval{52.39} & \nyuval[23pt]{0.60} & \nyuval[28pt]{26.53}
        & \nyuval{28.40} & \nyubest{22.85} & \nyubest{25.01} & \nyubest{49.37} & \nyubest{61.52}
        & \nyuval[29pt]{\textminus 85.87} \\
      \midrule
      PASMG & \nyubest{32.76} & \nyubest{62.54} & \nyubest[23pt]{0.52} & \nyubest[28pt]{22.55}
        & \nyubest{28.09} & \nyuval{23.19} & \nyuval{24.60} & \nyuval{48.72} & \nyuval{61.47}
        & \nyubest[29pt]{\textminus 103.42} \\
      \bottomrule
    \end{tabular}\par
    \endgroup
    \caption{Predictive performance of each algorithm on NYUv2.}
    \label{tab:nyuv2}
  \end{minipage}%
  }
\end{table}

\begin{table}[!ht]
  \centering
  \makebox[\linewidth][c]{%
  \begin{minipage}{\linewidth}
    \centering
    \begingroup
    \tablebody
    \newcommand{\officeval}[2][20pt]{\makebox[#1][r]{#2}}
    \newcommand{\officebest}[2][20pt]{\officeval[#1]{\textbf{#2}}}
    \begin{tabular}{>{\hspace{3.5pt}}wl{.20\linewidth}*{4}{wc{.20\linewidth}}}
      \toprule
      \multirow{2}{*}[-2pt]{Algorithm}
        & \multicolumn{3}{c}{Classification accuracy (\%)\,\(\uparrow\)}
        & \multirow{2}{*}[-2pt]{\(\Delta m\) (\%)\,\(\downarrow\)} \\
      \cmidrule(l{4pt}r{4pt}){2-4}
        & Amazon & DSLR & Webcam & \\
      \midrule
      STL & \officeval{77.78} & \officeval{90.98} & \officeval{89.44}
        & \officeval[22pt]{0.00} \\
      \midrule
      SMG-B & \officeval{64.96} & \officeval{83.61} & \officeval{86.67}
        & \officeval[22pt]{9.23} \\
      SMG-L & \officeval{79.32} & \officebest{95.08} & \officeval{96.11}
        & \officeval[22pt]{\textminus 4.65} \\
      FAMO & \officeval{78.29} & \officeval{93.44} & \officeval{96.11}
        & \officeval[22pt]{\textminus 3.61} \\
      CAGrad & \officeval{75.21} & \officeval{90.16} & \officeval{88.89}
        & \officeval[22pt]{1.61} \\
      PCGrad & \officeval{73.85} & \officeval{89.34} & \officeval{94.44}
        & \officeval[22pt]{0.42} \\
      MoCo & \officeval{3.08} & \officeval{8.20} & \officeval{7.22}
        & \officeval[22pt]{92.99} \\
      MoCo+ & \officeval{3.42} & \officeval{5.74} & \officeval{4.44}
        & \officeval[22pt]{94.78} \\
      MoDo & \officeval{55.73} & \officeval{86.07} & \officeval{76.67}
        & \officeval[22pt]{16.01} \\
      PSMGD & \officeval{77.26} & \officeval{93.44} & \officeval{92.22}
        & \officeval[22pt]{\textminus 1.72} \\
      CR-MOGM & \officeval{67.52} & \officeval{86.89} & \officeval{84.44}
        & \officeval[22pt]{7.76} \\
      ASSMG & \officeval{78.46} & \officebest{95.08} & \officeval{96.11}
        & \officeval[22pt]{\textminus 4.28} \\
      \midrule
      PASMG & \officebest{81.03} & \officeval{94.26} & \officebest{96.67}
        & \officebest[22pt]{\textminus 5.28} \\
      \bottomrule
    \end{tabular}\par
    \endgroup
    \caption{Classification accuracy and \(\Delta m\) for each algorithm on \mbox{Office-31}.}
    \label{tab:office31}
  \end{minipage}%
  }
\end{table}
\FloatBarrier
\endgroup

Our algorithm achieves the lowest \(\Delta m\) on both datasets.
On NYUv2, PASMG outperforms all other algorithms on all four metrics for semantic segmentation and depth estimation.
For surface normal prediction, PASMG achieves the lowest mean angular error, whereas ASSMG performs best on the other four metrics.
As shown in Table~\ref{tab:nyuv2}, the mIoU for STL is only \(9.43\%\), and only \(5.57\%\) of the pixels have angular errors below \(11.25^\circ\).
Improvements in these two metrics therefore have a large effect on \(\Delta m\).
If we instead use the single-task models obtained after 200 iterations as the baseline, the \(\Delta m\) values for PASMG and ASSMG are \(-34.54\%\) and \(-24.44\%\), respectively, and our algorithm still achieves the lowest value.
On \mbox{Office-31}, PASMG improves classification accuracy over ASSMG from \(78.46\%\) to \(81.03\%\) on Amazon and by \(0.56\) percentage points on Webcam, but its accuracy is \(0.82\) percentage points lower on DSLR.

Both sets of experiments indicate that per-objective sampling is most beneficial when the required batch sizes differ substantially across objectives.
On the eight numerical test problems, PASMG and ASSMG yield comparable Pareto front approximations.
Compared with ASSMG, our algorithm uses \(26.24\%\) fewer samples per iteration on average on the five synthetic test problems, but only \(0.31\%\) fewer on the three classification problems, where all batch sizes are close to the prescribed maximum.

\begingroup
\setlength{\intextsep}{8pt plus 1pt minus 1pt}
\begin{table}[!htbp]
  \centering
  \begin{minipage}{\linewidth}
    \centering
    \begingroup
    \tablebody
    \renewcommand{\arraystretch}{1.2}
    \begin{tabular*}{\linewidth}{@{\extracolsep{\fill}}llrr@{}}
      \toprule
      Dataset & Task & ASSMG & PASMG \\
      \midrule
      \multirow{4}{*}{NYUv2}
        & Semantic segmentation & 33,042 & 13,983 \\
        & Depth estimation & 33,042 & 29,418 \\
        & Surface normal prediction & 33,042 & 36,458 \\
        & \textbf{Total} & \textbf{99,126} & \textbf{79,859} \\
      \midrule
      \multirow{4}{*}{\mbox{Office-31}}
        & Amazon & 32,979 & 71,454 \\
        & DSLR & 32,979 & 5,045 \\
        & Webcam & 32,979 & 8,901 \\
        & \textbf{Total} & \textbf{98,937} & \textbf{85,400} \\
      \bottomrule
    \end{tabular*}\par
    \endgroup
    \caption{Number of sample gradient evaluations over 200 iterations for ASSMG and PASMG, by task and in total. Here, \(G_i\) denotes the number of sample gradient evaluations for task \(i\), and \(G=\sum_{i=1}^{3}G_i\). An image used to compute gradients for all three tasks counts as three evaluations.}
    \label{tab:mtl-evaluations}
  \end{minipage}
\end{table}

\begin{figure}[!htbp]
  \centering
  \makebox[\linewidth][c]{%
  \begin{minipage}{5.8in}
    \centering
    \includegraphics[width=\linewidth]{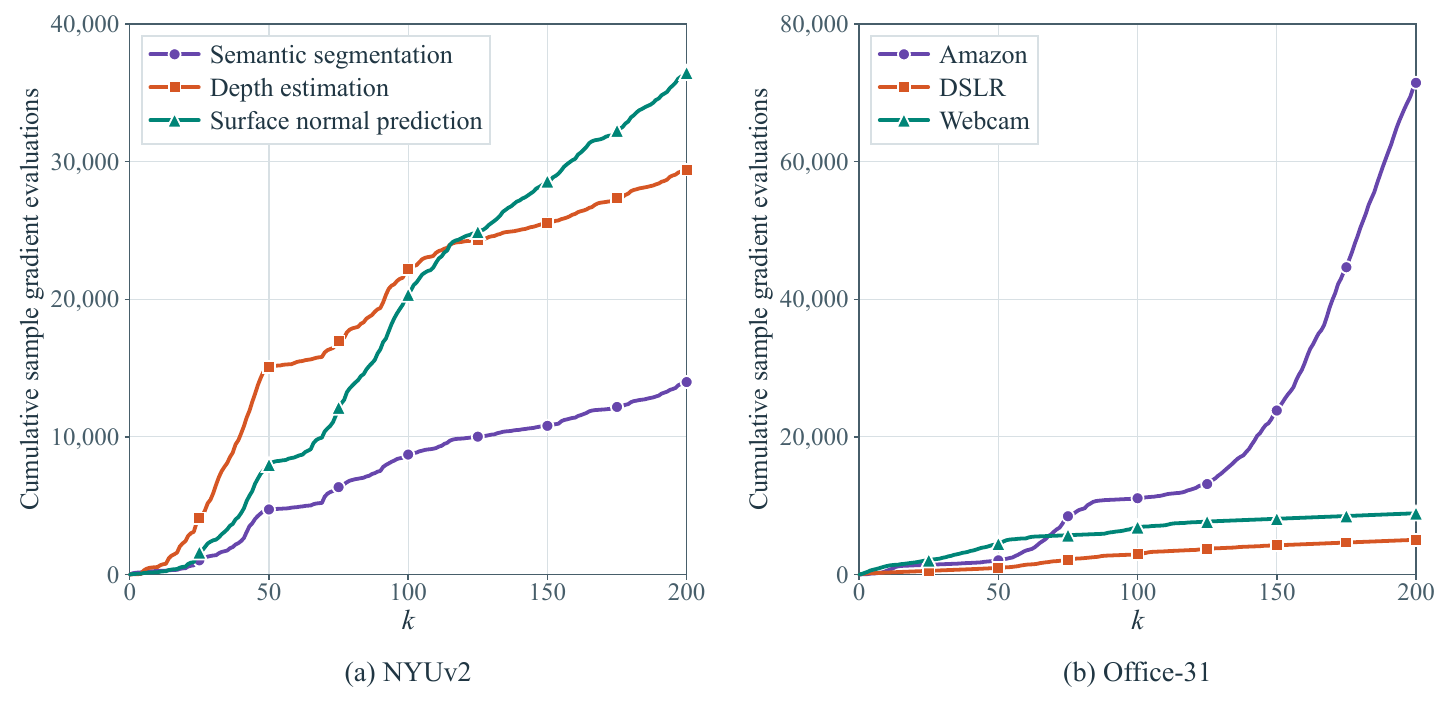}
    \captionsetup{name=Fig.,labelfont=bf,labelsep=period,font=footnotesize,
      justification=justified,singlelinecheck=false,parskip=2pt}
    \caption{Cumulative number of sample gradient evaluations by PASMG for each task. The horizontal axis shows the number of completed iterations, \(k=0,\ldots,200\).}
    \label{fig:mtl-evaluations}
  \end{minipage}%
  }
\end{figure}
\endgroup

\FloatBarrier
Table~\ref{tab:mtl-evaluations} reports the number of sample gradient evaluations for ASSMG and PASMG by task and in total.
ASSMG uses a common batch size for all tasks, whereas PASMG adjusts the batch size for each task according to its combination weight and estimated variance (see~\eqref{test:combined-gradient} and Appendix~\ref{app:mtl}).
The common batch size in ASSMG reaches its maximum of 166 at iterations~2 and~3 on NYUv2 and \mbox{Office-31}, respectively, and remains unchanged thereafter.
On NYUv2, the reduction in evaluations for depth estimation nearly offsets the increase for surface normal prediction.
Thus, most of the savings come from semantic segmentation, for which PASMG uses fewer than half as many evaluations as ASSMG.
Table~\ref{tab:nyuv2} shows that PASMG nevertheless achieves higher mIoU and PixAcc on this task.
On \mbox{Office-31}, PASMG performs 38,475 more evaluations on Amazon but 52,012 fewer on DSLR and Webcam combined.
Figure~\ref{fig:mtl-evaluations} shows how PASMG allocates samples across tasks over the course of training.
By adjusting the batch size for each task separately, our algorithm reduces the total number of evaluations by \(19.44\%\) on NYUv2 and \(13.68\%\) on \mbox{Office-31} while achieving better overall predictive performance on both datasets.
However, compared with ASSMG, our algorithm reduces training time by \(22.20\%\) on NYUv2 but increases it by \(18.18\%\) on \mbox{Office-31}.

\FloatBarrier
\section{Conclusions}\label{sec:conclusions}

We have proposed PASMG, a per-objective adaptive sampling algorithm for finite-sum multiobjective optimization.
In the smooth nonconvex setting, if at least one objective function is bounded below and condition~\eqref{cond:variance} holds at every iteration, then Algorithm~\ref{alg:pasmg} with a suitable constant step size achieves an \(O(1/K)\) convergence rate for both \(\mathcal R_K\) and \(\mathcal C_K\).
This result requires neither uniformly bounded objective gradients nor Lipschitz continuity of the optimal combination weights with respect to these gradients.

Our experimental results indicate that per-objective sampling is particularly beneficial when the required batch sizes differ substantially across objectives.
In future work, we will investigate how to extend this sampling strategy to Newton and quasi-Newton methods for multiobjective optimization and how to combine it with variance reduction techniques such as recursive gradient estimation to further reduce the sample complexity of stochastic multiobjective optimization algorithms.

\FloatBarrier
\renewcommand{\appendixname}{Appendix}
\appendix
\numberwithin{figure}{section}
\numberwithin{table}{section}
\renewcommand{\thefigure}{\Alph{section}.\arabic{figure}}
\renewcommand{\thetable}{\Alph{section}.\arabic{table}}
\renewcommand{\thesubsection}{\Alph{section}.\arabic{subsection}}

\section{A nonconvex biobjective example}\label{app:example}

We construct the nonconvex biobjective example in Fig.~\ref{fig:one-step-update} to study how the component gradient variances of the two objectives affect the sampling cost.
Let \(x=(u,v)^{\mathsf T}\in\mathbb R^2\) and \(N=625\), and define
\[
H(v)=v^2+\frac{1-\cos(2\pi v)}{\pi^2}.
\]
We consider the following finite-sum biobjective optimization problem
\[
\begin{aligned}
\min_{x\in\mathbb R^2} F(x)
&=\bigl(f^1(x),f^2(x)\bigr)^{\mathsf T},\\
f^1(x)&=\frac12(u+1)^2+H(v),\\
f^2(x)&=\frac12(u-1)^2+H(v).
\end{aligned}
\]
Both objective functions are nonconvex, and the Pareto set is the line segment \(\mathcal P=\{(u,0)^{\mathsf T}\mid -1\leq u\leq1\}\).
For \(i=1,2\) and \(j\in[N]\), we set
\[
f_j^i(x)=f^i(x)+(\varepsilon_j^i)^{\mathsf T}x,\qquad
\sum_{j=1}^{N}\varepsilon_j^i=0,
\]
where \(\varepsilon_j^i\in\mathbb R^2\) is a perturbation vector.
Since these vectors sum to zero for each objective, we have
\[
f^i(x)=\frac1N\sum_{j=1}^{N}f_j^i(x),\qquad i=1,2.
\]
To compute the full-gradient direction at \(x_k=(0,0.3)^{\mathsf T}\), let
\[
h=0.6+\frac{2\sin(0.6\pi)}{\pi}\approx 1.205461.
\]
Since \(\nabla f^1(x_k)=(1,h)^{\mathsf T}\) and \(\nabla f^2(x_k)=(-1,h)^{\mathsf T}\), subproblem~\eqref{eq:full-gradient-direction} gives \(d_k^\star=(0,-h)^{\mathsf T}\).

With the accuracy parameter set to \(\theta=0.95\), we choose the perturbation vectors so that
\[
\begin{aligned}
\sigma_1^2(x_k)&=\frac12\left(\frac{\theta h}{1+\theta}\right)^2\approx 0.172447,\\
\sigma_2^2(x_k)&=25\sigma_1^2(x_k)\approx 4.311165.
\end{aligned}
\]
To construct the perturbations, we specify the component gradients at \(x_k\) for the first 15 samples of each objective and then set \(\varepsilon_j^i=\nabla f_j^i(x_k)-\nabla f^i(x_k)\).
For convenience, we group these samples separately for each objective.
For a group with indices \(j_0,\ldots,j_1\), we set
\[
\nabla f_j^i(x_k)=c+(2j-j_0-j_1)w,\qquad j=j_0,\ldots,j_1,
\]
where \(c\) and \(w\) are given in the following table.
\begin{center}
  \small
  \begin{tabular}{cccc}
    \toprule
    Objective \(i\) & Sample indices & \(c^{\mathsf T}\) & \(w^{\mathsf T}\) \\
    \midrule
    1 & 1--2 & \((1.70, -0.50)\) & \((0.10, 0.20)\) \\
    1 & 3 & \((1.70, 4.60)\) & \((0, 0)\) \\
    1 & 4--5 & \((0.70, -1.50)\) & \((0.16, 0.25)\) \\
    1 & 6--10 & \((1.55, 0.55)\) & \((0.01, 0.13)\) \\
    1 & 11--12 & \((1.05, 2.075)\) & \((-0.075, 0.165)\) \\
    1 & 13--15 & \((0.55, 3.50)\) & \((-0.16, 0.08)\) \\
    \midrule
    2 & 1--2 & \((-1.20, -0.50)\) & \((0.70, -2.10)\) \\
    2 & 3--6 & \((-1.50, -1.40)\) & \((-0.185, 0.23)\) \\
    2 & 7--8 & \((-2.00, 0.575)\) & \((0, 0.365)\) \\
    2 & 9--15 & \((-0.80, 3.35)\) & \((0.12, 0.12)\) \\
    \bottomrule
  \end{tabular}
\end{center}
For the remaining \(M=N-15=610\) samples, we set
\begin{gather*}
C_i=-\frac1M\sum_{j=1}^{15}\varepsilon_j^i,\\
r_i=\left(
\frac{(N-1)\sigma_i^2(x_k)-\displaystyle\sum_{j=1}^{15}\|\varepsilon_j^i\|^2}{M}
-\|C_i\|^2
\right)^{1/2}.
\end{gather*}
For \(\ell=0,\ldots,M-1\), let
\[
\phi_\ell=\frac{2\pi\ell}{M},\qquad
\varepsilon_{16+\ell}^i=C_i+r_i\begin{pmatrix}
\cos\phi_\ell\\
(-1)^{i+1}\sin\phi_\ell
\end{pmatrix}.
\]
By construction, the tips of the last \(M\) perturbation vectors for objective \(i\) are the vertices of a regular \(M\)-gon with center \(C_i\) and circumradius \(r_i\).
Hence,
\[
\sum_{j=1}^{N}\varepsilon_j^i=0,\qquad
\sum_{j=1}^{N}\|\varepsilon_j^i\|^2=(N-1)\sigma_i^2(x_k).
\]
Since \(\nabla f_j^i(x)-\nabla f^i(x)=\varepsilon_j^i\), it follows from~\eqref{eq:component-gradient-variance} that the component gradient variance of each objective is independent of the iterate and that the variance for objective~2 is 25 times that for objective~1.

At \(x_k\), we compare the search directions and the results of a single update by SMG, PASMG, and PASMG with a common batch size.
All three methods use uniform sampling without replacement and a step size of \(\alpha=0.2\).
SMG draws two samples for each objective.
For both versions of PASMG, we set \(\theta=0.95\) and apply the theoretical sampling rule for Algorithm~\ref{alg:pasmg} in Section~\ref{sec:sample-sizes} to determine the required batch size for each objective before sampling.
Equation~\eqref{eq:batch-size-coefficient} gives
\[
a_1(x_k)=3h^2,\qquad a_2(x_k)=15h^2.
\]
Substituting these values into~\eqref{eq:batch-size-rule} yields
\[
|S_k^1|=\left\lceil\frac{1875}{628}\right\rceil=3,\qquad
|S_k^2|=\left\lceil\frac{1875}{128}\right\rceil=15.
\]
Thus, PASMG draws 3 samples for objective~1 and 15 for objective~2, whereas the variant with a common batch size draws 15 samples for each objective.
For ease of comparison, all three methods use the same random permutation of the sample indices for both objectives.
For objective \(i\), each method selects the first \(\lvert S_k^i\rvert\) samples in this permutation.
Figure~\ref{fig:one-step-update} shows the results of a single update for the identity permutation \((1,\ldots,625)\).

\section[Experimental settings and supplementary results for Section~\ref{sec:experiments}]{Experimental settings and\\supplementary results for Section~\ref{sec:experiments}}\label{app:experiments}

\subsection{Construction of the test problems and supplementary results}\label{app:problems}

For R36, R432, and R5184, let \(x=(s,v)\), where \(s\in\mathbb R\) and \(v\in\mathbb R^{19}\).
Define \(h(s)=(h_1(s),\ldots,h_{19}(s))^{\mathsf T}\) with \(h_r(s)=a_r\sin(\omega_rs+\varphi_r)\).
We set \(a_1=1.5\) and \(a_r=0.4\) for \(r=2,\ldots,19\).
For \(r=1,\ldots,19\), the values of \(\omega_r\) and \(\varphi_r\) are equally spaced on \([0.5,1.5]\) and \([0,\pi]\), respectively, and those of \(w_r\) are geometrically spaced on \([0.6,5]\).
The three problems have the same objective functions
\[
\begin{aligned}
P(s,v)&=\sum_{r=1}^{19}w_r\bigl(v_r-h_r(s)\bigr)^2,\\
f^1(x)&=(s+3)^2+P(s,v),\\
f^2(x)&=(s-3)^2+P(s,v),
\end{aligned}
\]
with component functions \(f_j^i(x)=f^i(x)+(\varepsilon_j^i)^{\mathsf T}x\), where the 2,000 perturbation vectors for each objective sum to zero.
We fix the sum of the two mean squared norms at 324.0625 and set their ratio (objective~1 to objective~2) to 36, 432, and 5,184 for R36, R432, and R5184, respectively.
Since \(\nabla f_j^i(x)-\nabla f^i(x)=\varepsilon_j^i\), it follows from~\eqref{eq:component-gradient-variance} that the component gradient variance of each objective is independent of the iterate and that the variance ratio equals the ratio of the two mean squared norms.
For objective~1 in R5184, we select \(5\%\) of the samples and add a relatively large perturbation to the last coordinate of \(\varepsilon_j^1\) for each selected sample.
We then center the perturbation vectors and rescale them to obtain the prescribed mean squared norm.
For all three problems, the Pareto set is given by \(-3\leq s\leq3\) and \(v=h(s)\).
We select 1,201 equally spaced values of \(s\) on this interval and use the corresponding objective vectors as reference points.

We also consider the three-objective problem \mbox{HET-3} and the four-objective problem \mbox{HET-4}.
For both problems, let \(x=(u,z)\), where \(u\in\mathbb R^{m-1}\) and \(z\in\mathbb R\).
Let \(c_1,\ldots,c_m\) be the vertices of a regular simplex centered at the origin with edge length \(\sqrt{2}\).
We obtain \(q_1,\ldots,q_{1024}\) by centering the integers \(0,\ldots,1{,}023\) and dividing the centered values by their population standard deviation.
With \(\delta=0.8\), we define the objective functions and their component functions by
\[
\begin{aligned}
f^i(u,z)&=\frac12\bigl(\|u-c_i\|^2+z^2\bigr),\\
f_j^i(u,z)&=f^i(u,z)+\rho_i q_j\delta\arctan(z/\delta),
\end{aligned}
\]
where the perturbation coefficient vector \(\rho\) is \((0,0.5,4)\) for \mbox{HET-3} and \((0,0.0625,0.5,4)\) for \mbox{HET-4}.
The perturbation affects only the last coordinate of the component gradient, to which it adds \(\rho_iq_j/[1+(z/\delta)^2]\).
Thus, the component gradient variance is identically zero for objective~1 and increases as \(|z|\) decreases for each of the other objectives.
For both problems, the Pareto set is given by \(z=0\) and \(u\in\operatorname{conv}\{c_1,\ldots,c_m\}\).
Using grids in barycentric coordinates on this convex hull with spacings of \(1/40\) and \(1/16\), we obtain 861 and 969 reference points for \mbox{HET-3} and \mbox{HET-4}, respectively.

For HEART, AUS, and SVM3, we select 45 geometrically spaced points on \([10^{-6},0.5]\) and add their reflections about 0.5 and the endpoints 0 and 1.
Removing duplicates yields 91 distinct values of the weight parameter \(\tau\).
We use L-BFGS-B to solve the weighted-sum problems with weights \((1-\tau,\tau)\) in increasing order of \(\tau\).
We start at the origin and use each solution as the initial point for the next problem.
After mapping the origin and all the resulting solutions into objective space, we remove duplicate and dominated points, obtaining 90, 86, and 91 reference points for HEART, AUS, and SVM3, respectively.

\begin{figure}[p]
  \centering
  \makebox[\linewidth][c]{%
  \begin{minipage}{6.15in}
    \centering
    \includegraphics[width=410pt]{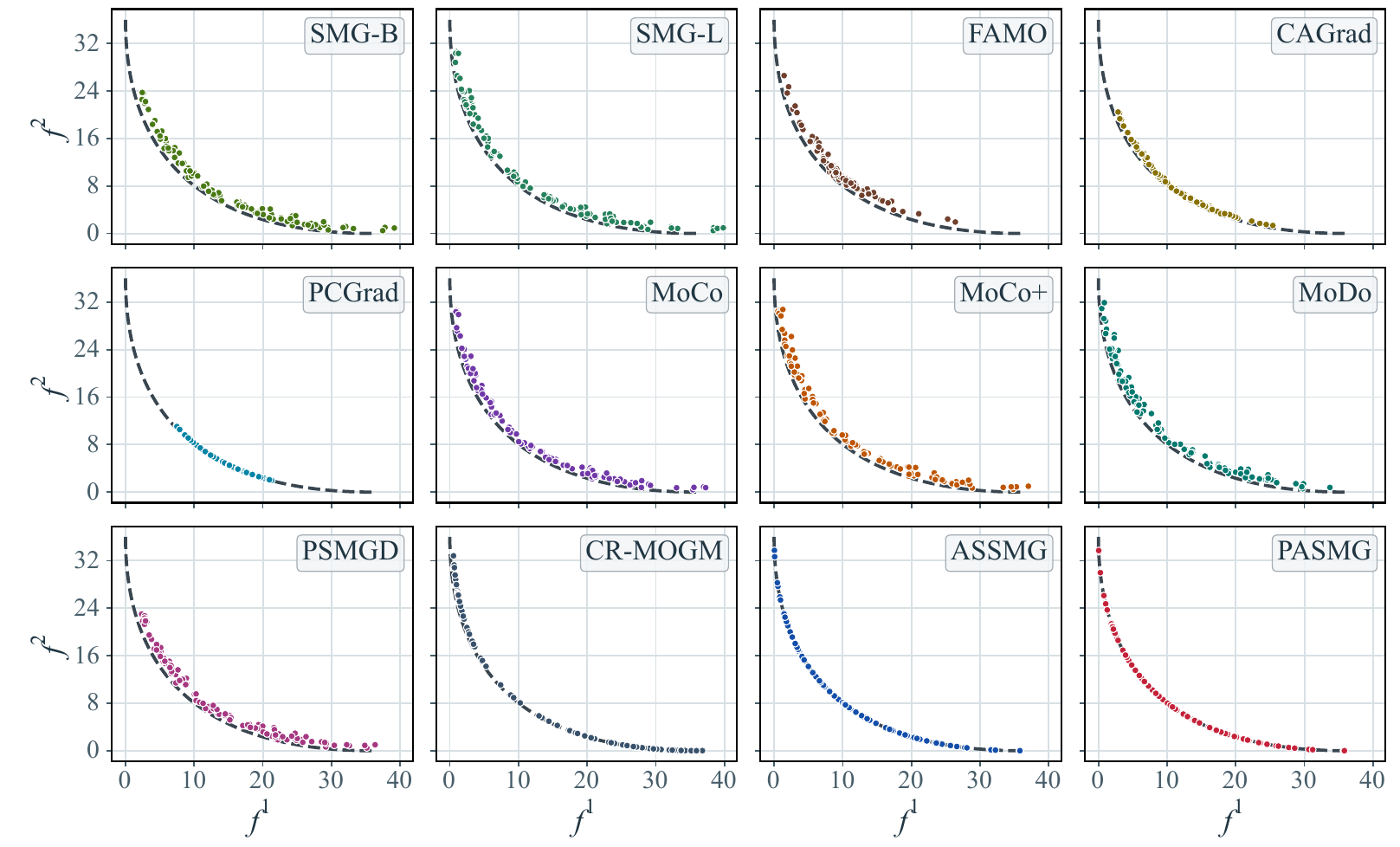}
    \captionsetup{name=Fig.,labelfont=bf,labelsep=period,font=footnotesize,
      justification=centering,skip=5pt}
    \caption{Objective vectors at the final iterates of each algorithm and the reference front on~R36.}
    \label{fig:front-r36}
  \end{minipage}%
  }
\end{figure}

\begin{figure}[p]
  \centering
  \makebox[\linewidth][c]{%
  \begin{minipage}{6.15in}
    \centering
    \includegraphics[width=410pt]{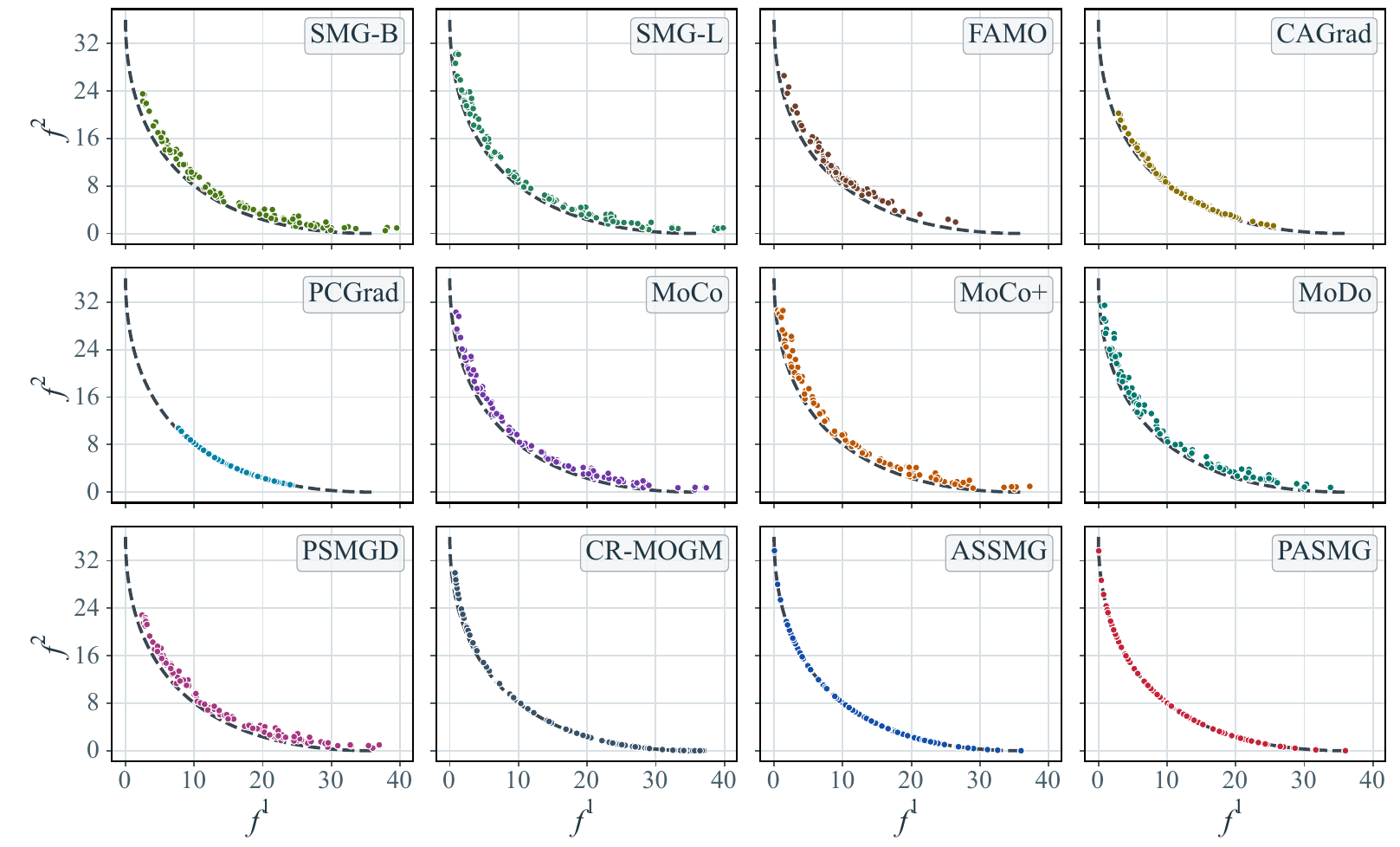}
    \captionsetup{name=Fig.,labelfont=bf,labelsep=period,font=footnotesize,
      justification=centering,skip=5pt}
    \caption{Objective vectors at the final iterates of each algorithm and the reference front on~R432.}
    \label{fig:front-r432}
  \end{minipage}%
  }
\end{figure}

\begin{figure}[p]
  \centering
  \makebox[\linewidth][c]{%
  \begin{minipage}{6.15in}
    \centering
    \includegraphics[width=410pt]{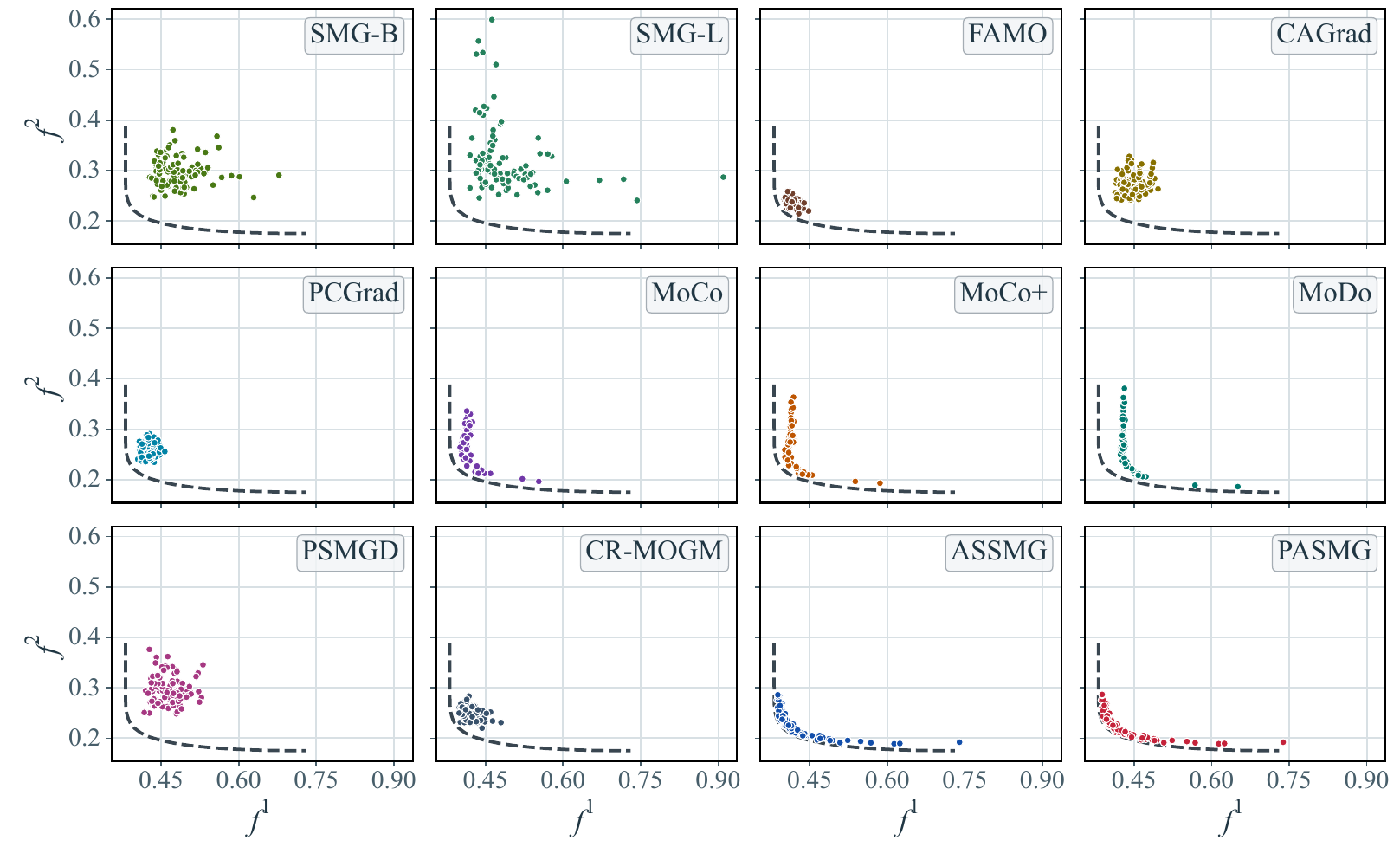}
    \captionsetup{name=Fig.,labelfont=bf,labelsep=period,font=footnotesize,
      justification=centering,skip=5pt}
    \caption{Objective vectors at the final iterates of each algorithm and the reference front on~HEART.}
    \label{fig:front-heart}
  \end{minipage}%
  }
\end{figure}

\begin{figure}[p]
  \centering
  \makebox[\linewidth][c]{%
  \begin{minipage}{6.15in}
    \centering
    \includegraphics[width=410pt]{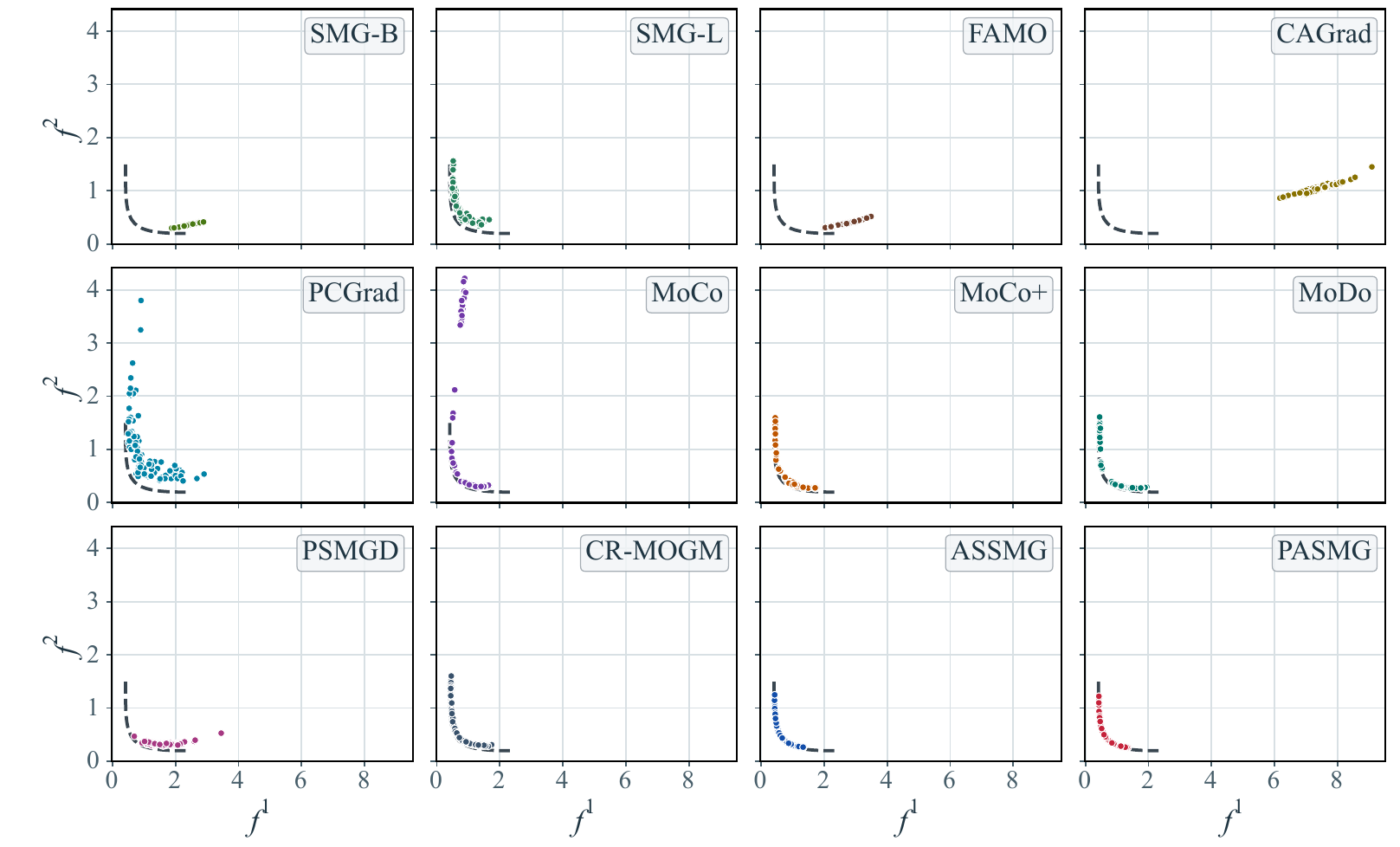}
    \captionsetup{name=Fig.,labelfont=bf,labelsep=period,font=footnotesize,
      justification=centering,skip=5pt}
    \caption{Objective vectors at the final iterates of each algorithm and the reference front on~SVM3.}
    \label{fig:front-svm3}
  \end{minipage}%
  }
\end{figure}

Figures~\ref{fig:front-r36}--\ref{fig:front-svm3} show the objective vectors at the final iterates of each algorithm on R36, R432, HEART, and SVM3, respectively.
The symbols are as in Fig.~\ref{fig:front-r5184}.
As shown in Figs.~\ref{fig:front-r36} and~\ref{fig:front-r432}, the objective vectors obtained by PASMG and ASSMG lie close to the reference front on R36 and R432.
At the end of the front where the first objective takes smaller values, both algorithms provide better coverage than SMG-B and SMG-L.
Figures~\ref{fig:front-heart} and~\ref{fig:front-svm3} show that on HEART and SVM3, most of the objective vectors obtained by SMG-B cluster in a small region, whereas those obtained by our algorithm are spread over a larger portion of the reference front.
We omit the plot for \mbox{HET-4} because its Pareto front lies in a four-dimensional objective space.

\FloatBarrier

\subsection{Multi-task learning experiments}\label{app:mtl}

On NYUv2, we use \(288\times384\) images preprocessed by LibMTL~\cite{lin2023libmtl} and set the random seed to 1,729 when splitting the data into training and validation sets.
For pixel-wise prediction, each task has its own attention branch and prediction head with atrous spatial pyramid pooling~\cite{chen2017atrous}.
We use cross-entropy for semantic segmentation and absolute error for depth estimation.
For surface normal prediction, the loss is one minus the cosine similarity between the predicted and ground-truth surface normals.
We compute the sample loss for each image by averaging the losses over its valid pixels.
On \mbox{Office-31}, we use the data split provided by LibMTL, resize the images to \(224\times224\), and use cross-entropy loss.
The validation sets for Amazon, DSLR, and Webcam contain 552, 89, and 149 images, respectively, and the corresponding test sets contain 585, 122, and 180 images.
In both experiments, we initialize the backbone with weights pretrained on ImageNet, set the batch normalization and dropout layers to evaluation mode, and use a weight decay coefficient of \(10^{-5}\).
We run the experiments on NYUv2 and \mbox{Office-31} on an NVIDIA RTX A2000 and a GeForce RTX 3060 Ti, respectively.
Both experiments use PyTorch 2.3.0 and CUDA 12.1.

To estimate the variance of the component gradients with respect to the shared parameters for each task, we divide the newly sampled images as evenly as possible into at most four groups at each draw and compute the mean gradient in each group.
Whenever the number of groups exceeds eight, we merge the two oldest groups.
For task \(i\), let \(p\geq2\) denote the current number of groups and let \(n_r\) and \(h_r\) denote the number of samples and the mean gradient in group \(r\), respectively.
The current batch size is \(b=|S_k^i|=\sum_r n_r\).
We estimate the component gradient variance using the group sizes as weights.
For the mean squared error of the mini-batch gradient, we use an estimator of the same form as the left-hand side of~\eqref{test:pasmg-without-replacement}.
The two estimates are
\[
  \widetilde{\sigma}_{k,i}^{\,2}
  =\frac{1}{p-1}\sum_{r=1}^{p}n_r\left\|h_r-g_k^i\right\|^2,
  \qquad
  \widehat v_{k,i}
  =\left(\frac{1}{b}-\frac{1}{N_i}\right)\widetilde{\sigma}_{k,i}^{\,2},
\]
where \(g_k^i=(\sum_r n_rh_r)/b\).

Let \(e_i\) denote the \(i\)th term on the left-hand side of~\eqref{test:combined-gradient}.
If the test fails, we use bisection to find a threshold \(\tau\) such that \(\sum_i\min\{e_i,\tau\}\) equals the right-hand side of~\eqref{test:combined-gradient}.
For each task with \(e_i>\tau\), we temporarily hold the combination weights and variance estimates fixed and use the preceding formula to determine the smallest integer batch size for which \(e_i\leq\tau\).
We then augment the batch to this size.

For PASMG, we select \(\theta=0.3\) and a minimum batch size of 8 on NYUv2, and \(\theta=0.7\) and a minimum batch size of 16 on \mbox{Office-31}.
On \mbox{Office-31}, we increase the available budget by 445 sample gradient evaluations at each iteration and carry any unused balance over to the next iteration.
With these settings, the evaluation budget never forced us to stop drawing additional samples early in either experiment.
After three rounds of additional sampling, the test in~\eqref{test:combined-gradient} still failed in 23 iterations on NYUv2 and 76 on \mbox{Office-31}.

SMG-B, SMG-L, and CR-MOGM sample uniformly with replacement and independently across tasks.
At each iteration, SMG-B and CR-MOGM draw 8 images for each task on NYUv2 and 16 on \mbox{Office-31}.
For \(k=0,\ldots,199\), SMG-L uses a batch size of \(\min\{8(k+1),715\}\) on NYUv2 and \(\min\{16(k+1),N_i\}\) on \mbox{Office-31} for task \(i\).
CR-MOGM uses a learning rate of \(10^{-4}/\sqrt{k+1}\).
On NYUv2, ASSMG uses the same batch of images for all three tasks, with an initial batch size of 8.
On \mbox{Office-31}, it independently draws the same number of images from each domain, with an initial batch size of 16.
We estimate the component gradient variance using the grouping procedure described above.
PCGrad, CAGrad, MoCo, PSMGD, FAMO, MoCo+, and MoDo sample without replacement.
At each iteration, they draw a common batch of 8 images for all three tasks on NYUv2 and independently draw 16 images from each domain on \mbox{Office-31}.
MoDo divides each batch as evenly as possible into three groups.
From the second iteration onward, MoCo+ computes gradients for the same batch of images using both the current network parameters and those from the previous iteration.

For each task on NYUv2, we train two single-task models, one with a learning rate of \(10^{-4}\) and the other with \(5\times10^{-4}\).
Each training run lasts 200 iterations with a batch size of 8, and we evaluate the model on the validation set every five iterations.
In each run, we compute a moving average of the five most recent validation losses.
The first time the relative decrease in this average falls below \(1\%\) at four consecutive validation checks, we retain as candidates only the models evaluated up to and including the last of these four checks.
For each validation metric with a nonzero initial value, we compute the relative improvement over that value.
Among the candidates from both runs, we select the model with the largest average relative improvement.
This yields the single-task models at iterations 65, 90, and 50 for semantic segmentation, depth estimation, and surface normal prediction, respectively.
To assess how the choice of baseline affects \(\Delta m\), we also apply the same selection criterion to the two models obtained at iteration 200.
On \mbox{Office-31}, we train a single-task model for each of the three domains with a learning rate of \(10^{-4}\) and a batch size of 16 and use the model at iteration 200 as the baseline in each case.

\FloatBarrier
\begingroup
\Urlmuskip=0mu plus 1mu\relax
\DeclareUrlCommand\path{\urlstyle{tt}\def\UrlBreakPenalty{1500}\def\UrlBigBreakPenalty{10000}}
\interlinepenalty=10000
\bibliographystyle{elsarticle-num}
\bibliography{references}
\endgroup

\end{document}